\documentclass[11pt]{article}

\usepackage{amsmath,amssymb,amsthm,mathtools,bm,cancel}

\usepackage{graphicx,float}
\usepackage{booktabs,tabularx,array,multirow,makecell,siunitx}
\usepackage{xcolor,caption,subfig}

\usepackage{natbib}
\usepackage{algorithm,algpseudocode}
\usepackage{appendix,verbatim,enumitem}

\usepackage[margin=1in]{geometry}
\theoremstyle{plain}
\newtheorem{theorem}{Theorem}[section]
\newtheorem{proposition}[theorem]{Proposition}
\newtheorem{lemma}[theorem]{Lemma}
\newtheorem{corollary}[theorem]{Corollary}
\theoremstyle{definition}
\newtheorem{assumption}[theorem]{Assumption}

\newtheorem{remark}[theorem]{Remark}

\newenvironment{longlist}[1][(iii)]
  {\begin{enumerate}[label=(\roman*),leftmargin=*,align=left]}
  {\end{enumerate}}

\usepackage[bookmarks=false,hidelinks]{hyperref}
\hypersetup{
  pdftitle={Phase Transitions for the Ancestral Limit in Replicated Branching Processes in Random Environments},
  pdfauthor={Xiaoran Jiang and Anand N. Vidyashankar}
}

\date{}
\begin{document}

\author{Xiaoran Jiang \\
  Department of Statistics \\
  George Mason University \\
  Fairfax, VA, 22030 \\
  {\small\href{mailto:xjiang21@gmu.edu}{\texttt{xjiang21@gmu.edu}}}
  \and
  Anand N. Vidyashankar \\
  Department of Statistics \\
  George Mason University \\
  Fairfax, VA, 22030 \\
  {\small\href{mailto:avidyash@gmu.edu}{\texttt{avidyash@gmu.edu}}}}
\title{Phase Transitions for the Ancestral Limit in Replicated Branching Processes in Random Environments}
\maketitle

\begin{abstract}
How many independent populations must one observe in late generations to recover
their mean number of ancestors? We study normalized population counts over
terminal observation windows of a supercritical branching process in i.i.d.\ random
environments. The replicate average has expectation equal to the ancestral mean at every generation.
Under subexponential replication, the point process of normalized log counts
converges to a Poisson point process, and the maximum and sum share a Gumbel
limit on a logarithmic scale. At positive exponential replication rates below
the Gaussian threshold, the centered and scaled sum has a stable limit under
a nonlattice condition on the log environmental offspring mean. At the first critical rate,
the average recovers a fraction of the ancestral mean given by the standard
normal distribution function, with one half at the center of the transition.
When the replicate count is asymptotically proportional to the variance of one
replicate, the average is consistent although its variance has a positive limit.
At the Gaussian threshold, under a logarithmic moment condition, the same
distribution function gives the fraction of variance in the limiting law.
The sharp tail constant separates the contributions of branching and of the
observation window.
\end{abstract}

\begingroup
\par
\endgroup

\section{Introduction}
\label{sec:introduction}

Ancestral limit theory asks how information about an unobserved initial
population is retained in later generations of a branching process.  For a
branching process in an independent and identically distributed (i.i.d.) 
random environment (BPRE), this question has an
additional source of amplification: the conditional offspring means form a
random multiplicative sequence.  With one trajectory, that environmental
product can dominate the ordinary branching fluctuations.  With many
independent replicates, averaging acts in the opposite direction.  The
purpose of this paper is to identify the limiting ancestral laws generated by
this competition.  The classical i.i.d.-environment model goes back to Smith
and Wilkinson and to Athreya and Karlin; see also Kersting and Vatutin for a
modern account and Athreya and Ney for general branching-process background
\citep{SmithWilkinson1969,AthreyaKarlin1971a,AthreyaKarlin1971b,
KerstingVatutin2017,AthreyaNey1972}.

For replicate $j$, let $Z_{\ell,j}$ be the population in generation $\ell$,
let $\tau_n$ be the first observed generation, and define
\[
 X_{n,j}=\frac{1}{\mathcal N_n^*}
 \sum_{\ell=\tau_n}^{n}Z_{\ell,j},
 \qquad
 A_n=\frac1{J_n}\sum_{j=1}^{J_n}X_{n,j},
\]
where $\mathcal N_n^*=\sum_{\ell=\tau_n}^{n}(m^*)^\ell$ and
$m^*$ is the marginal environmental offspring mean.  Then
$\bm{E} X_{n,j}=m_A$, the mean number of ancestors.  The one-replicate
variance grows as a constant times $r^{*2n}$, where
\[
 r^{*2}=\frac{\bm{E} m_0^2}{(\bm{E} m_0)^2}>1.
\]
Consequently, the intrinsic second-order ratio is
\[
 q_n=\frac{r^{*2n}}{J_n}.
\]
Earlier limit theory for statistics built from several generations includes
\cite{KuelbsVidyashankar2009,KuelbsVidyashankar2011}.  The ancestral-
inference methods and oracle normalization motivating the present array were
developed in \cite{HanlonVidyashankar2011,LiVidyashankar2019,
JiangVidyashankar2025}.  Here we treat $m^*$ as a feature of the underlying law. Estimating it
requires additional control of powers of the plug-in estimator
\citep{JiangVidyashankar2025}.

The main obstacle is structural.  Writing
\[
 \Pi_{n,j}=\prod_{k=0}^{n-1}m_{k,j},
 \qquad
 W_{n,j}=\frac{Z_{n,j}}{\Pi_{n,j}},
\]
we obtain the exact representation
\[
 X_{n,j}=e^{S_{n,j}}H_{n,j},
 \qquad
 S_{n,j}=\log\frac{\Pi_{n,j}}{(m^*)^n}.
\]
The multiplier $H_{n,j}$ is a weighted sum of branching martingale values and
inverse terminal environmental products.  Its conditional law can depend on the
same environments that determine $e^{S_{n,j}}$.  After an early--middle--late
block decomposition, the long middle product supplies the Petrov
term, while the early branching block and terminal environmental block
produce a tilted random mark.  The terminal factor is a finite or infinite
backward perpetuity.

Distinct critical rates for the law of large numbers and the central limit
theorem arise for sums of random exponentials \citep{BenArousBogachevMolchanov2005}
and independent random products \citep{CranstonMolchanov2005,Kabluchko2009,Kabluchko2012}.
For independent products, \citet[Theorems~5 and~2]{Kabluchko2009} gives a
half-mean limit at the first critical rate and a half-variance Gaussian law
at the second. The critical Gaussian random energy model also has the
half-mean limit \citep[Theorem~1.6(i)]{BovierKurkovaLowe2002}. For geometric
L\'evy processes, \citet[Proposition~2.1(1) and Theorem~1.3]{Kabluchko2011}
identifies the normal distribution function in truncated exponential
moments and in the limiting Gaussian variance. Here the window multiplier
depends on the environment and can vanish on extinction. We identify how
that multiplier enters the sharp tail and the two critical windows.
Related results for extremes
include Poisson limits for upper order statistics of random exponentials
\citep{Bogachev2007} and limit laws connecting power sums and maxima
\citep{Janssen2010}.

Let
\[
 \psi(s)=\log\bm{E}\left(\frac{m_0}{m^*}\right)^s,
 \qquad
 h(s)=s\psi'(s)-\psi(s),
\]
and, whenever $n^{-1}\log J_n$ lies in $h((0,2))$, define the saddle
$\alpha_n\in(0,2)$ by
\[
 h(\alpha_n)=\frac{\log J_n}{n}.
\]
Under the $\alpha$-tilted environmental law, the branching and window
contributions combine through the profile
\[
 \mathcal C_d(\alpha)
 =c_Z(\alpha)\bm{E}_\alpha[B_{\alpha,d}^{\alpha}].
\]
Here $c_Z(\alpha)$ is the normalized $\alpha$-moment limit of a BPRE
population and $B_{\alpha,d}$ is the backward perpetuity corresponding to the
observation window.  Moment, harmonic-moment, deviation, and local-limit
results for supercritical BPREs include
\cite{BansayeBerestycki2009,HuangLiu2012,HuangLiu2014,
GramaLiuMiqueu2017,GramaLiuMiqueu2017BE,BuraczewskiDamek2022}.
The sharp one-replicate argument builds on the precise BPRE deviation
estimates of Buraczewski and Dyszewski and on perpetuity/stochastic fixed-point equation (SFPE) bounds developed
in, among other places,
\cite{BuraczewskiDyszewski2022,CollamoreVidyashankar2013,
BuraczewskiCollamoreDamekZienkiewicz2016}.  The resulting tail, truncated
first moment, and truncated second moment are then placed in the classical
triangular-array framework
\citep{GnedenkoKolmogorov1954,Feller1971}.

\subsection{Main results and the phase diagram}
\label{sec:main-results-phase}

The ratio $q_n$ gives the coarse phase classification
\[
 q_n\longrightarrow\infty,
 \qquad
 q_n\longrightarrow q\in(0,\infty),
 \qquad
 q_n\longrightarrow0.
\]
It does not by itself determine the normalization or the limiting law.  Within
the non-Gaussian phases, the moving saddle $\alpha_n$ and the corresponding
Feller characteristics determine the scale and centering.

Table~\ref{tab:ancestral-phases} orders the limits by the replication rate
$\ell=\lim_{n\to\infty}n^{-1}\log J_n$, along subsequences where it
exists. For $0<\ell<h(2-)$, the limiting saddle $\alpha$ solves
$h(\alpha)=\ell$. In particular, $h(\alpha_*)=\psi(2)$.
The Petrov scales $a_n$, $a_n^{(0)}$, and $a_n^{(q)}$ appear in
\eqref{eq:tail-normalization}, \eqref{eq:zero-saddle-normalization}, and
\eqref{eq:balanced-normalization}, respectively.
The truncated center is $b_n=J_n\bm{E}[X_{n,1};\,X_{n,1}\leq a_n]$.

\begin{table}[htbp]
\caption{Phase diagram for the ancestral average $A_n$ and the replicated sum $J_nA_n$.}
\label{tab:ancestral-phases}
\centering
\small
\setlength{\tabcolsep}{3pt}
\renewcommand{\arraystretch}{1.37}
\begin{tabular*}{\linewidth}{@{}l@{\extracolsep{\fill}}cccll@{}}
\hline
Rate $\ell$ & $q_n\to$ & $\alpha_n\to$ & $A_n\xrightarrow{\bm{P}}$ & Normalized statistic & Limit law \\
\hline
$0$ & $\infty$ & $0$ & $0$ &
 $\alpha_n\log(J_n A_n/a_n^{(0)})$ & Gumbel \\
$(0,h(1))$ & $\infty$ & $\alpha\in(0,1)$ & $0$ &
 $J_n A_n/a_n$ & $\mathsf S_\alpha^+$ \\
$h(1)$ & $\infty$ & $1$ & $m_A\Phi(\theta)$ &
 $(J_n A_n-b_n)/a_n$ & $\mathsf S_1^{\mathrm{can}}$ \\
$(h(1),\psi(2))$ & $\infty$ & $\alpha\in(1,\alpha_*)$ & $m_A$ &
 $J_n(A_n-m_A)/a_n$ & $\mathsf S_\alpha^0$ \\
\hline
$\psi(2)$ & $q\in(0,\infty)$ & $\alpha_*$ & $m_A$ &
 $J_n(A_n-m_A)/a_n^{(q)}$ & $\mathsf S_{\alpha_*}^0$ \\
$\psi(2)$ & $0$ or $\infty$ & $\alpha_*$ & $m_A$ &
 $J_n(A_n-m_A)/a_n$ & $\mathsf S_{\alpha_*}^0$ \\
\hline
$(\psi(2),h(2-))$ & $0$ & $\alpha\in(\alpha_*,2)$ & $m_A$ &
 $J_n(A_n-m_A)/a_n$ & $\mathsf S_\alpha^0$ \\
$h(2-)$ & $0$ & --- & $m_A$ &
 $J_n(A_n-m_A)/\beta_n$ & $N(0,\mathcal{C}_d(2)\Phi(\theta_2))$ \\
$>h(2-)$ & $0$ & --- & $m_A$ &
 $J_n(A_n-m_A)/\beta_n$ & $N(0,\mathcal{C}_d(2))$ \\
\hline
\end{tabular*}
\par\smallskip
\begin{minipage}{\linewidth}
\footnotesize\raggedright
Throughout, $J_n\to\infty$, $d_n\to d\in\mathbb{N}_0\cup\{\infty\}$, and
Assumption~\ref{ass:standing} holds. At $\ell=0$ the extreme replicates also
give a Poisson point process with intensity $e^{-x}\,dx$.
All first-order limits allow lattice environments. The stable limits use
the nonlattice Assumption~\ref{ass:interior-petrov}. At index one the first-order entry assumes
$\sigma(1)\sqrt n(\alpha_n-1)\to\theta\in[-\infty,\infty]$.
At rate $\psi(2)$ the moving scale $a_n$ also applies when $q_n$ oscillates.
\par\smallskip
When $q_n\to0$, $A_n\to m_A$ in $L^2$ and $\beta_n=r^{*n}\sqrt{J_n}$.
At $h(2-)$ we assume $\bm{E}[m_0^2(\log^+m_0)^2]<\infty$ and
\eqref{eq:critical-variance-parameter} with limit $\theta_2\in[-\infty,\infty]$.
The standing assumptions suffice for the full-variance limit above a finite
$h(2-)$ and for the criterion \eqref{eq:second-size-biased-no-escape}.
\end{minipage}
\end{table}

The two critical windows in Table~\ref{tab:ancestral-phases} have different
interpretations. At $h(1)$ the limit captures a fraction of the ancestral mean;
at $h(2-)$ it captures a fraction of the row variance. The intermediate rate
$\psi(2)$ marks variance balance: $A_n\to m_A$ in probability although
$\operatorname{Var}(A_n)\to q\mathcal{C}_d(2)>0$ when $q_n\to q\in(0,\infty)$.
Rare replicates account for this discrepancy. At the zero saddle,
$n^{-1}\log A_n\to\bm{E}\log m_0-\log m^*<0$ in probability.

\paragraph{The common window profile.}
Proposition~\ref{prop:profile-continuity} shows that under
Assumption~\ref{ass:standing} the tilted profile extends continuously to $[0,2]$, with
\[
 \mathcal{C}_d(0)=\bm{P}(\mathcal S),\qquad
 \mathcal{C}_d(1)=m_A,
 \qquad
 \mathcal{C}_d(2)=\text{the Gaussian window variance}.
\]
The survival probability thus enters the logarithmic normalization of the
Poisson and Gumbel limits.

The model allows extinction. Positive logarithmic drift under the tilted law
controls the backward perpetuity.

\section{Replicated branching processes in random environments}
\label{sec:model}

\subsection{Probability model}

Let $\mathfrak B$ be a measurable space of probability distributions on
$\mathbb{N}_0=\{0,1,2,\ldots\}$.  On a probability space
$(\Omega,\mathcal{F},\bm{P})$, let
\[
 \{Z_{0,j}:j\geq 1\}
\]
be independent and identically distributed positive integer-valued random
variables with common law $\mu$.  They represent the numbers of ancestors in
the replicated populations.  Write
\[
 m_A=\bm{E} Z_{0,1},
 \qquad
 \sigma_A^2=\operatorname{Var}(Z_{0,1}).
\]

For every generation $n\geq0$ and replicate $j\geq1$, let $\zeta_{n,j}$
be an environmental variable taking values in $\mathfrak B$.  The array
$\{\zeta_{n,j}:n\geq0,j\geq1\}$ is independent and identically distributed
and is independent of the ancestor variables.  Let
$\mathcal{E}=\sigma(\zeta_{n,j}:n\geq0,j\geq1)$.  Conditional on $\mathcal{E}$, the
offspring variables
\[
 \{\xi_{n,j,k}:n\geq0,j\geq1,k\geq1\}
\]
are mutually independent and independent of the ancestor variables, and for
$r\in\mathbb{N}_0$,
\[
 \bm{P}(\xi_{n,j,k}=r\mid\mathcal{E})=p(r\mid\zeta_{n,j}).
\]
The $j$th replicated branching process is defined recursively by
\begin{equation}
 Z_{n+1,j}=\sum_{k=1}^{Z_{n,j}}\xi_{n,j,k},
 \qquad n\geq0.
 \label{eq:bpre-recursion}
\end{equation}
The collections generating distinct replicates are independent.
For one replicate, with its index suppressed, let $\mathcal{F}_n$ be the
$\sigma$-field generated by $Z_0$ and the environmental and offspring
variables through generation $n-1$.

For a generic environment, let $\xi_0$ denote a one-parent offspring
variable with conditional law $p(\cdot\mid\zeta_0)$, and write
\[
 \chi_s(\zeta_0)=\bm{E}(\xi_0^s\mid\zeta_0)
 =\sum_{r\geq0}r^s p(r\mid\zeta_0),
 \qquad s>0.
\]
In particular, the conditional offspring mean and variance are
\[
 m_0=\chi_1(\zeta_0),
 \qquad
 \sigma_0^2=\chi_2(\zeta_0)-m_0^2,
\]
and we put $p_0=p(0\mid\zeta_0)$.
For the $n$th generation of replicate $j$, the corresponding quantities are
denoted by $m_{n,j}$ and $\sigma_{n,j}^2$.  We use
\[
 m^*=\bm{E} m_0,
 \qquad
 m_s^*=\bm{E}[m_0^s]
\]
whenever the indicated moment is finite, and set
\begin{equation}
 r^{*2}=\frac{m_2^*}{(m^*)^2}.
 \label{eq:rstar}
\end{equation}
The paper concerns the genuinely random-environment case
$\operatorname{Var}(m_0)>0$, so that $r^*>1$.

\begin{assumption}[Standing assumptions]
\label{ass:standing}
The initial population and the one-generation law satisfy
\begin{equation}
 \bm{E} Z_{0,1}^2<\infty,
 \qquad
 \bm{E} m_0^{-2}<\infty,
 \qquad
 \bm{E}\xi_0^2<\infty.
 \label{eq:standing-moments}
\end{equation}
The environment is logarithmically supercritical and genuinely random:
\begin{equation}
 \rho_0:=\bm{E}\log m_0>0,
 \qquad
 \operatorname{Var}(m_0)>0.
 \label{eq:standing-supercritical}
\end{equation}
\end{assumption}

We do not impose $p_0=0$ almost surely.  Thus extinction is allowed, while the
no-extinction model remains included as a special case.  Let
\[
 \mathcal S_j=\{Z_{n,j}>0\text{ for every }n\geq0\}
\]
denote the survival event of the $j$th replicate, and write $\mathcal S$ for a
generic copy.  The condition $\rho_0>0$ is the logarithmic supercriticality
condition; see, for example,
\cite{SmithWilkinson1969,AthreyaKarlin1971a,Tanny1977,
KerstingVatutin2017}.
The analytic, survival, martingale, and local tilted-moment consequences of
Assumption~\ref{ass:standing} are collected next rather than added to the
standing block.

\begin{lemma}[Consequences of the standing assumptions]
\label{lem:standing-consequences}
Under Assumption~\ref{ass:standing}, the following statements hold.  For
$s\in(-2,2)$, the one-generation marginal of the tilt
\eqref{eq:alpha-tilt} satisfies
\[
 \frac{d\bm{P}_s}{d\bm{P}}\bigg|_{\mathcal{F}_1}
 =\frac{m_0^s}{\bm{E} m_0^s},
\]
and $\bm{E}_s$ denotes expectation under $\bm{P}_s$.

\begin{longlist}[(v)]
\item[(i)] The basic annealed moments satisfy
\begin{equation}
 0<m^*<\infty,\qquad m_2^*<\infty,\qquad
 \gamma^{2*}:=\bm{E}\sigma_0^2<\infty,
 \qquad \bm{E}|\log m_0|<\infty.
 \label{eq:standing-basic-consequences}
\end{equation}
Moreover,
\begin{equation}
 m^*>1,\qquad r^{*2}=\frac{m_2^*}{(m^*)^2}>1.
 \label{eq:standing-rstar-consequences}
\end{equation}

\item[(ii)] The environmental moment domain contains $[-2,2]$.  On $(-2,2)$,
\begin{equation}
 \Lambda(s)=\log\bm{E} m_0^s
 \label{eq:standing-Lambda}
\end{equation}
is twice continuously differentiable, with
\begin{equation}
 \Lambda'(s)=\bm{E}_s\log m_0,
 \qquad
 \Lambda''(s)=\operatorname{Var}_s(\log m_0)>0.
 \label{eq:standing-Lambda-derivatives}
\end{equation}
In particular,
\begin{equation}
 \Lambda'(s)\geq\Lambda'(0)=\rho_0>0,
 \qquad 0\leq s<2,
 \label{eq:standing-positive-tilted-drift}
\end{equation}
and, for every compact $K\Subset(-2,2)$,
\begin{equation}
 0<\inf_{s\in K}\Lambda''(s)
 \leq\sup_{s\in K}\Lambda''(s)<\infty.
 \label{eq:standing-uniform-curvature}
\end{equation}
Consequently, for $s\in(0,2)$,
$\lambda(s):=\bm{E} m_0^s>1$, the $s$-tilted environment has positive
logarithmic drift, and the backward perpetuity in
\eqref{eq:infinite-perpetuity} converges almost surely and has a finite
$s$th moment.

\item[(iii)] The two standard random-environment $x\log x$ quantities are finite:
\begin{equation}
 \bm{E}\left[\frac{\xi_0\log^+\xi_0}{m_0}\right]<\infty,
 \qquad
 \bm{E}\left[\frac{\xi_0}{m_0}
 \log^+\left(\frac{\xi_0}{m_0}\right)\right]<\infty.
 \label{eq:standing-xlogx}
\end{equation}
Also,
\begin{equation}
 \bm{E}\log^+\frac1{1-p_0}<\infty.
 \label{eq:standing-survival-integrability}
\end{equation}
Hence the standard supercritical BPRE theorem gives
$\bm{P}(\mathcal S)>0$ and, if
\begin{equation}
 \Pi_n=\prod_{k=0}^{n-1}m_k,\qquad
 W_n=\frac{Z_n}{\Pi_n},
 \label{eq:standing-Wn}
\end{equation}
then $W_n$ converges almost surely to a finite random variable $W$ such
that
\begin{equation}
 \{W>0\}=\mathcal S
 \quad\text{modulo a $\bm{P}$-null set}.
 \label{eq:standing-W-survival}
\end{equation}
Consequently, $n^{-1}\log Z_n\to\rho_0$ almost surely on $\mathcal S$.

\item[(iv)] Let $K=[a,b]\Subset(0,1)$.  There is
$\delta\in(0,a)$ such that
\begin{align}
 \sup_{s\in K}
 \bm{E}\left[m_0^{s-1}\xi_0\log^+\xi_0\right]&<\infty,
 \label{eq:standing-below-one-a}\\
 \sup_{s\in K}
 \bm{E}\left[
 \left\{\bm{E}(\xi_0^{s/(s-\delta)}\mid\zeta_0)\right\}^{s-\delta}
 \right]&<\infty.
 \label{eq:standing-below-one-b}
\end{align}
There is also $\delta\in(0,1/2]$ such that
\begin{equation}
 \bm{E} m_0^{-\delta}
 +\bm{E}\left[(1+m_0^{-\delta})\xi_0^{1+\delta}\right]
 +\bm{E} Z_{0,1}^{1+\delta}<\infty.
 \label{eq:standing-at-one}
\end{equation}
Finally, if $K=[a,b]\Subset(1,2)$, then some $\eta>0$ satisfies
$b+\eta<2$ and
\begin{equation}
 \bm{E}\xi_0^{b+\eta}+\bm{E} Z_{0,1}^{b+\eta}<\infty.
 \label{eq:standing-above-one}
\end{equation}
For $s\in K$, Jensen's inequality gives
$\lambda(s)\geq(m^*)^s>m^*=\lambda(1)$.  Thus Assumption~\ref{ass:standing}
implies (H1)--(H3) in their respective ranges in Theorem~2.1 of
\cite{BuraczewskiDyszewski2022}.  Its nonlattice condition~(2.1) is imposed
separately in Assumption~\ref{ass:interior-petrov}.

\item[(v)] There are $p\in(1,2]$ and $s_0>0$, with
$2s_0<p-1$, such that
\begin{equation}
 \begin{gathered}
 [-s_0,2s_0]\subset(-2,2),
 \qquad
 \sup_{0\leq s\leq2s_0}\bm{E}_s m_0^{1-p}<1,
 \\
 \sup_{0\leq s\leq2s_0}
 \bm{E}_s\left(\frac{\xi_0}{m_0}\right)^p<\infty,
 \qquad
 \bm{E} Z_{0,1}^p<\infty.
 \end{gathered}
 \label{eq:standing-small-tilt}
\end{equation}
These are the small-tilt moment and contraction estimates used in the
zero-saddle analysis.
\end{longlist}
\end{lemma}

\begin{proof}
Conditional Jensen's inequality gives $m_0^2\leq\chi_2(\zeta_0)$.
Therefore
\[
 \bm{E} m_0^2\leq\bm{E}\chi_2(\zeta_0)=\bm{E}\xi_0^2<\infty,
 \qquad
 0\leq\bm{E}\sigma_0^2
 =\bm{E}\chi_2(\zeta_0)-\bm{E} m_0^2<\infty.
\]
The positive part of $\log m_0$ is integrable by $\bm{E} m_0^2<\infty$,
and its negative part is integrable by $\bm{E} m_0^{-2}<\infty$.
Jensen's inequality yields
\[
 \log m^*=\log\bm{E} m_0\geq\bm{E}\log m_0=\rho_0>0,
\]
while $\operatorname{Var}(m_0)>0$ gives the strict inequality in
\eqref{eq:standing-rstar-consequences}.  This proves part~\textup{(i)}.

For every $s\in[-2,2]$ and $x>0$,
$x^s\leq x^{-2}+x^2$.  Thus $\bm{E} m_0^s<\infty$ throughout that
interval.  On compact subintervals of $(-2,2)$, powers of
$|\log m_0|$ are dominated by slightly larger positive and negative
powers of $m_0$, so differentiation under the expectation is valid twice.
The formulas in \eqref{eq:standing-Lambda-derivatives} follow.  Since
$m_0$ is nonconstant, so is $\log m_0$, and the tilted variance is strictly
positive.  Convexity of $\Lambda$ and $\Lambda'(0)=\rho_0$ give
\eqref{eq:standing-positive-tilted-drift}; continuity and compactness give
\eqref{eq:standing-uniform-curvature}.  Also
$\Lambda(s)\geq s\rho_0>0$ for $s>0$, so $\lambda(s)>1$.  Under
$\bm{P}_s$,
\[
 \bm{E}_s m_0^{-s}=\lambda(s)^{-1}<1.
\]
Subadditivity for $s\leq1$ and Minkowski's inequality for $s>1$ now show
that the series defining $B_{s,\infty}$ has a finite $s$th moment; almost
sure convergence follows as well.  This proves part~\textup{(ii)}.

For $x\geq0$, $x(\log^+x)^2\leq C(1+x^2)$.  By Cauchy--Schwarz and
conditioning on $\zeta_0$,
\begin{align*}
 \bm{E}\left[\frac{\xi_0\log^+\xi_0}{m_0}\right]
 &\leq
 \left\{\bm{E}\frac{\xi_0}{m_0^2}\right\}^{1/2}
 \left\{\bm{E}\bigl[\xi_0(\log^+\xi_0)^2\bigr]\right\}^{1/2}\\
 &=\left\{\bm{E} m_0^{-1}\right\}^{1/2}
 \left\{\bm{E}\bigl[\xi_0(\log^+\xi_0)^2\bigr]\right\}^{1/2}<\infty.
\end{align*}
Furthermore,
\[
 \log^+\left(\frac{\xi_0}{m_0}\right)
 \leq\log^+\xi_0+\log^+(m_0^{-1}),
\]
and
\[
 \bm{E}\left[\frac{\xi_0}{m_0}\log^+(m_0^{-1})\right]
 =\bm{E}\log^+(m_0^{-1})<\infty.
\]
This proves \eqref{eq:standing-xlogx}.  Conditional Cauchy--Schwarz also
gives
\[
 m_0^2
 =\left\{\bm{E}(\xi_0\mathbf 1_{\{\xi_0>0\}}\mid\zeta_0)\right\}^2
 \leq(1-p_0)\chi_2(\zeta_0).
\]
Consequently,
\[
 \log^+\frac1{1-p_0}
 \leq\log^+\chi_2(\zeta_0)+2\log^+(m_0^{-1}),
\]
whose expectation is finite.  Thus \citet[Corollary~6.3]{Tanny1977} gives
positive quenched survival probability for one founder. For the
martingale criterion, see \cite{AthreyaKarlin1971b,Tanny1988,KerstingVatutin2017}.
Specifically, apply
\citet[Theorem~7.1]{LyonsPemantlePeres1995}, since the size-biased offspring log
moment is $\bm{E}[\xi_0\log^+\xi_0/m_0]$. For a fixed
number of founders, the population is the sum of their lineages in the
common environment. Its martingale limit is positive precisely when at
least one lineage survives, up to a null set. Conditioning on the finite,
independent $Z_0$ gives the assertion for the random initial population.
Finally, on
$\mathcal S$, $W_n\to W\in(0,\infty)$ and the strong law gives
$n^{-1}\log\Pi_n\to\rho_0$, which proves part~\textup{(iii)}.

We next verify the local moment statements.  Let $K=[a,b]\Subset(0,1)$
and choose $0<\delta<a/2$.  Uniformly for $s\in K$, Cauchy--Schwarz gives
\begin{align*}
 \bm{E}[m_0^{s-1}\xi_0\log^+\xi_0]
 &\leq
 \{\bm{E}[m_0^{2s-2}\xi_0]\}^{1/2}
 \{\bm{E}[\xi_0(\log^+\xi_0)^2]\}^{1/2}\\
 &=\{\bm{E} m_0^{2s-1}\}^{1/2}
 \{\bm{E}[\xi_0(\log^+\xi_0)^2]\}^{1/2}<\infty.
\end{align*}
Put $r_s=s/(s-\delta)$.  Then $1<r_s\leq2$, and conditional Lyapunov's
inequality gives
\[
 \left\{\bm{E}(\xi_0^{r_s}\mid\zeta_0)\right\}^{s-\delta}
 \leq\chi_2(\zeta_0)^{s/2}.
\]
This proves \eqref{eq:standing-below-one-a}--
\eqref{eq:standing-below-one-b}.

For $0<\delta\leq1/2$, conditional interpolation between the first and
second moments gives
\[
 \bm{E}(\xi_0^{1+\delta}\mid\zeta_0)
 \leq m_0^{1-\delta}\chi_2(\zeta_0)^\delta.
\]
Therefore
\[
 m_0^{-\delta}\bm{E}(\xi_0^{1+\delta}\mid\zeta_0)
 \leq m_0^{1-2\delta}\chi_2(\zeta_0)^\delta
 \leq\chi_2(\zeta_0)^{1/2},
\]
and \eqref{eq:standing-at-one} follows after choosing any sufficiently
small $\delta>0$.  The assertion above one follows by selecting
$\eta>0$ with $b+\eta<2$ and using the standing second moments.  This
proves part~\textup{(iv)}.

It remains to prove the small-tilt statement.  Choose
$\delta\in(0,1/2)$ sufficiently small and then $s_0>0$ so that
$2s_0<\delta$.  Continuity of $\Lambda'$ at zero and
$\Lambda'(0)=\rho_0>0$ imply
\[
 \sup_{0\leq s\leq2s_0}\bm{E}_s m_0^{-\delta}
 =\sup_{0\leq s\leq2s_0}
 \exp\{\Lambda(s-\delta)-\Lambda(s)\}<1.
\]
Set $p=1+\delta$.  The same conditional interpolation as above gives
\begin{align*}
 \bm{E}_s\left(\frac{\xi_0}{m_0}\right)^p
 &=\frac{\bm{E}[m_0^{s-p}\chi_p(\zeta_0)]}{\bm{E} m_0^s}\\
 &\leq
 \frac{\bm{E}[m_0^{s-2\delta}\chi_2(\zeta_0)^\delta]}
 {\bm{E} m_0^s}.
\end{align*}
The denominator is bounded away from zero uniformly in
$0\leq s\leq2s_0$.  Since $s-2\delta\in[-2\delta,0)$,
\[
 m_0^{s-2\delta}\leq1+m_0^{-2\delta}.
\]
H\"older's inequality yields
\[
 \bm{E}[m_0^{-2\delta}\chi_2(\zeta_0)^\delta]
 \leq
 \{\bm{E} m_0^{-2\delta/(1-\delta)}\}^{1-\delta}
 \{\bm{E}\chi_2(\zeta_0)\}^{\delta}<\infty,
\]
because $2\delta/(1-\delta)\leq2$ after decreasing $\delta$ if necessary.
Finally, $p\leq2$ and the standing second moment give
$\bm{E} Z_{0,1}^p<\infty$.  This proves
\eqref{eq:standing-small-tilt} and part~\textup{(v)}.
\end{proof}

The nonlattice condition in Assumption~\ref{ass:interior-petrov} enters
only the interior precise-deviation estimate. The zero-saddle and Gaussian
results use the standing second-moment framework.

\subsection{Observation windows and the oracle ancestral statistic}

Let $J_n$ be the number of independent replicates observed through generation
$n$, and assume throughout that $J_n\to\infty$.  The fixed-replicate problem
has a different mathematical structure and is not considered here.  Let
$\tau_n\in\{0,\ldots,n\}$ be the deterministic first observed generation.  Put
\[
 d_n=n-\tau_n.
\]
The three observation schemes considered in the earlier inferential work
reduce, for the oracle probability problem, to the two asymptotic window
classes
\[
 d_n\longrightarrow d\in\mathbb{N}_0,
 \qquad\text{or}\qquad
 d_n\longrightarrow\infty.
\]
The two classes cover both fixed and diverging starting generations; any
further distinction is introduced only when required by a proof.

Define
\begin{equation}
 \mathcal{N}_n^*=\sum_{\ell=\tau_n}^{n}(m^*)^\ell
 =(m^*)^n\sum_{r=0}^{d_n}(m^*)^{-r},
 \qquad
 c_d=\left(\sum_{r=0}^{d}(m^*)^{-r}\right)^{-1},
 \label{eq:normalization}
\end{equation}
where
\[
 c_\infty=\frac{m^*-1}{m^*}.
\]
For one replicate, let
\begin{equation}
 X_{n,j}=\frac{1}{\mathcal{N}_n^*}\sum_{\ell=\tau_n}^{n}Z_{\ell,j},
 \label{eq:row-variable}
\end{equation}
and define the replicated oracle ancestral average by
\begin{equation}
 A_n=\frac1{J_n}\sum_{j=1}^{J_n}X_{n,j}.
 \label{eq:ancestral-average}
\end{equation}
Since $\bm{E} Z_{\ell,j}=m_A(m^*)^\ell$,
\begin{equation}
 \bm{E} X_{n,j}=\bm{E} A_n=m_A.
 \label{eq:unbiased}
\end{equation}

The inferential paper replaces $m^*$ in \eqref{eq:normalization} by an
estimator.  No such replacement is made here: the object of the present paper
is the probability law of the oracle array \eqref{eq:ancestral-average}.

\subsection{Product--martingale--perpetuity factorization}

For the $j$th replicate, define
\[
 \Pi_{n,j}=\prod_{k=0}^{n-1}m_{k,j},
 \qquad
 W_{n,j}=\frac{Z_{n,j}}{\Pi_{n,j}},
 \qquad
 \Pi_{0,j}=1.
\]
Conditional on the environmental sequence, $\{W_{n,j}\}_{n\geq0}$ is the
usual nonnegative branching martingale.  Also set
\begin{equation}
 S_{n,j}=\log\frac{\Pi_{n,j}}{(m^*)^n}
 =\sum_{k=0}^{n-1}\log\frac{m_{k,j}}{m^*}.
 \label{eq:environmental-walk}
\end{equation}

\begin{proposition}[Exact factorization]
\label{prop:factorization}
For every $n$ and $j$,
\begin{equation}
 X_{n,j}=e^{S_{n,j}}H_{n,j},
 \label{eq:factorization}
\end{equation}
where
\begin{equation}
 H_{n,j}=c_{d_n}\sum_{r=0}^{d_n}
 \frac{W_{n-r,j}}{\prod_{k=n-r}^{n-1}m_{k,j}}.
 \label{eq:window-multiplier}
\end{equation}
An empty product is equal to one.
\end{proposition}

\begin{proof}
By \eqref{eq:normalization},
\[
 X_{n,j}=\frac{c_{d_n}}{(m^*)^n}
 \sum_{r=0}^{d_n}Z_{n-r,j}.
\]
Since
\[
 Z_{n-r,j}=W_{n-r,j}\Pi_{n-r,j}
 =\Pi_{n,j}\frac{W_{n-r,j}}
 {\prod_{k=n-r}^{n-1}m_{k,j}},
\]
the assertion follows from
$\Pi_{n,j}/(m^*)^n=e^{S_{n,j}}$.
\end{proof}

The multiplier $H_{n,j}$ and the product $e^{S_{n,j}}$ use the same
environmental sequence. The block decomposition below accounts for their
possible dependence.

\section{Environmental tilting and the window profile}
\label{sec:tilting}

Let
\[
 \mathcal I=\{s\in\mathbb{R}:m_s^*<\infty\}^{\circ}
\]
be the interior of the moment domain of $m_0$. Define $\Lambda$ and $\psi$
throughout the finite moment domain, including $s=2$, and $h$ on $\mathcal I$
by
\begin{equation}
 \Lambda(s)=\log m_s^*,
 \qquad
 \psi(s)=\Lambda(s)-s\log m^*,
 \qquad
 h(s)=s\psi'(s)-\psi(s).
 \label{eq:cumulants}
\end{equation}
Then $\psi(1)=0$ and
\begin{equation}
 \psi(2)=\log r^{*2}.
 \label{eq:psi2}
\end{equation}

For each $\alpha$ with $m_\alpha^*<\infty$, define $\bm{P}_\alpha$ on the
canonical space of one replicate as the law of the model in
Section~\ref{sec:model} with i.i.d.\ environments of marginal law
$m(\zeta)^\alpha\bm{P}(\zeta_0\in d\zeta)/m_\alpha^*$, where
$m(\zeta)=\chi_1(\zeta)$. Use the same independent ancestor law and the
same conditional offspring kernels. This defines the law on
$\mathcal{F}_\infty=\sigma(\bigcup_n\mathcal{F}_n)$, with finite-generation densities
\begin{equation}
 \frac{d\bm{P}_\alpha}{d\bm{P}}\bigg|_{\mathcal{F}_n}
 =\frac{\Pi_n^\alpha}{(m_\alpha^*)^n}
 =\exp\{\alpha S_n-n\psi(\alpha)\},
 \label{eq:alpha-tilt}
\end{equation}
with the replicate index suppressed.  The densities form a martingale since
$m_n$ is independent of $\mathcal{F}_n$. Under $\bm{P}_\alpha$, the environmental means are independent
and identically distributed, with
\[
 \bm{P}_\alpha(m_0\in da)
 =\frac{a^\alpha}{m_\alpha^*}\bm{P}(m_0\in da).
\]
Define $W_\infty:=\limsup_{n\to\infty}W_n$ pathwise. Under each
tilt used below, the nonnegative martingale $W_n$ converges almost surely to
this finite limit.
Let $M_{\alpha,1},M_{\alpha,2},\ldots$ be independent copies of the
environmental mean under this tilted law.

For $d\in\mathbb{N}_0$, define the finite backward perpetuity
\begin{equation}
 B_{\alpha,d}=c_d\sum_{r=0}^{d}
 \prod_{i=1}^{r}M_{\alpha,i}^{-1}.
 \label{eq:finite-perpetuity}
\end{equation}
For a diverging observation window, define
\begin{equation}
 B_{\alpha,\infty}=c_\infty\sum_{r=0}^{\infty}
 \prod_{i=1}^{r}M_{\alpha,i}^{-1}.
 \label{eq:infinite-perpetuity}
\end{equation}
For every $\alpha\in(0,2)$, Lemma~\ref{lem:standing-consequences}
gives
\[
 \bm{E}_\alpha\log M_{\alpha,1}=\Lambda'(\alpha)>0.
\]
Hence the series in \eqref{eq:infinite-perpetuity} converges almost surely by
the root test.  The broader random-recursion and implicit-renewal framework
includes Kesten and Goldie \citeyearpar{Kesten1973,Goldie1991}; moment and tail results
for perpetuities and SFPEs relevant here include
\cite{AlsmeyerIksanovRoesler2009,CollamoreVidyashankar2013}.  It satisfies the
stochastic fixed-point equation
\begin{equation}
 B_{\alpha,\infty}\overset{d}=
 c_\infty+M_{\alpha,1}^{-1}B_{\alpha,\infty}^{\prime},
 \label{eq:sfpe}
\end{equation}
where $B_{\alpha,\infty}^{\prime}$ is a copy of $B_{\alpha,\infty}$
independent of $M_{\alpha,1}$.

The branching contribution is described by the normalized moment profile
\begin{equation}
 c_Z(\alpha)=\lim_{n\to\infty}
 \frac{\bm{E}[Z_n^\alpha]}{(m_\alpha^*)^n},
 \label{eq:cz}
\end{equation}
whenever the limit exists in $(0,\infty)$.  The master window profile is
\begin{equation}
 \mathcal{C}_d(\alpha)=c_Z(\alpha)
 \bm{E}_\alpha[B_{\alpha,d}^\alpha],
 \qquad d\in\mathbb{N}_0\cup\{\infty\}.
 \label{eq:master-constant}
\end{equation}
The compact-uniform BPRE moment and product estimates required below are
consequences of Assumption~\ref{ass:standing} and are proved in
Proposition~\ref{prop:uniform-interior-bpre}.  The only additional hypothesis
retained for the interior precise-deviation argument is the theorem-specific
Petrov condition stated in Assumption~\ref{ass:interior-petrov}.

\begin{remark}[Second-order endpoint]
\label{rem:alpha-two}
Proposition~\ref{prop:profile-at-two} proves that
\[
 \mathcal{C}_d(2)=\sigma_F^2(d),
 \qquad
 \mathcal{C}_\infty(2)=\sigma_I^2,
\]
where $\sigma_F^2(d)$ and $\sigma_I^2$ denote the oracle Gaussian variances
for finite and diverging windows, respectively, in
\citet[Lemma~2.4]{JiangVidyashankar2025}.
\end{remark}

\subsection{Uniform control of the backward perpetuity}

The next lemma uses only the diagonal moment that corresponds to the tilted
law.  In particular, it does not require $m_0>1$ almost surely or moments of
all negative powers of $m_0$.

\begin{lemma}[Perpetuity profile and window convergence]
\label{lem:perpetuity-profile}
Under Assumption~\ref{ass:standing}, let $K\Subset(0,2)$.  Then there are constants
$C_K<\infty$ and $\vartheta_K\in(0,1)$ such that
\begin{equation}
 \sup_{s\in K}
 \bm{E}_s\left|B_{s,d}-B_{s,\infty}\right|^s
 \leq C_K\vartheta_K^d,
 \qquad d\geq0.
 \label{eq:perpetuity-rate}
\end{equation}
Moreover,
\begin{equation}
 \sup_{s\in K}\bm{E}_s B_{s,\infty}^s<\infty,
 \qquad
 \sup_{s\in K}
 \left|
 \bm{E}_sB_{s,d}^s-\bm{E}_sB_{s,\infty}^s
 \right|\longrightarrow0,
 \label{eq:perpetuity-alpha-uniform}
\end{equation}
and the map
$s\mapsto\bm{E}_sB_{s,d}^s$ is continuous on $K$ for every
$d\in\mathbb{N}_0\cup\{\infty\}$.
\end{lemma}

\begin{proof}
Let $P_{s,r}=\prod_{i=1}^rM_{s,i}^{-1}$.  Since
$\rho_0=\Lambda'(0)>0$ and $\Lambda$ is convex,
\[
 \lambda_K:=\inf_{s\in K}\lambda(s)>1.
\]
The change of measure gives
\[
 \bm{E}_s P_{s,r}^s=\lambda(s)^{-r}.
\]
For $0<s\leq1$, subadditivity yields
\[
 \bm{E}_s\left(\sum_{r>d}P_{s,r}\right)^s
 \leq\sum_{r>d}\lambda(s)^{-r}.
\]
For $s>1$, Minkowski's inequality gives
\[
 \left\|\sum_{r>d}P_{s,r}\right\|_{s,\bm{P}_s}
 \leq\sum_{r>d}\lambda(s)^{-r/s}.
\]
Both bounds decrease geometrically, uniformly for $s\in K$.  Combining them
with the geometric convergence of $c_d$ to $c_\infty$ proves
\eqref{eq:perpetuity-rate} and the first assertion in
\eqref{eq:perpetuity-alpha-uniform}.  If $s\leq1$, use
$|x^s-y^s|\leq|x-y|^s$; if $s>1$, use
\[
 |x^s-y^s|
 \leq s|x-y|(x^{s-1}+y^{s-1})
\]
and H\"older's inequality.  This proves the second assertion in
\eqref{eq:perpetuity-alpha-uniform}.  For finite $d$, continuity follows by
writing the tilted expectation under the original environmental law.  The
uniform convergence as $d\to\infty$ gives continuity for $d=\infty$.
\end{proof}

\section{Sharp tails for one ancestral window}
\label{sec:sharp-tail}

For $0\leq a\leq b$, write $\Pi_{a,b}=\prod_{i=a}^{b-1}m_i$, with
$\Pi_{a,a}=1$. Remove the normalization $(m^*)^n$ by setting
\begin{equation}
 T_n=(m^*)^nX_{n,1}
 =c_{d_n}\sum_{r=0}^{d_n}Z_{n-r,1}.
 \label{eq:raw-window}
\end{equation}
Also write
\[
 \lambda(s)=m_s^*=e^{\Lambda(s)},
 \qquad
 \rho(s)=\Lambda'(s),
 \qquad
 \sigma^2(s)=\Lambda''(s).
\]
Notice that
\begin{equation}
 h(s)=s\rho(s)-\Lambda(s)
 \quad\text{and}\quad
 \psi'(s)=\rho(s)-\log m^*.
 \label{eq:raw-normalized-cumulants}
\end{equation}

Recall that $\xi_0$ is the generic one-parent offspring variable, so that
\[
 \bm{P}(\xi_0=k\mid\zeta_0)=p(k\mid\zeta_0),
 \qquad
 \bm{E}(\xi_0\mid\zeta_0)=m_0.
\]
The next proposition supplies the one-replicate estimates needed for a
compactly moving interior saddle.  It is proved directly from the standing
block, including the case of a random initial population; replication enters
only after these row-wise estimates have been established.

\begin{proposition}[Compact-uniform tilted-martingale estimates]
\label{prop:uniform-interior-bpre}
Under Assumption~\ref{ass:standing}, let $K\Subset(0,2)$.  There are
constants $C_K<\infty$ and $\vartheta_K\in(0,1)$ such that
\begin{equation}
 \sup_{s\in K}\bm{E}_s|W_\infty-W_n|^s
 \leq C_K\vartheta_K^n,
 \qquad n\geq0,
 \label{eq:uniform-W-s-rate}
\end{equation}
and
\begin{equation}
 \sup_{n\geq0}\sup_{s\in K}\bm{E}_sW_n^s<\infty.
 \label{eq:uniform-W-s-moments}
\end{equation}
Define
\begin{equation}
 c_Z(s)=\bm{E}_sW_\infty^s,
 \qquad s\in K,
 \label{eq:cz-tilted-limit}
\end{equation}
then $c_Z$ is positive and continuous on $K$, and, after changing the
constants if necessary,
\begin{equation}
 \sup_{s\in K}
 \left|
 \lambda(s)^{-n}\bm{E} Z_n^s-c_Z(s)
 \right|
 \leq C_K\vartheta_K^n.
 \label{eq:uniform-cz-rate}
\end{equation}
Moreover, uniformly for $s\in K$ and $0\leq k<j$,
\begin{equation}
 \bm{E}|Z_j-Z_k\Pi_{k,j}|^s
 \leq C_K\vartheta_K^k\lambda(s)^j.
 \label{eq:uniform-product-approximation-moment}
\end{equation}
\end{proposition}

\begin{proof}
It is enough to prove the assertions on a neighborhood of each point of
$K$ and then use a finite covering argument.  Fix $s_0\in K$ and put
\[
 p=1+\frac{s_0}{2}.
\]
Then $1<p<2$ and $p>s_0$.  Choose a compact neighborhood
$U=[u,v]\Subset(0,2)$ of $s_0$ so small that
\begin{equation}
 0<u\leq s\leq v<p,
 \qquad 0<s+1-p<s,
 \qquad s\in U,
 \label{eq:local-p-window}
\end{equation}
and
\begin{equation}
 -2<\frac{s+2-2p}{2-p}<2,
 \qquad s\in U.
 \label{eq:local-holder-power}
\end{equation}

We first verify a uniform $L^p$ contraction under the tilted laws.  Since
$\Lambda$ is strictly increasing on $[0,2)$, condition
\eqref{eq:local-p-window} gives
\begin{equation}
 \kappa_U
 :=\sup_{s\in U}\bm{E}_s m_0^{1-p}
 =\sup_{s\in U}\frac{\lambda(s+1-p)}{\lambda(s)}<1.
 \label{eq:local-tilted-contraction}
\end{equation}
Let $\chi_p(\zeta_0)=\bm{E}(\xi_0^p\mid\zeta_0)$.  Conditional interpolation
between the first and second moments gives
\begin{equation}
 \chi_p(\zeta_0)
 \leq m_0^{2-p}\chi_2(\zeta_0)^{p-1}.
 \label{eq:conditional-p-interpolation}
\end{equation}
Consequently,
\begin{align}
 \bm{E}_s\left(\frac{\xi_0}{m_0}\right)^p
 &=\frac{\bm{E}[m_0^{s-p}\chi_p(\zeta_0)]}{\lambda(s)}\notag\\
 &\leq\frac{\bm{E}[m_0^{s+2-2p}\chi_2(\zeta_0)^{p-1}]}{\lambda(s)}\notag\\
 &\leq\frac{
 \{\bm{E} m_0^{r(s,p)}\}^{2-p}
 \{\bm{E}\chi_2(\zeta_0)\}^{p-1}}
 {\lambda(s)},
 \qquad
 r(s,p)=\frac{s+2-2p}{2-p},
 \label{eq:uniform-normalized-offspring-p}
\end{align}
where the last inequality is H\"older's inequality with conjugate exponents
$(2-p)^{-1}$ and $(p-1)^{-1}$.  By
\eqref{eq:local-holder-power}, Assumption~\ref{ass:standing}, and
Lemma~\ref{lem:standing-consequences}, the right-hand side is bounded
uniformly for $s\in U$.  Thus
\begin{equation}
 M_U:=\sup_{s\in U}\bm{E}_s
 \left(\frac{\xi_0}{m_0}\right)^p<\infty.
 \label{eq:normalized-offspring-p-bound}
\end{equation}

With the filtration of Section~\ref{sec:model}, set
\[
 D_{n+1}=W_{n+1}-W_n
 =\frac{Z_{n+1}-m_nZ_n}{\Pi_nm_n}.
\]
Under $\bm{P}_s$, the conditional offspring law given the environment is
unchanged, so $\{W_n\}_{n\geq0}$ remains a nonnegative martingale.  Hence,
conditionally on
$\mathcal F_n\vee\sigma(\zeta_n)$, the von Bahr--Esseen inequality \citeyearpar[Theorem~2]{vonBahrEsseen1965} yields
\begin{equation}
 \bm{E}_s\left(|D_{n+1}|^p\mid
 \mathcal F_n\vee\sigma(\zeta_n)\right)
 \leq C_p\frac{Z_n}{\Pi_n^pm_n^p}
 \sum_{u\geq0}|u-m_n|^p p(u\mid\zeta_n).
 \label{eq:increment-vbe}
\end{equation}
The current environment is independent of the past under every tilted law,
and conditioning first on $Z_0$ and the environments gives
\begin{equation}
 \bm{E}_s\frac{Z_n}{\Pi_n^p}
 =m_A\left(\bm{E}_s m_0^{1-p}\right)^n.
 \label{eq:tilted-Z-over-product}
\end{equation}
Also,
\[
 m_0^{-p}\bm{E}(|\xi_0-m_0|^p\mid\zeta_0)
 \leq C_p\left\{1+
 \bm{E}[(\xi_0/m_0)^p\mid\zeta_0]\right\}.
\]
Combining this bound with
\eqref{eq:local-tilted-contraction}--\eqref{eq:tilted-Z-over-product} gives
\begin{equation}
 \sup_{s\in U}\bm{E}_s|D_{n+1}|^p
 \leq C_U\kappa_U^n.
 \label{eq:increment-geometric-p}
\end{equation}

For $1<p\leq2$, the martingale-difference inequality \citep[Theorem~2.10]{HallHeyde1980} and
\eqref{eq:increment-geometric-p} imply, for $\ell>n$,
\begin{equation}
 \sup_{s\in U}\bm{E}_s|W_\ell-W_n|^p
 \leq C_p\sum_{k=n}^{\ell-1}
 \sup_{s\in U}\bm{E}_s|D_{k+1}|^p
 \leq C_U\kappa_U^n.
 \label{eq:uniform-W-Cauchy-p}
\end{equation}
Thus $W_n$ converges in $L^p(\bm{P}_s)$, uniformly for $s\in U$, to its
nonnegative martingale limit $W_\infty$, and
\begin{equation}
 \sup_{s\in U}\bm{E}_s|W_\infty-W_n|^p
 \leq C_U\kappa_U^n.
 \label{eq:uniform-W-p-rate}
\end{equation}
Since $p<2$, the standing second moment of $Z_0=W_0$ and
\eqref{eq:uniform-W-Cauchy-p} also give
\begin{equation}
 \sup_{n\geq0}\sup_{s\in U}\bm{E}_sW_n^p<\infty,
 \qquad
 \sup_{s\in U}\bm{E}_sW_\infty^p<\infty.
 \label{eq:uniform-W-p-moments}
\end{equation}

We now pass from the fixed $p$th moment to the varying $s$th moment.  Put
$\underline s=\inf U>0$.  By Lyapunov's inequality and
\eqref{eq:uniform-W-p-rate}, for $s\in U$,
\[
 \bm{E}_s|W_\infty-W_n|^s
 \leq
 \left\{\bm{E}_s|W_\infty-W_n|^p\right\}^{s/p}
 \leq(C_U\kappa_U^n)^{s/p}.
\]
Since $s\geq\underline s$ and $0<\kappa_U<1$,
\begin{equation}
 \sup_{s\in U}\bm{E}_s|W_\infty-W_n|^s
 \leq \max\{1,C_U\}
 \left(\kappa_U^{\underline s/p}\right)^n.
 \label{eq:uniform-W-s-local}
\end{equation}
This is the point at which the fact that $U$ is bounded away from zero is
used.  Equation~\eqref{eq:uniform-W-s-local}, together with
\eqref{eq:uniform-W-p-moments}, proves the local versions of
\eqref{eq:uniform-W-s-rate} and \eqref{eq:uniform-W-s-moments}.

The change-of-measure identity
\begin{equation}
 \lambda(s)^{-n}\bm{E} Z_n^s=\bm{E}_sW_n^s
 \label{eq:tilted-moment-identity}
\end{equation}
is exact.  For $0<s\leq1$,
\[
 |x^s-y^s|\leq|x-y|^s,
\]
so \eqref{eq:uniform-W-s-local} gives the desired geometric convergence of
$\bm{E}_sW_n^s$.  For $1<s<p$,
\[
 |x^s-y^s|
 \leq s|x-y|(x^{s-1}+y^{s-1}).
\]
If $U\cap(1,p)\ne\varnothing$, H\"older's inequality and
\eqref{eq:uniform-W-p-moments} give
\begin{equation}
 \sup_{s\in U\cap(1,p)}
 |\bm{E}_sW_n^s-\bm{E}_sW_\infty^s|
 \leq C_U
 \sup_{s\in U}\|W_n-W_\infty\|_{p,\bm{P}_s}
 \leq C_U\kappa_U^{n/p}.
 \label{eq:uniform-s-moment-convergence-local}
\end{equation}
Combining the two ranges of $s$ with
\eqref{eq:tilted-moment-identity} proves the local version of
\eqref{eq:uniform-cz-rate}.

For each fixed $n$, the map
$s\mapsto\lambda(s)^{-n}\bm{E} Z_n^s$ is continuous on $U$.  To see this,
observe that $\bm{E} Z_n^2<\infty$ by the second-moment recursion
\eqref{eq:second-moment-recursion}, hence $\bm{E} Z_n^p<\infty$.  Since
$v<p$, the family $\{Z_n^s:s\in U\}$ is dominated by $1+Z_n^p$, and
continuity follows by dominated convergence.  The uniform convergence just
proved therefore shows that $c_Z$ is continuous on $U$.  Moreover,
\eqref{eq:uniform-W-p-rate} implies $L^1(\bm{P}_s)$ convergence, uniformly on
$U$, and hence
\[
 \bm{E}_sW_\infty=\bm{E}_sW_0=m_A>0.
\]
Thus $\bm{P}_s(W_\infty>0)>0$ and $c_Z(s)=\bm{E}_sW_\infty^s>0$ for every
$s\in U$.

Finally, the product approximation follows from the exact identity
\begin{equation}
 Z_j-Z_k\Pi_{k,j}=\Pi_j(W_j-W_k).
 \label{eq:exact-product-martingale-identity}
\end{equation}
Changing measure through generation $j$ gives
\begin{equation}
 \lambda(s)^{-j}\bm{E}|Z_j-Z_k\Pi_{k,j}|^s
 =\bm{E}_s|W_j-W_k|^s.
 \label{eq:product-change-of-measure}
\end{equation}
Using \eqref{eq:uniform-W-s-local} twice, together with subadditivity when
$s\leq1$ and the elementary two-term inequality when $s>1$, yields
\[
 \sup_{s\in U}\bm{E}_s|W_j-W_k|^s
 \leq C_U\vartheta_U^k,
 \qquad 0\leq k<j,
\]
for some $\vartheta_U\in(0,1)$.  Equations
\eqref{eq:product-change-of-measure} and the last display prove the local
version of \eqref{eq:uniform-product-approximation-moment}.

The neighborhoods $U$ constructed above cover $K$.  A finite subcover and
the maximum of the corresponding constants give
\eqref{eq:uniform-W-s-rate}--\eqref{eq:uniform-product-approximation-moment}
on $K$.  Since $K\Subset(0,2)$, the same argument can first be applied to a
slightly larger compact interval $K^+\Subset(0,2)$ whose interior contains
$K$.
\end{proof}

\begin{corollary}[Interior moment and product bounds]
\label{cor:interior-bpre-bounds}
Under Assumption~\ref{ass:standing}, let $K\Subset(0,2)$.  There are
$\eta>0$, $C_K<\infty$, and $\vartheta_K\in(0,1)$ such that, uniformly for
$\alpha\in K$, $s\in[\alpha,\alpha+\eta]$, and $n\geq0$,
\begin{equation}
 \bm{E} Z_n^s\leq C_K\lambda(s)^n.
 \label{eq:interior-moment-envelope}
\end{equation}
Moreover,
\begin{equation}
 0<\inf_{s\in K}c_Z(s)
 \leq\sup_{s\in K}c_Z(s)<\infty,
 \label{eq:interior-cz-bounds}
\end{equation}
and, uniformly for $\alpha\in K$, $0\leq k<j$, and $u>0$,
\begin{equation}
 \bm{P}\left(
 |Z_j-Z_k\Pi_{k,j}|>u
 \right)
 \leq C_K\vartheta_K^k\lambda(\alpha)^ju^{-\alpha}.
 \label{eq:interior-product-approximation}
\end{equation}
\end{corollary}

\begin{proof}
Choose a compact interval $K^+\Subset(0,2)$ whose interior contains $K$ and
then choose $\eta>0$ so that $[\alpha,\alpha+\eta]\subset K^+$ for every
$\alpha\in K$.  Apply Proposition~\ref{prop:uniform-interior-bpre} on $K^+$.
The identity
\[
 \lambda(s)^{-n}\bm{E} Z_n^s=\bm{E}_sW_n^s
\]
and \eqref{eq:uniform-W-s-moments} give
\eqref{eq:interior-moment-envelope}.  Positivity and continuity of $c_Z$,
together with compactness of $K$, give \eqref{eq:interior-cz-bounds}.  Finally,
Markov's inequality applied to
\eqref{eq:uniform-product-approximation-moment}, with $s=\alpha$, gives
\eqref{eq:interior-product-approximation}.
\end{proof}

\begin{remark}[Relation with the fixed-saddle BPRE estimates]
\label{rem:fixed-saddle-comparison}
For a BPRE initiated by one ancestor and a fixed saddle,
Buraczewski and Dyszewski~\citeyearpar{BuraczewskiDyszewski2022} obtain the
corresponding normalized-moment and product estimates under separate
conditions below, at, and above one. Part~\textup{(iv)} of
Lemma~\ref{lem:standing-consequences} verifies that those local moment requirements follow from the common standing
block adopted here for the full phase diagram.  Proposition
\ref{prop:uniform-interior-bpre} supplies the two extensions used in the
present paper: a random initial population and compact-uniform control for a
moving saddle.  The number of replicates does not enter this proposition; it
enters only when the resulting one-replicate tail is aggregated over the
$J_n$ independent rows.
\end{remark}

\begin{assumption}[Interior Petrov condition]
\label{ass:interior-petrov}
The law of $\log m_0$ is nonlattice, meaning that
$\bm{P}(\log m_0\in a+b\mathbb Z)<1$ for every $a\in\mathbb{R}$ and $b>0$.
\end{assumption}

The conclusions of Proposition
\ref{prop:uniform-interior-bpre} and Corollary
\ref{cor:interior-bpre-bounds} hold for both lattice and nonlattice laws.
Assumption~\ref{ass:interior-petrov} enters the Petrov prefactor.

The environmental product will be used with a logarithmic boundary block whose
law may have an atom at zero and need not be integer valued.  We first record the
compact-uniform form of the classical Petrov estimate used in the argument.

\begin{lemma}[Uniform Petrov estimate for the environmental product]
\label{lem:uniform-environment-petrov}
Under Assumptions~\ref{ass:standing} and \ref{ass:interior-petrov}, let
$K\Subset(0,2)$.  If $c_N\geq0$ and $c_N\to0$, then
\begin{equation}
 \sup_{s\in K}\sup_{|v|\leq c_N\sqrt N}
 \left|
 s\sigma(s)\sqrt{2\pi N}\,
 e^{Nh(s)+sv}
 \bm{P}\left(\Pi_N>e^{N\rho(s)+v}\right)-1
 \right|\longrightarrow0.
 \label{eq:uniform-environment-petrov}
\end{equation}
\end{lemma}

\begin{proof}
By Lemma~\ref{lem:standing-consequences}, $\rho(K)$ is a compact subset of
the interior Cram\'er range above $\bm{E}\log m_0$, and
$\inf_{s\in K}\sigma^2(s)>0$.  Apply Petrov's nonlattice theorem
\citeyearpar[Theorem~2, (2.10)--(2.12)]{Petrov1965} at level $\rho(s)$ with
displacement $v/N$.  Its expansion is uniform in both parameters and gives
\[
 \bm{P}(\Pi_N>e^{N\rho(s)+v})
 =\frac{\exp\{-Nh(s)-sv+O(v^2/N)\}}{s\sigma(s)\sqrt{2\pi N}}\{1+o(1)\}.
\]
Since $v^2/N\leq c_N^2\to0$, this proves
\eqref{eq:uniform-environment-petrov}.  For the
uniform displacement estimate see also \citet[Section~2]{BuraczewskiDamekZienkiewicz2018},
and for the fixed-saddle version see \citet[Lemma~3.4, (3.17)]{BuraczewskiDyszewski2022}.
\end{proof}

The next lemma extends the logarithmic-boundary perturbation in Lemma~3.6 of
Buraczewski and Dyszewski~\citeyearpar{BuraczewskiDyszewski2022}.  Their boundary
variable is integer valued and hence is either zero or at least one.  Here the
boundary variable may take arbitrary positive values.  The proof therefore
controls both its upper and lower tails under the relevant power bias before
applying Lemma~\ref{lem:uniform-environment-petrov}.

\begin{lemma}[Petrov estimate with a logarithmic boundary block]
\label{lem:petrov-perturbation}
Under Assumptions~\ref{ass:standing} and \ref{ass:interior-petrov}, let
$K\Subset(0,2)$ and let $0\leq j_n<n$ satisfy
\[
 \sup_n\frac{j_n}{1+\log n}<\infty.
\]
For each $n$, let $G_n\geq0$ be independent of $\Pi_{j_n,n}$.  Put
\[
 g_n(s)=\lambda(s)^{-j_n}\bm{E} G_n^s,
 \qquad s\in K,
\]
and suppose that, for a continuous function $g:K\to(0,\infty)$,
\begin{equation}
 \sup_{s\in K}|g_n(s)-g(s)|\longrightarrow0,
 \qquad
 0<\inf_{s\in K}g(s)\leq\sup_{s\in K}g(s)<\infty.
 \label{eq:generic-boundary-profile}
\end{equation}
Assume also that there are $\eta>0$, $C<\infty$, and $\kappa<\infty$ such
that $\sup K+\eta<2$ and
\begin{equation}
 \bm{E} G_n^u\leq C(1+n)^\kappa\lambda(u)^{j_n},
 \qquad s\in K,\quad u\in[s,s+\eta].
 \label{eq:generic-boundary-envelope}
\end{equation}
If $y_n>0$ satisfies $|\log y_n|/\sqrt n\to0$, then, for every compact
interval $[x_0,x_1]\subset(0,\infty)$,
\begin{equation}
 \sup_{s\in K}\sup_{x\in[x_0,x_1]}
 \left|
 \frac{s\sigma(s)\sqrt{2\pi n}\,e^{nh(s)}(y_nx)^s}
 {g(s)}
 \bm{P}\left(G_n\Pi_{j_n,n}>e^{n\rho(s)}y_nx\right)-1
 \right|\longrightarrow0.
 \label{eq:generic-petrov-perturbation-uniform}
\end{equation}
Consequently, for every sequence $\alpha_n\in K$,
\begin{equation}
 \bm{P}\left(G_n\Pi_{j_n,n}>e^{n\rho(\alpha_n)}y_nx\right)
 \sim
 \frac{g(\alpha_n)}
 {\alpha_n\sigma(\alpha_n)\sqrt{2\pi n}}
 e^{-nh(\alpha_n)}(y_nx)^{-\alpha_n},
 \label{eq:generic-petrov-perturbation}
\end{equation}
uniformly for $x\in[x_0,x_1]$.
\end{lemma}

\begin{proof}
Write
\[
 \underline s=\inf K>0,
 \qquad
 H_K=\sup_{s\in K}h(s),
\]
and choose $c_j<\infty$ such that $j_n\leq c_j\log n$ for all sufficiently
large $n$.  Fix $\eta_0\in(0,\eta)$ and put
\[
 D_K=\sup_{s\in K}
 \{\Lambda(s+\eta_0)-\Lambda(s)-\eta_0\rho(s)\}<\infty.
\]
Choose $B<\infty$ so large that
\begin{equation}
 B\underline s>c_jH_K+2,
 \qquad
 B\eta_0>\kappa+c_jD_K+2,
 \label{eq:boundary-truncation-choice}
\end{equation}
and set $\gamma_n=B\log n$.  For $s\in K$, define
\begin{equation}
 \mathcal G_{n,s}
 =\{G_n>0,\ |\log G_n-j_n\rho(s)|\leq \gamma_n\}.
 \label{eq:boundary-good-event}
\end{equation}
The atom of $G_n$ at zero contributes neither to $G_n^s$ nor to the product
event in the statement.

We first show that the $s$th boundary moment outside
$\mathcal G_{n,s}$ is negligible at the Petrov scale.  For its lower tail,
\begin{align}
 &\lambda(s)^{-j_n}
 \bm{E}\left[G_n^s;
 0<G_n<e^{j_n\rho(s)-\gamma_n}\right]\notag\\
 &\qquad\leq
 \exp\{j_n[s\rho(s)-\Lambda(s)]-s\gamma_n\}
 =\exp\{j_nh(s)-s\gamma_n\}.
 \label{eq:boundary-lower-moment}
\end{align}
For the upper tail, Markov's inequality in moment form and
\eqref{eq:generic-boundary-envelope} give
\begin{align}
 &\lambda(s)^{-j_n}
 \bm{E}\left[G_n^s;
 G_n>e^{j_n\rho(s)+\gamma_n}\right]\notag\\
 &\qquad\leq
 e^{-\eta_0\{j_n\rho(s)+\gamma_n\}}
 \lambda(s)^{-j_n}\bm{E} G_n^{s+\eta_0}\notag\\
 &\qquad\leq
 C(1+n)^\kappa
 \exp\left\{j_n[\Lambda(s+\eta_0)-\Lambda(s)
 -\eta_0\rho(s)]-\eta_0\gamma_n\right\}.
 \label{eq:boundary-upper-moment}
\end{align}
The choice in \eqref{eq:boundary-truncation-choice} now yields
\begin{equation}
 \sqrt n\sup_{s\in K}\lambda(s)^{-j_n}
 \bm{E}\left[G_n^s;\mathcal G_{n,s}^{c}\right]
 \longrightarrow0.
 \label{eq:boundary-tail-moment-negligible}
\end{equation}
In particular, by \eqref{eq:generic-boundary-profile},
\begin{equation}
 \sup_{s\in K}
 \left|\lambda(s)^{-j_n}
 \bm{E}\left[G_n^s;\mathcal G_{n,s}\right]-g(s)\right|
 \longrightarrow0.
 \label{eq:boundary-truncated-profile}
\end{equation}

Let
\[
 N_n=n-j_n,
 \qquad
 z_n(x)=y_nx,
 \qquad
 t_n(s,x)=e^{n\rho(s)}z_n(x).
\]
By independence and Markov's inequality,
\begin{align}
 &\bm{P}\left(G_n\Pi_{j_n,n}>t_n(s,x),
 \mathcal G_{n,s}^{c}\right)\notag\\
 &\qquad\leq
 t_n(s,x)^{-s}
 \bm{E}\left[G_n^s;\mathcal G_{n,s}^{c}\right]
 \bm{E}\Pi_{j_n,n}^{s}\notag\\
 &\qquad=
 e^{-nh(s)}z_n(x)^{-s}\lambda(s)^{-j_n}
 \bm{E}\left[G_n^s;\mathcal G_{n,s}^{c}\right].
 \label{eq:boundary-bad-probability}
\end{align}
It follows from \eqref{eq:boundary-tail-moment-negligible} that this term,
after division by
$n^{-1/2}e^{-nh(s)}z_n(x)^{-s}$, converges to zero uniformly for
$s\in K$ and $x\in[x_0,x_1]$.

We next condition on a value $G_n=z$ in $\mathcal G_{n,s}$.  Define
\begin{equation}
 v_{n,s,x}(z)=j_n\rho(s)+\log z_n(x)-\log z.
 \label{eq:boundary-random-shift}
\end{equation}
Then
\[
 \{z\Pi_{j_n,n}>t_n(s,x)\}
 =\left\{\Pi_{j_n,n}>
 e^{N_n\rho(s)+v_{n,s,x}(z)}\right\}.
\]
Since $\gamma_n/\sqrt n\to0$, $|\log y_n|/\sqrt n\to0$, and
$\log x$ is bounded on $[x_0,x_1]$,
\begin{equation}
 \sup_{s\in K}\sup_{x\in[x_0,x_1]}
 \sup_{z>0:\,|\log z-j_n\rho(s)|\leq \gamma_n}
 \frac{|v_{n,s,x}(z)|}{\sqrt{N_n}}
 \longrightarrow0.
 \label{eq:boundary-shift-small}
\end{equation}
Lemma~\ref{lem:uniform-environment-petrov} therefore gives a sequence
$\varepsilon_n\to0$ such that, uniformly over the same values of
$(s,x,z)$,
\begin{align}
 &\bm{P}\left(\Pi_{j_n,n}>
 e^{N_n\rho(s)+v_{n,s,x}(z)}\right)\notag\\
 &\qquad=
 \frac{1+r_n(s,x,z)}{s\sigma(s)\sqrt{2\pi N_n}}
 \exp\{-N_nh(s)-sv_{n,s,x}(z)\},
 \qquad |r_n(s,x,z)|\leq\varepsilon_n.
 \label{eq:boundary-conditioned-petrov}
\end{align}
The exponent in \eqref{eq:boundary-conditioned-petrov} satisfies
\begin{equation}
 e^{-N_nh(s)-sv_{n,s,x}(z)}
 =e^{-nh(s)}\lambda(s)^{-j_n}z_n(x)^{-s}z^s.
 \label{eq:boundary-exponent-identity}
\end{equation}
Integrating \eqref{eq:boundary-conditioned-petrov} with respect to the law of
$G_n$ over $\mathcal G_{n,s}$, and using
\eqref{eq:boundary-exponent-identity}, gives
\begin{align}
 &\bm{P}\left(G_n\Pi_{j_n,n}>t_n(s,x),
 \mathcal G_{n,s}\right)\notag\\
 &\qquad=
 \frac{e^{-nh(s)}z_n(x)^{-s}}
 {s\sigma(s)\sqrt{2\pi N_n}}
 \lambda(s)^{-j_n}
 \bm{E}\left[G_n^s;\mathcal G_{n,s}\right]
 \{1+\widetilde r_n(s,x)\},
 \label{eq:boundary-good-probability}
\end{align}
where
\[
 \sup_{s\in K}\sup_{x\in[x_0,x_1]}
 |\widetilde r_n(s,x)|\longrightarrow0.
\]
Now use \eqref{eq:boundary-truncated-profile}, $N_n/n\to1$, and
\eqref{eq:boundary-bad-probability}.  This proves
\eqref{eq:generic-petrov-perturbation-uniform}, and
\eqref{eq:generic-petrov-perturbation} follows by taking $s=\alpha_n$.
\end{proof}

\begin{remark}[Lattice environments]
\label{rem:arithmetic-boundary-petrov}
The nonlattice condition enters only through
Lemma~\ref{lem:uniform-environment-petrov}. If $\log m_0$ is supported
on $a+b\mathbb Z$ with maximal span $b$, the sum over the $n-j_n$ middle
increments is supported on $(n-j_n)a+b\mathbb Z$. The lattice correction
therefore depends, on $\{G_n>0\}$, on the residue of
\[
 n\rho(s)+\log(y_nx)-\log G_n-(n-j_n)a
\]
modulo $b$.  Integration over a general boundary variable need
not remove this dependence; compare the lattice phase structure for sums of
independent random products in \cite{Kabluchko2012}.  A nonlattice law for the
boundary logarithm, or another asymptotic smoothing condition modulo the
span, may average the correction, but that conclusion does not follow from
\eqref{eq:generic-boundary-profile}--\eqref{eq:generic-boundary-envelope}
alone.  We therefore retain Assumption~\ref{ass:interior-petrov} for the
precise prefactor and leave the lattice analogue as a separate result.
\end{remark}

Choose
\[
 k_n=\lfloor K_0\log n\rfloor,
 \qquad
 L_n=\min\{d_n,\lfloor K_0\log n\rfloor\},
\]
where $K_0$ is fixed and sufficiently large.  Define the terminal perpetuity
block
\begin{equation}
 R_{n,L_n}=c_{d_n}\sum_{r=0}^{L_n}
 \prod_{i=n-L_n}^{n-r-1}m_i
 \label{eq:terminal-block}
\end{equation}
and the product approximation
\begin{equation}
 \widetilde T_n
 =Z_{k_n}\Pi_{k_n,n-L_n}R_{n,L_n}.
 \label{eq:window-product-approximation}
\end{equation}
The three factors in \eqref{eq:window-product-approximation} are independent once $k_n+L_n\le n$, which holds for all sufficiently large $n$.

\begin{lemma}[Boundary moment profile]
\label{lem:boundary-profile}
Under Assumption~\ref{ass:standing}, let $K\Subset(0,2)$ and suppose
$d_n\to d\in\mathbb{N}_0\cup\{\infty\}$.  Then, uniformly for $\alpha\in K$,
\begin{equation}
 \lambda(\alpha)^{-(k_n+L_n)}
 \bm{E}\left[(Z_{k_n}R_{n,L_n})^\alpha\right]
 \longrightarrow \mathcal{C}_d(\alpha).
 \label{eq:boundary-profile-limit}
\end{equation}
The same variables satisfy \eqref{eq:generic-boundary-envelope} uniformly
in $s\in K$ and $u\in[s,s+\eta]$ for some $\eta>0$.
\end{lemma}

\begin{proof}
Independence of the early branching block and the terminal environmental block
gives
\[
 \frac{\bm{E}(Z_{k_n}R_{n,L_n})^\alpha}
 {\lambda(\alpha)^{k_n+L_n}}
 =\frac{\bm{E} Z_{k_n}^\alpha}{\lambda(\alpha)^{k_n}}
   \frac{\bm{E} R_{n,L_n}^\alpha}{\lambda(\alpha)^{L_n}}.
\]
By reversing the terminal environmental block and applying the
$\alpha$-tilt,
\[
 \frac{\bm{E} R_{n,L_n}^\alpha}{\lambda(\alpha)^{L_n}}
 =\left(\frac{c_{d_n}}{c_{L_n}}\right)^\alpha
   \bm{E}_\alpha B_{\alpha,L_n}^{\alpha}.
\]
If $d<\infty$, then $L_n=d_n=d$ eventually.  If $d=\infty$, then
$L_n\to\infty$ and $c_{d_n}/c_{L_n}\to1$.  Now use
\eqref{eq:uniform-cz-rate} and Lemma~\ref{lem:perpetuity-profile}.  The
right-neighborhood bound follows from \eqref{eq:interior-moment-envelope} and the
uniform perpetuity moment bound.
\end{proof}

\begin{proposition}[Window replacement at the Petrov scale]
\label{prop:window-replacement}
Under Assumption~\ref{ass:standing}, let $K\Subset(0,2)$.  Let
$\alpha_n\in K$, let $y_n>0$ satisfy $|\log y_n|/\sqrt n\to0$, and assume
$d_n\to d\in\mathbb{N}_0\cup\{\infty\}$.  If $K_0$ is sufficiently large, then for
every $\varepsilon>0$,
\begin{equation}
 \frac{\bm{P}\left(
 |T_n-\widetilde T_n|>
 \varepsilon e^{n\rho(\alpha_n)}y_n
 \right)}
 {n^{-1/2}e^{-nh(\alpha_n)}y_n^{-\alpha_n}}
 \longrightarrow0.
 \label{eq:window-replacement}
\end{equation}
\end{proposition}

\begin{proof}
Put $t_n=e^{n\rho(\alpha_n)}y_n$.  Directly from the definitions,
\begin{align}
 |T_n-\widetilde T_n|
 \leq{}&c_{d_n}\sum_{r=0}^{L_n}
 \left|Z_{n-r}-Z_{k_n}\Pi_{k_n,n-r}\right|
 +c_{d_n}\sum_{r=L_n+1}^{d_n}Z_{n-r}  
 \notag\\
 \coloneqq{}&D_{1,n}+D_{2,n}.
 \label{eq:two-window-errors}
\end{align}
The second term is zero when $L_n=d_n$.

Choose positive numbers $w_r$ proportional to $(r+1)^{-2}$ so that
$\sum_{r\geq0}w_r=1$.  Since $c_{d_n}\leq1$, a union bound and
\eqref{eq:interior-product-approximation} give
\begin{align}
 \bm{P}(D_{1,n}>\varepsilon t_n/2)
 &\leq\sum_{r=0}^{L_n}
 \bm{P}\left(
 |Z_{n-r}-Z_{k_n}\Pi_{k_n,n-r}|
 >\varepsilon w_rt_n/2
 \right)\notag\\
 &\leq C_\varepsilon\vartheta_K^{k_n}
 \lambda(\alpha_n)^nt_n^{-\alpha_n}
 \sum_{r=0}^{L_n}w_r^{-\alpha_n}
 \lambda(\alpha_n)^{-r}.
 \label{eq:recent-window-bound}
\end{align}
By Jensen's inequality and \eqref{eq:standing-supercritical},
\[
 \inf_{\alpha\in K}\lambda(\alpha)
 \geq \exp\{(\inf K)\rho_0\}>1,
\]
and the final sum in
\eqref{eq:recent-window-bound} is bounded uniformly in $n$.  Since
\[
 \lambda(\alpha_n)^nt_n^{-\alpha_n}
 =e^{-nh(\alpha_n)}y_n^{-\alpha_n},
\]
choosing $K_0$ so that
$n^{1/2}\vartheta_K^{k_n}\to0$ makes
\eqref{eq:recent-window-bound} negligible on the scale in
\eqref{eq:window-replacement}.

Suppose now that $d_n\to\infty$.  Put
$\underline\lambda=\inf_{s\in K}\lambda(s)>1$ and
$\overline\alpha=\sup K$.  Choose $b\in(0,1)$ so that
$b^{-\overline\alpha}<\underline\lambda$, and let
$v_\ell=(1-b)b^{\ell-1}$, $\ell\geq1$.  A union bound, followed by Markov's
inequality and \eqref{eq:interior-moment-envelope}, gives
\begin{align}
 \bm{P}(D_{2,n}>\varepsilon t_n/2)
 &\leq\sum_{\ell=1}^{d_n-L_n}
 \bm{P}\left(
 Z_{n-L_n-\ell}>\varepsilon v_\ell t_n/2
 \right)\notag\\
 &\leq C_\varepsilon
 \lambda(\alpha_n)^nt_n^{-\alpha_n}
 \lambda(\alpha_n)^{-L_n}
 \sum_{\ell\geq1}v_\ell^{-\alpha_n}
 \lambda(\alpha_n)^{-\ell}\notag\\
 &\leq C_\varepsilon
 \underline\lambda^{-L_n}
 e^{-nh(\alpha_n)}y_n^{-\alpha_n}.
 \label{eq:remote-window-bound}
\end{align}
The geometric series is bounded uniformly in $n$ by the choice of $b$.
On indices with $L_n<d_n$, one has $L_n=\lfloor K_0\log n\rfloor$, so
increasing $K_0$ gives
$n^{1/2}\underline\lambda^{-L_n}\to0$ along these indices.  On the
remaining indices, $D_{2,n}=0$.  Combining this with
\eqref{eq:recent-window-bound} proves the proposition.
\end{proof}

\begin{proposition}[Moment profile of an ancestral window]
\label{prop:window-moment-profile}
Under Assumption~\ref{ass:standing}, let $K\Subset(0,2)$ and suppose
$d_n\to d\in\mathbb{N}_0\cup\{\infty\}$.  Then
\begin{equation}
 \sup_{s\in K}
 \left|
 \lambda(s)^{-n}\bm{E} T_n^s-\mathcal{C}_d(s)
 \right|\longrightarrow0.
 \label{eq:raw-window-moment-profile}
\end{equation}
Equivalently,
\begin{equation}
 \sup_{s\in K}
 \left|
 e^{-n\psi(s)}\bm{E} X_{n,1}^s-\mathcal{C}_d(s)
 \right|\longrightarrow0.
 \label{eq:normalized-window-moment-profile}
\end{equation}
In particular,
\begin{equation}
 \mathcal{C}_d(1)=m_A.
 \label{eq:profile-at-one}
\end{equation}
\end{proposition}

\begin{proof}
Use the logarithmic block lengths $k_n$ and $L_n$ introduced above in
\eqref{eq:window-product-approximation}.  The independence of the early,
middle, and terminal blocks gives
\begin{align*}
 \lambda(s)^{-n}\bm{E} \widetilde T_n^s
 &=\frac{\bm{E} Z_{k_n}^s}{\lambda(s)^{k_n}}
   \frac{\bm{E} R_{n,L_n}^s}{\lambda(s)^{L_n}}\\
 &=\frac{\bm{E} Z_{k_n}^s}{\lambda(s)^{k_n}}
   \left(\frac{c_{d_n}}{c_{L_n}}\right)^s
   \bm{E}_s B_{s,L_n}^s.
\end{align*}
The right-hand side converges uniformly on $K$ to $\mathcal{C}_d(s)$ by
\eqref{eq:uniform-cz-rate} and Lemma~\ref{lem:perpetuity-profile}.

It remains to replace $\widetilde T_n$ by $T_n$.  With $D_{1,n}$ and
$D_{2,n}$ as in \eqref{eq:two-window-errors}, subadditivity for $s\leq1$
and Minkowski's inequality for $s>1$, followed by
\eqref{eq:uniform-product-approximation-moment}, give
\[
 \sup_{s\in K}
 \lambda(s)^{-n}\bm{E} D_{1,n}^s
 \leq C_K\vartheta_K^{k_n}.
\]
The same two inequalities, now using \eqref{eq:interior-moment-envelope}, give
\[
 \sup_{s\in K}
 \lambda(s)^{-n}\bm{E} D_{2,n}^s
 \leq C_K
 \left\{\inf_{s\in K}\lambda(s)\right\}^{-L_n}.
\]
The first bound converges to zero.  If $d<\infty$, then $L_n=d_n=d$ and
$D_{2,n}=0$ eventually; if $d=\infty$, then $L_n\to\infty$ and the second
bound converges to zero.  If $s\leq1$, use
$|x^s-y^s|\leq|x-y|^s$.  If $s>1$, use the reverse triangle inequality in
$L^s$.  This proves \eqref{eq:raw-window-moment-profile};
\eqref{eq:normalized-window-moment-profile} follows from
$T_n=(m^*)^nX_{n,1}$.  Finally,
$\bm{E} X_{n,1}=m_A$ and $\psi(1)=0$, so
\eqref{eq:profile-at-one} follows.
\end{proof}

\begin{remark}[Literature input]
\label{rem:replacement-literature}
Buraczewski and Dyszewski~\citeyearpar{BuraczewskiDyszewski2022} obtain the
corresponding fixed-saddle product approximation from a one-generation
contraction and the telescoping argument in their equations
(3.25)--(3.26).  Proposition~\ref{prop:uniform-interior-bpre} gives the
compact-uniform version needed here directly through the martingale identity
\eqref{eq:exact-product-martingale-identity}.  Their Lemma~5.7 also uses a terminal perpetuity factor for a generation
sum. Here the window may be fixed or growing, and its profile
$\mathcal{C}_d(\alpha)$ enters the sharp tail uniformly on compact sets of
interior saddles.
\end{remark}

\begin{theorem}[Uniform sharp tail for an ancestral window]
\label{thm:sharp-window-tail}
Under Assumptions~\ref{ass:standing} and \ref{ass:interior-petrov}, let
$K\Subset(0,2)$, let $d_n\to d\in\mathbb{N}_0\cup\{\infty\}$,
let $\alpha_n\in K$, and let $y_n>0$ satisfy
$|\log y_n|/\sqrt n\to0$.  Then, for every compact interval
$[x_0,x_1]\subset(0,\infty)$,
\begin{equation}
 \sup_{x\in[x_0,x_1]}
 \left|
 \frac{
  \alpha_n\sigma(\alpha_n)\sqrt{2\pi n}\,
  e^{nh(\alpha_n)}(y_nx)^{\alpha_n}
 }{\mathcal{C}_d(\alpha_n)}
 \bm{P}\left(
 T_n>e^{n\rho(\alpha_n)}y_nx
 \right)-1
 \right|\longrightarrow0.
 \label{eq:sharp-window-tail}
\end{equation}
Equivalently,
\begin{equation}
 \bm{P}\left(
 X_{n,1}>e^{n\psi'(\alpha_n)}y_nx
 \right)
 \sim
 \frac{\mathcal{C}_d(\alpha_n)}
 {\alpha_n\sigma(\alpha_n)\sqrt{2\pi n}}
 e^{-nh(\alpha_n)}(y_nx)^{-\alpha_n},
 \label{eq:sharp-window-tail-normalized}
\end{equation}
uniformly for $x\in[x_0,x_1]$.
\end{theorem}

\begin{proof}
Fix $K_0$ so that $K_0\min\{-\log\vartheta_K,\log\inf_{s\in K}\lambda(s)\}>1/2$
in \eqref{eq:recent-window-bound} and \eqref{eq:remote-window-bound}.
Relabel the independent middle block and apply Lemma~\ref{lem:petrov-perturbation}
with $j_n=k_n+L_n$ and $G_n=Z_{k_n}R_{n,L_n}$, using
Lemma~\ref{lem:boundary-profile}. Put $t_n=e^{n\rho(\alpha_n)}y_n$.
For fixed $0<\delta<1$, outside $\{|T_n-\widetilde T_n|>\delta x_0t_n\}$,
the event $\{T_n>xt_n\}$ lies between
$\{\widetilde T_n>(1+\delta)xt_n\}$ and $\{\widetilde T_n>(1-\delta)xt_n\}$.
By Proposition~\ref{prop:window-replacement}, the normalized exceptional
probability tends to zero uniformly on $[x_0,x_1]$. Taking $n\to\infty$
first and then $\delta\downarrow0$ gives \eqref{eq:sharp-window-tail},
since $(1\pm\delta)^{-\alpha_n}\to1$ uniformly for $\alpha_n\in K$.
\end{proof}

\begin{corollary}[Moving-saddle tail normalization]
\label{cor:moving-saddle-tail}
Suppose the conditions of Theorem~\ref{thm:sharp-window-tail} hold and define
$\alpha_n\in K$ by
\[
 h(\alpha_n)=\frac{\log J_n}{n}.
\]
Assume $\alpha_n\to\alpha\in(0,2)$ and set
\begin{equation}
 a_n=e^{n\psi'(\alpha_n)}
 \left
 \{
 \frac{\mathcal{C}_d(\alpha_n)}
 {\alpha_n\sigma(\alpha_n)\sqrt{2\pi n}}
 \right\}^{1/\alpha_n}.
 \label{eq:tail-normalization}
\end{equation}
Then
\begin{equation}
 J_n\bm{P}(X_{n,1}>a_nx)\longrightarrow x^{-\alpha},
 \qquad x>0.
 \label{eq:moving-saddle-tail}
\end{equation}
The convergence is uniform on compact subsets of $(0,\infty)$.
\end{corollary}

\begin{proof}
In Theorem~\ref{thm:sharp-window-tail}, take
\[
 y_n=
 \left\{
 \frac{\mathcal{C}_d(\alpha_n)}
 {\alpha_n\sigma(\alpha_n)\sqrt{2\pi n}}
 \right\}^{1/\alpha_n}.
\]
Then $\sup_n|\log y_n|/(1+\log n)<\infty$, and
$J_ne^{-nh(\alpha_n)}=1$.  Continuity of the window profile and
$\alpha_n\to\alpha$ complete the proof.
\end{proof}

\begin{lemma}[Uniform upper bound for a tilted product]
\label{lem:tilted-product-upper}
Under Assumption~\ref{ass:standing}, fix $0<b<2$. Let $U_N$ be the sum of
$N\ge1$ independent copies of $\log m_0$, and let $G\ge0$ be independent
of $U_N$ under $\bm{P}$. For every $0<s\le b$ with $\bm{E} G^s<\infty$ and every
$t>0$,
\begin{equation}
 \bm{P}(G e^{U_N}>t)\le
 \frac{C_b\lambda(s)^N\bm{E} G^s}{s\sqrt N\,t^s}.
 \label{eq:tilted-product-upper}
\end{equation}
\end{lemma}

\begin{proof}
Here $\bm{P}_s$ denotes the product tilted law of the $N$ copies in $U_N$.
For $0\le s\le b$, the moment domain in
Lemma~\ref{lem:standing-consequences} gives uniformly bounded third absolute
centered moments and variances bounded away from zero for the tilted
increments. By the Berry--Esseen bound \citep[Ch.~XVI, \S5, Theorem~1, p.~542]{Feller1971} and the bounded normal
density,
\[
 \sup_{z\in\mathbb{R}}\bm{P}_s(z<U_N\le z+1/s)
 \le C_b\{(s\sqrt N)^{-1}+N^{-1/2}\}\le C'_b/(s\sqrt N).
\]
Partition $(z,\infty)$ into intervals of length $1/s$. On the $j$th
interval, starting with $j=0$, $e^{-s(U_N-z)}\le e^{-j}$. Summing the
geometric series and changing measure yields
\[
 \bm{P}(U_N>z)=\lambda(s)^Ne^{-sz}\bm{E}_s[e^{-s(U_N-z)};U_N>z]
 \le \frac{C_b\lambda(s)^Ne^{-sz}}{s\sqrt N}.
\]
On $\{G>0\}$ condition on $G$ and set $z=\log(t/G)$.
\end{proof}

\section{Feller characteristics at the moving-saddle scale}
\label{sec:feller-characteristics}

We now pass from the one-replicate sharp tail to the replicated triangular
array, using the classical convergence theory for infinitesimal arrays
\citep{GnedenkoKolmogorov1954,Feller1971}.  Throughout this section, the saddle
points satisfy
\begin{equation}
 h(\alpha_n)=\frac{\log J_n}{n},
 \qquad
 \alpha_n\longrightarrow\alpha\in(0,2),
 \label{eq:moving-saddle-feller}
\end{equation}
and $a_n$ is the tail normalization in
\eqref{eq:tail-normalization}.  Define the row tail measure by
\begin{equation}
 \overline\nu_n(x)
 =J_n\bm{P}(X_{n,1}>a_nx),
 \qquad x>0.
 \label{eq:row-tail-measure}
\end{equation}
Under Assumption~\ref{ass:interior-petrov}, Corollary~\ref{cor:moving-saddle-tail} gives
\begin{equation}
 \overline\nu_n(x)\longrightarrow x^{-\alpha},
 \qquad x>0.
 \label{eq:tail-measure-limit}
\end{equation}

Compact convergence in \eqref{eq:tail-measure-limit} identifies the L\'evy
measure away from zero.  Truncated moments also require uniform control near
zero and at infinity. We record the fractional moments used in
Proposition~\ref{prop:subexponential-replication} before proving the global
tail bound.

\begin{lemma}[Uniform moments of an ancestral window]
\label{lem:window-moment-envelope}
Under Assumption~\ref{ass:standing}, let $K\Subset(0,2)$.  Then there is
$C_K<\infty$ such that, uniformly for $s\in K$,
\begin{equation}
 \bm{E} X_{n,1}^s
 \leq C_K e^{n\psi(s)},
 \qquad n\geq1.
 \label{eq:window-moment-envelope}
\end{equation}
\end{lemma}

\begin{proof}
Write
\[
 X_{n,1}=c_{d_n}(m^*)^{-n}\sum_{r=0}^{d_n}Z_{n-r}.
\]
Let $K_-=K\cap(0,1]$ and $K_+=K\cap(1,2)$.  For $s\in K_-$,
subadditivity and \eqref{eq:interior-moment-envelope} give
\begin{align*}
 \bm{E} X_{n,1}^s
 &\leq C_K(m^*)^{-ns}\sum_{r=0}^{d_n}\lambda(s)^{n-r}\\
 &\leq C_K e^{n\psi(s)}
 \sum_{r=0}^{\infty}\lambda(s)^{-r}.
\end{align*}
Since $\inf_{s\in K}\lambda(s)>1$, the final geometric sum is bounded
uniformly on $K$.

For $s\in K_+$, Minkowski's inequality yields
\begin{align*}
 \{\bm{E} X_{n,1}^s\}^{1/s}
 &\leq c_{d_n}(m^*)^{-n}\sum_{r=0}^{d_n}
       \{\bm{E} Z_{n-r}^s\}^{1/s}\\
 &\leq C_K(m^*)^{-n}\lambda(s)^{n/s}
       \sum_{r=0}^{\infty}\lambda(s)^{-r/s}.
\end{align*}
The last sum is bounded uniformly for $s\in K_+$, again because $K$ is
compact and $\lambda(s)>1$.  Raising the last display to the power $s$ and
using the boundedness of $s$ on $K$ proves \eqref{eq:window-moment-envelope}.
\end{proof}

\begin{proposition}[Global Feller envelope]
\label{prop:feller-envelope}
Under Assumption~\ref{ass:standing}, suppose
$d_n\to d\in\mathbb{N}_0\cup\{\infty\}$ and \eqref{eq:moving-saddle-feller} holds.
There is $C<\infty$ such that, for all sufficiently large $n$,
\begin{equation}
 \overline\nu_n(x)\le C x^{-\alpha_n},\qquad x>0.
 \label{eq:feller-envelope}
\end{equation}
\end{proposition}

\begin{proof}
Fix a compact interval $K\Subset(0,2)$ containing $\alpha$ in its interior.
For this $K$, choose $K_0$ as in the proof of Theorem~\ref{thm:sharp-window-tail}
and use the blocks of Proposition~\ref{prop:window-replacement}.
Put $s=\alpha_n\in K$ for all large $n$, $N=n-k_n-L_n\sim n$ and $G=Z_{k_n}R_{n,L_n}$.
Lemma~\ref{lem:boundary-profile} gives $\bm{E} G^s\le C\lambda(s)^{n-N}$.
By Lemma~\ref{lem:tilted-product-upper},
$\bm{P}(\widetilde T_n>t/2)\le C\lambda(s)^n t^{-s}/(s\sqrt n)$
for every $t>0$. The Markov bounds \eqref{eq:recent-window-bound}
and \eqref{eq:remote-window-bound} use the threshold only through $t^{-s}$
and give $\bm{P}(|T_n-\widetilde T_n|>t/2)=o(\lambda(s)^n t^{-s}/\sqrt n)$
uniformly in $t>0$ for the same block lengths. The two bounds apply to
$\bm{P}(T_n>t)$ by a union bound. Taking $t=(m^*)^n a_nx$, multiplying by
$J_n=e^{nh(s)}$, and using \eqref{eq:tail-normalization} leaves
$C\sigma(s)x^{-s}/\mathcal{C}_d(s)$. The ratio $\sigma(s)/\mathcal{C}_d(s)$ is bounded
on a compact neighborhood of $\alpha$.
\end{proof}

The proposition is the finite-horizon counterpart of the Lundberg-type SFPE
bounds in \cite{CollamoreVidyashankar2013} and the perpetuity deviation bounds
in \cite{BuraczewskiCollamoreDamekZienkiewicz2016}.  We use this bound for the truncated moments below and for the lattice-free
first-order limit in Theorem~\ref{thm:critical-centering-window}.

\begin{proposition}[Truncated moment limits]
\label{prop:truncated-moments}
Under Assumptions~\ref{ass:standing} and \ref{ass:interior-petrov}, suppose
$d_n\to d\in\mathbb{N}_0\cup\{\infty\}$ and the solutions of
$h(\alpha_n)=n^{-1}\log J_n$ satisfy $\alpha_n\to\alpha\in(0,2)$.
Use the scale $a_n$ in \eqref{eq:tail-normalization}.

If $\beta>\alpha$, then, for every $x>0$,
\begin{equation}
 \frac{J_n}{a_n^\beta}
 \bm{E}\left[X_{n,1}^\beta
 \mathbf{1}_{\{X_{n,1}\leq a_nx\}}\right]
 \longrightarrow
 \frac{\alpha}{\beta-\alpha}x^{\beta-\alpha}.
 \label{eq:lower-truncated-moment}
\end{equation}
If $0\leq\beta<\alpha$, then, for every $x>0$,
\begin{equation}
 \frac{J_n}{a_n^\beta}
 \bm{E}\left[X_{n,1}^\beta
 \mathbf{1}_{\{X_{n,1}>a_nx\}}\right]
 \longrightarrow
 \frac{\alpha}{\alpha-\beta}x^{\beta-\alpha}.
 \label{eq:upper-truncated-moment}
\end{equation}
Finally, for $0<u<v<\infty$,
\begin{equation}
 \frac{J_n}{a_n^\alpha}
 \bm{E}\left[X_{n,1}^\alpha
 \mathbf{1}_{\{a_nu<X_{n,1}\leq a_nv\}}\right]
 \longrightarrow
 \alpha\log\frac{v}{u}.
 \label{eq:critical-annular-moment}
\end{equation}
\end{proposition}

\begin{proof}
For a nonnegative random variable $Y$ and $\beta>0$,
\begin{align}
 \bm{E}\left[Y^\beta\mathbf{1}_{\{Y\leq x\}}\right]
 &=\beta\int_0^x u^{\beta-1}\bm{P}(Y>u)\,du
   -x^\beta\bm{P}(Y>x),
 \label{eq:layer-cake-lower}\\
 \bm{E}\left[Y^\beta\mathbf{1}_{\{Y>x\}}\right]
 &=x^\beta\bm{P}(Y>x)
   +\beta\int_x^\infty u^{\beta-1}\bm{P}(Y>u)\,du.
 \label{eq:layer-cake-upper}
\end{align}
Apply these identities to $Y=X_{n,1}/a_n$, so $J_n\bm{P}(Y>t)=\overline\nu_n(t)$ by \eqref{eq:row-tail-measure}.
For $\beta=0$, \eqref{eq:upper-truncated-moment} follows directly from
\eqref{eq:tail-measure-limit}. For $\beta\ne\alpha$, take $0<\eta<|\beta-\alpha|$.
Since $|\alpha_n-\alpha|<\eta$ eventually, \eqref{eq:feller-envelope} gives
$\overline\nu_n(t)\le C t^{-(\alpha+\eta)}$ on $(0,1]$ and
$\overline\nu_n(t)\le C t^{-(\alpha-\eta)}$ on $[1,\infty)$.
Dominated convergence with $\overline\nu_n(t)\to t^{-\alpha}$
then gives the stated constants. For the annulus, subtract
\eqref{eq:layer-cake-lower} at $u$ from its value at $v$ to obtain
\[
 J_n\bm{E}[Y^\alpha\mathbf{1}_{\{u<Y\leq v\}}]
 =u^\alpha \overline\nu_n(u)-v^\alpha \overline\nu_n(v)
   +\alpha\int_u^v t^{\alpha-1}\overline\nu_n(t)\,dt.
\]
The boundary terms tend to $1-1$, and the integral term tends to
$\alpha\log(v/u)$ by uniform convergence on $[u,v]$.
\end{proof}

Taking $\beta=2$ gives the truncated second-moment limit
\begin{equation}
 \frac{J_n}{a_n^2}
 \bm{E}\left[X_{n,1}^2
 \mathbf{1}_{\{X_{n,1}\leq a_nx\}}\right]
 \longrightarrow
 \frac{\alpha}{2-\alpha}x^{2-\alpha}.
 \label{eq:truncated-second-moment}
\end{equation}
In particular,
\begin{equation}
 \lim_{x\downarrow0}\lim_{n\to\infty}
 \frac{J_n}{a_n^2}
 \bm{E}\left[X_{n,1}^2
 \mathbf{1}_{\{X_{n,1}\leq a_nx\}}\right]=0.
 \label{eq:no-gaussian-component}
\end{equation}
Thus no Gaussian component remains at the Petrov--Feller scale.

For later use, introduce the canonical truncated center
\begin{equation}
 b_n=J_n\bm{E}\left[
 X_{n,1}\mathbf{1}_{\{X_{n,1}\leq a_n\}}
 \right].
 \label{eq:feller-centering}
\end{equation}
Let $\mathsf S_\alpha^{\mathrm{can}}$ denote the spectrally positive
$\alpha$-stable law with characteristic exponent
\begin{equation}
 \log\bm{E} e^{it\mathsf S_\alpha^{\mathrm{can}}}
 =\int_0^\infty
 \left(e^{itx}-1-itx\mathbf{1}_{\{x\leq1\}}\right)
 \alpha x^{-\alpha-1}\,dx.
 \label{eq:canonical-stable-law}
\end{equation}

\begin{theorem}[Feller limit for the replicated ancestral sum]
\label{thm:feller-ancestral-limit}
Under Assumptions~\ref{ass:standing} and \ref{ass:interior-petrov}, suppose
$J_n\to\infty$, $d_n\to d\in\mathbb{N}_0\cup\{\infty\}$, and the solutions of
$h(\alpha_n)=n^{-1}\log J_n$ satisfy $\alpha_n\to\alpha\in(0,2)$.
With $a_n$ and $b_n$ as in \eqref{eq:tail-normalization} and
\eqref{eq:feller-centering}, respectively,
\begin{equation}
 \frac{\sum_{j=1}^{J_n}X_{n,j}-b_n}{a_n}
 \Longrightarrow \mathsf S_\alpha^{\mathrm{can}}.
 \label{eq:canonical-feller-limit}
\end{equation}
\end{theorem}

\begin{proof}
The saddles eventually lie in a compact subinterval of $(0,2)$.
Corollary~\ref{cor:moving-saddle-tail} and
Propositions~\ref{prop:feller-envelope} and \ref{prop:truncated-moments}
therefore give the tail and truncated-moment limits used below.
For every $\varepsilon>0$,
\[
 \bm{P}(X_{n,1}>\varepsilon a_n)
 =J_n^{-1}\overline\nu_n(\varepsilon)
 \longrightarrow0,
\]
so the triangular array is infinitesimal.  Equation
\eqref{eq:tail-measure-limit} gives vague convergence of the row measures on
$(0,\infty]$ to the measure
\[
 \nu_\alpha(dx)=\alpha x^{-\alpha-1}\mathbf{1}_{\{x>0\}}\,dx.
\]
Equation \eqref{eq:no-gaussian-component} shows that the limiting Gaussian
variance is zero. To check the centering explicitly, write $Y_n=X_{n,1}/a_n$.
For $0<\delta<1$, Cauchy--Schwarz gives
\[
 J_n\{\bm{E}[Y_n;Y_n\leq1]\}^2
 \leq 2J_n\bm{E}[Y_n^2;Y_n\leq\delta]+2J_n\bm{P}(Y_n>\delta)^2.
\]
The second term tends to zero for fixed $\delta$ by
\eqref{eq:tail-measure-limit}. The limiting upper bound from the first
tends to zero as $\delta\downarrow0$ by \eqref{eq:truncated-second-moment}.
The choice \eqref{eq:feller-centering} makes the drift zero
for the truncation function $x\mathbf{1}_{\{x\leq1\}}$.  The convergence theorem for
infinitesimal triangular arrays
\citep[Ch.~IV, \S25, Theorem~1]{GnedenkoKolmogorov1954},
\citep[Ch.~XVII, \S7, pp.~585--586]{Feller1971} now yields
\eqref{eq:canonical-feller-limit} with exponent
\eqref{eq:canonical-stable-law}.
\end{proof}

The canonical center makes the statement uniform over all
$\alpha\in(0,2)$.  The usual forms follow by evaluating the truncated first
moment.

\begin{corollary}[The centering transition]
\label{cor:centering-transition}
Under the conditions of Theorem~\ref{thm:feller-ancestral-limit}, the
following conclusions hold.

If $0<\alpha<1$, then
\begin{equation}
 \frac{b_n}{a_n}\longrightarrow\frac{\alpha}{1-\alpha}
 \label{eq:center-alpha-less-one}
\end{equation}
and
\begin{equation}
 \frac{1}{a_n}\sum_{j=1}^{J_n}X_{n,j}
 \Longrightarrow \mathsf S_\alpha^+,
 \label{eq:positive-stable-limit}
\end{equation}
where
\begin{equation}
 \bm{E} e^{-t\mathsf S_\alpha^+}
 =\exp\{-\Gamma(1-\alpha)t^\alpha\},
 \qquad t\geq0.
 \label{eq:positive-stable-laplace}
\end{equation}

If $\alpha=1$, the center $b_n$ in
\eqref{eq:feller-centering} is retained and
\begin{equation}
 \frac{\sum_{j=1}^{J_n}X_{n,j}-b_n}{a_n}
 \Longrightarrow \mathsf S_1^{\mathrm{can}}.
 \label{eq:one-stable-limit}
\end{equation}
For every $0<u<v<\infty$,
\begin{equation}
 \frac{J_n}{a_n}
 \bm{E}\left[X_{n,1}
 \mathbf{1}_{\{a_nu<X_{n,1}\leq a_nv\}}\right]
 \longrightarrow\log\frac vu.
 \label{eq:one-stable-log-center}
\end{equation}

If $1<\alpha<2$, then
\begin{equation}
 \frac{J_nm_A-b_n}{a_n}
 \longrightarrow\frac{\alpha}{\alpha-1}
 \label{eq:center-alpha-greater-one}
\end{equation}
and
\begin{equation}
 \frac{\sum_{j=1}^{J_n}X_{n,j}-J_nm_A}{a_n}
 \Longrightarrow \mathsf S_\alpha^0,
 \label{eq:centered-stable-limit}
\end{equation}
where
\begin{equation}
 \log\bm{E} e^{it\mathsf S_\alpha^0}
 =\int_0^\infty
 \left(e^{itx}-1-itx\right)
 \alpha x^{-\alpha-1}\,dx.
 \label{eq:centered-stable-exponent}
\end{equation}
\end{corollary}

\begin{proof}
When $\alpha<1$, take $\beta=1$ and $x=1$ in
\eqref{eq:lower-truncated-moment}.  Adding the resulting deterministic limit
to \eqref{eq:canonical-feller-limit} removes the compensation on $(0,1]$
and gives \eqref{eq:positive-stable-limit}.  Its Laplace transform follows by
integrating the L\'evy measure.

When $\alpha>1$, take $\beta=1$ and $x=1$ in
\eqref{eq:upper-truncated-moment}, and use
\[
 J_nm_A-b_n
 =J_n\bm{E}\left[X_{n,1}\mathbf{1}_{\{X_{n,1}>a_n\}}\right].
\]
Subtracting the limiting shift from
\eqref{eq:canonical-feller-limit} gives
\eqref{eq:centered-stable-limit}.  The assertion for $\alpha=1$ is
\eqref{eq:critical-annular-moment} with $\alpha=1$.
\end{proof}

\subsection{The critical centering window}

The Feller center at $\alpha=1$ also determines the first-order ancestral
limit.  The relevant probability measure is the first size-biased law
\begin{equation}
 \frac{d\bm{Q}_n}{d\bm{P}}=\frac{X_{n,1}}{m_A}.
 \label{eq:first-size-biased-law}
\end{equation}
Because $X_{n,1}=0$ on trajectories that become extinct before the observed
window, such trajectories receive zero mass under $\bm{Q}_n$.

\begin{proposition}[Central limit theorem under first size bias]
\label{prop:first-size-biased-clt}
Under Assumption~\ref{ass:standing}, let $d_n\to d\in\mathbb{N}_0\cup\{\infty\}$.
Then, under $\bm{Q}_n$,
\begin{equation}
 \frac{\log X_{n,1}-n\psi'(1)}{\sigma(1)\sqrt n}
 \Longrightarrow N(0,1).
 \label{eq:first-size-biased-clt}
\end{equation}
\end{proposition}

\begin{proof}
Fix $t\in\mathbb{R}$ and put
$s_n=1+t/\{\sigma(1)\sqrt n\}$.  For all sufficiently large $n$, $s_n$
belongs to a fixed compact neighborhood of $1$ inside $(0,2)$, where
Proposition~\ref{prop:window-moment-profile} gives a uniform moment profile.
By \eqref{eq:first-size-biased-law},
\begin{align*}
 &\bm{E}_{\bm{Q}_n}\exp\left\{
 t\frac{\log X_{n,1}-n\psi'(1)}{\sigma(1)\sqrt n}
 \right\}\\
 &\qquad =\frac1{m_A}
 \exp\left\{-\frac{t\sqrt n\,\psi'(1)}{\sigma(1)}\right\}
 \bm{E} X_{n,1}^{s_n}.
\end{align*}
Proposition~\ref{prop:window-moment-profile} and
\eqref{eq:profile-at-one} imply that there is a sequence $r_n\to0$ for which
\[
 \bm{E} X_{n,1}^{s_n}
 =e^{n\psi(s_n)}\{\mathcal{C}_d(s_n)+r_n\},
 \qquad
 \mathcal{C}_d(s_n)\longrightarrow m_A.
\]
Since $\psi(1)=0$ and $\psi''(1)=\sigma^2(1)$, Taylor's formula gives
\[
 n\psi(s_n)-\frac{t\sqrt n\,\psi'(1)}{\sigma(1)}
 \longrightarrow\frac{t^2}{2}.
\]
The moment generating functions therefore converge to
$\exp(t^2/2)$ in a neighborhood of zero, which proves
\eqref{eq:first-size-biased-clt}.
\end{proof}

\begin{theorem}[First-order transition at the centering boundary]
\label{thm:critical-centering-window}
Under Assumption~\ref{ass:standing}, suppose
$d_n\to d\in\mathbb{N}_0\cup\{\infty\}$ and $n^{-1}\log J_n\to h(1)$.
Define $\alpha_n$ by $h(\alpha_n)=n^{-1}\log J_n$ and let $b_n$ be the Feller centering
in \eqref{eq:feller-centering}. Assume
\begin{equation}
 \theta_n:=\sigma(1)\sqrt n\,(\alpha_n-1)
 \longrightarrow\theta\in[-\infty,\infty].
 \label{eq:critical-centering-parameter}
\end{equation}
Then
\begin{equation}
 \frac{b_n}{J_n}\longrightarrow m_A\Phi(\theta)
 \label{eq:critical-center-limit}
\end{equation}
and
\begin{equation}
 A_n\longrightarrow m_A\Phi(\theta)
 \qquad\text{in probability}.
 \label{eq:critical-first-order-limit}
\end{equation}
Condition \eqref{eq:critical-centering-parameter} is equivalent to
\begin{equation}
 \frac{\log J_n-nh(1)}{\sigma(1)\sqrt n}
 \longrightarrow\theta.
 \label{eq:critical-replicate-window}
\end{equation}
In particular, if
\[
 \frac{\log J_n-nh(1)}{\sqrt n}\longrightarrow0,
\]
then
\begin{equation}
 A_n\longrightarrow\frac{m_A}{2}
 \qquad\text{in probability}.
 \label{eq:half-mean-limit}
\end{equation}
\end{theorem}

\begin{proof}
Write $s=\alpha_n\to1$. By \eqref{eq:tail-normalization},
$\log a_n=n\psi'(s)+O(\log n)$, since the profile is continuous and positive
near one. The mean value theorem gives, for some $\xi_n$ between $s$ and $1$,
\[
 \frac{\log a_n-n\psi'(1)}{\sigma(1)\sqrt n}
 =\frac{\psi''(\xi_n)}{\sigma^2(1)}\theta_n+o(1)\longrightarrow\theta.
\]
The multiplier tends to one, so this includes $\theta=\pm\infty$.
Under first size bias, $b_n/J_n=m_A\bm{Q}_n(X_{n,1}\le a_n)$.
Proposition~\ref{prop:first-size-biased-clt} therefore gives
\eqref{eq:critical-center-limit}.

Put $g(s)=h(s)-\psi'(s)$. Since $g(1)=0$ and
$g'(s)=(s-1)\psi''(s)$, we have $g(s)\ge0$. Thus
\[
 \log(a_n/J_n)=-ng(s)-\tfrac{1}{2s}\log n+O(1)\longrightarrow-\infty.
\]
For fixed $M\ge1$, let $A_{n,M}$ be the average after replacing each
$X_{n,j}$ by $X_{n,j}\mathbf{1}_{\{X_{n,j}\le Ma_n\}}$. Independence and
$\bm{E} X_{n,1}=m_A$ give $\operatorname{Var}(A_{n,M})\le M m_A a_n/J_n$.
Moreover,
\[
 0\le\bm{E} A_{n,M}-b_n/J_n
 \le M(a_n/J_n)\overline\nu_n(1),\qquad
 \bm{P}(A_n\ne A_{n,M})\le\overline\nu_n(M)\le C M^{-\alpha_n}
\]
by Proposition~\ref{prop:feller-envelope}. Chebyshev's inequality, followed
by $n\to\infty$ and then $M\to\infty$, gives
$A_n-b_n/J_n\to0$ in probability. This proves
\eqref{eq:critical-first-order-limit}.

Finally, $h'(1)=\sigma^2(1)$. Applying the mean value theorem to $h$ shows
that the left-hand side of \eqref{eq:critical-replicate-window} is
$\theta_n$ times a factor tending to one, proving the equivalence.
\end{proof}

\section{Subexponential replication and interior rates}
\label{sec:qn-infinity}

We first identify the probability limit of the average on either side of
$h(1)$, then derive the subexponential limit law. The section concludes
with the ancestral limits throughout the interior range of replication rates.

\begin{proposition}[First-order limits away from the centering boundary]
\label{prop:subexponential-replication}
Under Assumption~\ref{ass:standing}, put $\ell_n=n^{-1}\log J_n$.
If $\limsup_n\ell_n<h(1)$, then for every $0<p<1$,
\begin{equation}
 A_n\longrightarrow0
 \qquad\text{in }L^p\text{ and in probability}.
 \label{eq:subexponential-ancestral-collapse}
\end{equation}
In particular, this holds for subexponential replication.
If $\liminf_n\ell_n>h(1)$, then $A_n\to m_A$ in $L^p$ for some
$p\in(1,2)$ and in probability.
\end{proposition}

\begin{proof}
Write $g(p)=\psi(p)/(p-1)$. Since $\psi(1)=0$, $g(p)\to\psi'(1)=h(1)$
as $p\to1$. For $0<p<1$, subadditivity and
Lemma~\ref{lem:window-moment-envelope} give
\begin{equation}
 \bm{E} A_n^p\le J_n^{1-p}\bm{E} X_{n,1}^p
 \le C_p\exp\{n(1-p)(\ell_n-g(p))\}.
 \label{eq:subexponential-p-moment}
\end{equation}
If $\limsup_n\ell_n<h(1)$, this bound tends to zero for all $p<1$
sufficiently close to one. Lyapunov's inequality gives the result for every
smaller positive exponent. For $1<p<2$, the von Bahr--Esseen inequality
\citeyearpar[Theorem~2]{vonBahrEsseen1965} for the independent centered replicates gives
\[
 \bm{E}|A_n-m_A|^p\le C_p J_n^{1-p}\bm{E}|X_{n,1}-m_A|^p
 \le C'_p\exp\{n(p-1)(g(p)-\ell_n)\},
\]
where the last bound uses $m_A^p\le\bm{E} X_{n,1}^p$ and the same lemma.
If $\liminf_n\ell_n>h(1)$, choose $p>1$ sufficiently close to one.
\end{proof}

For subexponential replication, a nondegenerate limit emerges on the
logarithmic scale. We derive the required sharp tail as the saddle tends
to zero.

Lemma~\ref{lem:standing-consequences} gives numbers $p\in(1,2]$ and
$s_0>0$, with $2s_0<p-1$ and $[-s_0,2s_0]\subset\mathcal I$, such that
\begin{equation}
 \kappa_p:=\sup_{0\leq s\leq2s_0}
 \bm{E}_s m_0^{1-p}<1,
 \qquad
 M_p:=\sup_{0\leq s\leq2s_0}
 \bm{E}_s\left(\frac{\xi_0}{m_0}\right)^p<\infty,
 \qquad
 \bm{E} Z_{0,1}^p<\infty.
 \label{eq:zero-saddle-one-generation}
\end{equation}
We fix one such pair $(p,s_0)$ throughout the zero-saddle analysis.  The same
lemma gives
\begin{equation}
 0<\sigma^2(0)=\Lambda''(0)=\operatorname{Var}(\log m_0)<\infty.
 \label{eq:zero-saddle-variance}
\end{equation}
This part applies to both lattice and nonlattice laws for $\log m_0$.  The
small-saddle product estimate below is obtained from a uniform
Berry--Esseen bound after exponential tilting; the vanishing saddle smooths
the lattice scale.

\begin{lemma}[Uniform tilted martingale control near zero]
\label{lem:zero-saddle-martingale}
Under Assumption~\ref{ass:standing}, choose $(p,s_0)$ as in
\eqref{eq:zero-saddle-one-generation}.  There are $C<\infty$ and
$\vartheta\in(0,1)$ such that, after reducing $s_0$ if necessary, the
branching martingale satisfies
\begin{equation}
 \sup_{0\leq s\leq2s_0}
 \left\|W_\infty-W_k\right\|_{p,\bm{P}_s}
 \leq C\vartheta^k,
 \qquad k\geq0.
 \label{eq:zero-saddle-Lp-rate}
\end{equation}
In particular,
\begin{equation}
 c_Z(s)=\bm{E}_s W_\infty^s,
 \qquad 0<s\leq2s_0,
 \label{eq:zero-saddle-cz}
\end{equation}
and there are constants $0<c_-<c_+<\infty$ such that
\begin{equation}
 c_-\leq \mathcal{C}_d(s)\leq c_+,
 \qquad 0<s\leq s_0,
 \quad d\in\mathbb{N}_0\cup\{\infty\}.
 \label{eq:zero-saddle-profile-bounds}
\end{equation}
Moreover, with $\delta=p-1$, there are
$C<\infty$ and $\kappa_B\in(0,1)$ such that
\begin{equation}
 \sup_{0\leq s\leq2s_0}
 \bm{E}_s\left|B_{s,d}-B_{s,\infty}\right|^\delta
 \leq C\kappa_B^d,
 \qquad d\geq0,
 \label{eq:zero-saddle-perpetuity-rate}
\end{equation}
and
\begin{equation}
 \lim_{s\downarrow0}
 \sup_{d\in\mathbb{N}_0\cup\{\infty\}}
 \left|\bm{E}_sB_{s,d}^s-1\right|=0.
 \label{eq:zero-saddle-perpetuity-at-zero}
\end{equation}
\end{lemma}

\begin{proof}
We first prove the martingale estimate directly.  With the filtration
$\mathcal{F}_k$ defined in Section~\ref{sec:model}, put
\[
 D_{k+1}=W_{k+1}-W_k
 =\frac{Z_{k+1}-m_kZ_k}{\Pi_{k+1}}.
\]
Under every $\bm{P}_s$, the conditional offspring law given the environment is
unchanged.  The von Bahr--Esseen inequality \citeyearpar[Theorem~2]{vonBahrEsseen1965}, conditionally on
$\mathcal{F}_k\vee\sigma(\zeta_k)$, gives for $1<p\leq2$
\[
 \bm{E}_s\left(|D_{k+1}|^p\mid
 \mathcal{F}_k\vee\sigma(\zeta_k)\right)
 \leq
 \frac{C_pZ_k}{\Pi_k^pm_k^p}
 \sum_{u\geq0}|u-m_k|^p p(u\mid\zeta_k).
\]
The current environment is independent of the past under $\bm{P}_s$, and
\[
 \bm{E}_s\frac{Z_k}{\Pi_k^p}
 =m_A\left(\bm{E}_sm_0^{1-p}\right)^k.
\]
Moreover,
\[
 m_0^{-p}\bm{E}\left(|\xi_0-m_0|^p\mid\zeta_0\right)
 \leq C_p\left\{
 \bm{E}\left((\xi_0/m_0)^p\mid\zeta_0\right)+1
 \right\}.
\]
Consequently, uniformly for $0\leq s\leq2s_0$,
\[
 \bm{E}_s|D_{k+1}|^p\leq C\kappa_p^k.
\]
The martingale-difference inequality for $1<p\leq2$ \citep[Theorem~2.10]{HallHeyde1980} now yields, for
$\ell>k$,
\[
 \sup_{0\leq s\leq2s_0}
 \bm{E}_s|W_\ell-W_k|^p
 \leq C\sum_{r=k}^{\ell-1}\kappa_p^r
 \leq C\kappa_p^k.
\]
Letting $\ell\to\infty$ proves \eqref{eq:zero-saddle-Lp-rate}, with
$\vartheta=\kappa_p^{1/p}$.  This is the uniform version, in the present
one-type setting, of the annealed $L^p$ criterion and exponential rate in
Huang and Liu~\citeyearpar{HuangLiu2014}.  The convergence also holds in $L^1$, so
$\bm{E}_sW_\infty=m_A$.  Formula \eqref{eq:zero-saddle-cz} follows from
\[
 \lambda(s)^{-k}\bm{E} Z_k^s=\bm{E}_sW_k^s
\]
and $|x^s-y^s|\leq|x-y|^s$ for $0<s\leq1$.

The upper bound for $c_Z(s)$ follows from concavity:
$\bm{E}_sW_\infty^s\leq m_A^s$.  The uniform $p$th-moment bound and
H\"older's inequality imply that
$\bm{P}_s(W_\infty\geq m_A/2)$ is bounded away from zero; hence $c_Z(s)$ is
also bounded away from zero.  Since $2s_0<\delta$ and
\[
 \sup_{0\leq s\leq2s_0}\bm{E}_s m_0^{-\delta}
 =\sup_{0\leq s\leq2s_0}\bm{E}_s m_0^{1-p}<1,
\]
subadditivity bounds the $\delta$th moment of the omitted series by
$C\kappa_p^d$. Since $|c_d-c_\infty|\le C(m^*)^{-d}$, this proves
\eqref{eq:zero-saddle-perpetuity-rate} with
$\kappa_B=\max\{\kappa_p,(m^*)^{-\delta}\}<1$.  The perpetuity is bounded below by
$c_\infty$, while its $\delta$th moments are uniformly bounded.  For
$0<s\leq s_0$, the mean-value theorem and
$\log^+x\leq x^{\delta/2}/(\delta/2)$ give
\[
 \sup_d\bm{E}_s|B_{s,d}^s-1|
 \leq Cs\sup_d\bm{E}_s(1+B_{s,d}^{\delta})\longrightarrow0.
\]
This proves \eqref{eq:zero-saddle-perpetuity-at-zero}.  These facts,
combined with the corresponding bounds for $c_Z(s)$, prove
\eqref{eq:zero-saddle-profile-bounds}.
\end{proof}

The next lemma is the small-saddle version of the boundary perturbation used
in Lemma~\ref{lem:petrov-perturbation}.  The boundary block is now allowed to
be longer than logarithmic, but it remains negligible relative to $\sqrt n$.

\begin{lemma}[Uniform exponential smoothing at a small tilt]
\label{lem:zero-saddle-smoothing}
Under Assumption~\ref{ass:standing}, let $s_n>0$ tend to zero and let $N_n\to\infty$ satisfy
\begin{equation}
 v_n:=s_n\sigma(s_n)\sqrt{N_n}\longrightarrow\infty.
 \label{eq:zero-saddle-smoothing-scale}
\end{equation}
Under $\bm{P}_{s_n}$, let
\[
 Y_{n,k}=\log m_k-\rho(s_n),
 \qquad
 S_{n,N_n}=\sum_{k=1}^{N_n}Y_{n,k}.
\]
Let $w_n\geq0$ be deterministic.  If
\begin{equation}
 \frac{w_n}{\sqrt{N_n}}\longrightarrow0,
 \label{eq:zero-saddle-threshold-range}
\end{equation}
then
\begin{equation}
 \sup_{|a|\leq w_n}
 \left|
 s_n\sigma(s_n)\sqrt{2\pi N_n}\,e^{s_na}
 \bm{E}_{s_n}\left[e^{-s_nS_{n,N_n}};
 S_{n,N_n}>a\right]-1
 \right|\longrightarrow0.
 \label{eq:zero-saddle-smoothing}
\end{equation}
In particular, \eqref{eq:zero-saddle-smoothing} applies to any deterministic
threshold $a=a(n)$ with $|a|/\sqrt{N_n}\to0$.
\end{lemma}

\begin{proof}
By Assumption~\ref{ass:standing} and
Lemma~\ref{lem:standing-consequences}, after reducing $s_0$ if necessary,
\begin{equation}
 0<\underline\sigma\leq\sigma(s)\leq\overline\sigma<\infty,
 \qquad
 \sup_{0\leq s\leq s_0}
 \bm{E}_s|\log m_0-\rho(s)|^3<\infty.
 \label{eq:zero-saddle-uniform-third-moment}
\end{equation}
Indeed, for every $\varepsilon>0$ there is $C_\varepsilon<\infty$ such that
\[
 |\log x|^3\leq C_\varepsilon(x^\varepsilon+x^{-\varepsilon}),
 \qquad x>0.
\]
Choose $\varepsilon>0$ so that
$[-\varepsilon,s_0+\varepsilon]\subset(-2,2)$.  The standing positive and
negative second moments of $m_0$, together with a positive lower bound for
$\lambda(s)$ on $[0,s_0]$, then give the uniform third-moment bound in
\eqref{eq:zero-saddle-uniform-third-moment}.  Hence the Berry--Esseen
inequality \citep[Ch.~XVI, \S5, Theorem~1, p.~542]{Feller1971} gives a constant
$C<\infty$ such that
\begin{equation}
 \Delta_n:=\sup_{z\in\mathbb{R}}
 \left|
 \bm{P}_{s_n}\left(
 \frac{S_{n,N_n}}{\sigma(s_n)\sqrt{N_n}}\leq z
 \right)-\Phi(z)
 \right|
 \leq\frac{C}{\sqrt{N_n}}.
 \label{eq:zero-saddle-uniform-BE}
\end{equation}

Put
\[
 u=s_n\sigma(s_n)\sqrt{N_n},
 \qquad
 t=\frac{a}{\sigma(s_n)\sqrt{N_n}}.
\]
If $F_n$ denotes the distribution function in
\eqref{eq:zero-saddle-uniform-BE}, set
\[
 I_n(u,t)=\int_{(t,\infty)}e^{-uz}\,dF_n(z),
 \qquad
 I_0(u,t)=\int_t^\infty e^{-uz}\,d\Phi(z).
\]
Writing $\overline F_n=1-F_n$, integration by parts gives
\[
 I_n(u,t)=e^{-ut}\overline F_n(t)
 -u\int_t^\infty e^{-uz}\overline F_n(z)\,dz,
\]
and the analogous identity holds with $F_n$ replaced by $\Phi$.  Therefore
\eqref{eq:zero-saddle-uniform-BE} implies
\begin{equation}
 |I_n(u,t)-I_0(u,t)|
 \leq2\Delta_ne^{-ut}.
 \label{eq:zero-saddle-BE-integral-error}
\end{equation}
For the normal distribution,
\begin{equation}
 I_0(u,t)=e^{u^2/2}\overline\Phi(u+t).
 \label{eq:zero-saddle-normal-integral}
\end{equation}

Put $\varepsilon_n=w_n/\{\underline\sigma\sqrt{N_n}\}$.  By
\eqref{eq:zero-saddle-threshold-range}, $\varepsilon_n\to0$, and
$|t|\leq\varepsilon_n$ whenever $|a|\leq w_n$.  Since $u\to\infty$, one has
$u+t\geq u/2$ uniformly over this range for all sufficiently large $n$.
The standard quantitative form of Mills' ratio yields
\begin{equation}
 \sqrt{2\pi}\,u e^{ut}I_0(u,t)
 =\frac{u}{u+t}e^{-t^2/2}\{1+r(u+t)\},
 \qquad
 |r(z)|\leq\frac{C}{z^2},\quad z\geq1.
 \label{eq:zero-saddle-normal-Mills-expansion}
\end{equation}
Consequently,
\begin{equation}
 \sup_{|a|\leq w_n}
 \left|\sqrt{2\pi}\,u e^{ut}I_0(u,t)-1\right|
 \leq C\left\{
 \frac1{u^2}+\frac{\varepsilon_n}{u}+\varepsilon_n^2
 \right\}.
 \label{eq:zero-saddle-normal-Mills-bound}
\end{equation}
On the other hand, \eqref{eq:zero-saddle-BE-integral-error} gives
\begin{equation}
 \sup_{|a|\leq w_n}
 \sqrt{2\pi}\,u e^{ut}|I_n(u,t)-I_0(u,t)|
 \leq C u\Delta_n\leq C s_n.
 \label{eq:zero-saddle-relative-BE-bound}
\end{equation}
Since $ut=s_na$, combining
\eqref{eq:zero-saddle-normal-Mills-bound} and
\eqref{eq:zero-saddle-relative-BE-bound} gives, for all sufficiently large
$n$,
\begin{align}
 &\sup_{|a|\leq w_n}
 \left|
 s_n\sigma(s_n)\sqrt{2\pi N_n}\,e^{s_na}
 \bm{E}_{s_n}\left[e^{-s_nS_{n,N_n}};
 S_{n,N_n}>a\right]-1
 \right|\notag\\
 &\qquad\leq C\left\{
 s_n+\frac1{s_n^2N_n}
 +\frac{w_n}{s_nN_n}+\frac{w_n^2}{N_n}
 \right\}.
 \label{eq:zero-saddle-smoothing-rate}
\end{align}
The first term on the right converges to zero because $s_n\to0$, and
the second by \eqref{eq:zero-saddle-smoothing-scale}.  The last term converges
to zero by
\eqref{eq:zero-saddle-threshold-range}, and
\[
 \frac{w_n}{s_nN_n}
 =\frac{w_n/\sqrt{N_n}}{s_n\sqrt{N_n}}\longrightarrow0.
\]
This proves \eqref{eq:zero-saddle-smoothing}.
\end{proof}

\begin{remark}[Moving thresholds and the central range]
\label{rem:zero-saddle-moving-threshold}
The threshold $a$ in \eqref{eq:zero-saddle-smoothing} may vary with $n$.
The same calculation gives the correction outside the range
\eqref{eq:zero-saddle-threshold-range}. If $a=a(n)$ is deterministic and
\[
 \frac{a}{\sqrt{N_n}}\longrightarrow c\in\mathbb{R},
\]
then
\[
 s_n\sigma(s_n)\sqrt{2\pi N_n}\,e^{s_na}
 \bm{E}_{s_n}\left[e^{-s_nS_{n,N_n}};
 S_{n,N_n}>a\right]
 \longrightarrow
 \exp\left\{-\frac{c^2}{2\sigma^2(0)}\right\}.
\]
Thus the limit in \eqref{eq:zero-saddle-smoothing} is one throughout the
central range $|a|/\sqrt{N_n}\to0$, while a displacement on the
$\sqrt{N_n}$ scale leaves a nontrivial Gaussian factor.
\end{remark}

\begin{remark}[Why no nonlattice condition is needed]
\label{rem:zero-saddle-no-arithmetic}
For a fixed positive saddle, an exact Petrov prefactor is a local statement
and generally retains a lattice correction.  Here the exponential weight
varies on the scale $s_n^{-1}\to\infty$.  The main term in
\eqref{eq:zero-saddle-smoothing} has order
$\{s_n\sqrt{N_n}\}^{-1}$, whereas the uniform Berry--Esseen error has order
$N_n^{-1/2}$.  Their ratio is bounded by a constant times $s_n$ and therefore
vanishes.  Thus the required small-saddle local estimate is supplied by
exponential smoothing for both lattice and nonlattice laws of $\log m_0$.
\end{remark}

\begin{lemma}[Petrov estimate with a small saddle and a boundary block]
\label{lem:zero-saddle-petrov}
Under Assumption~\ref{ass:standing}, let $s_n>0$ tend to zero and $s_n\sqrt n\to\infty$.  Let $j_n/\sqrt n\to0$, and
let $G_n\geq0$ be independent of $\Pi_{j_n,n}$.  Suppose that, for some
$b>0$, $G_n=0$ or $G_n\geq b$, and set
\[
 g_n=\lambda(s_n)^{-j_n}\bm{E} G_n^{s_n}.
\]
Assume
\begin{equation}
 0<\liminf_{n\to\infty}g_n
 \leq\limsup_{n\to\infty}g_n<\infty
 \label{eq:zero-saddle-boundary-profile}
\end{equation}
and, for some $\eta\in(0,s_0)$ and $C<\infty$,
\begin{equation}
 \bm{E} G_n^{s_n+\eta}
 \leq C\lambda(s_n+\eta)^{j_n}.
 \label{eq:zero-saddle-boundary-moment}
\end{equation}
If $y_n>0$ satisfies $|\log y_n|/\sqrt n\to0$, then, locally uniformly for
$x\in\mathbb{R}$,
\begin{equation}
 \bm{P}\left(
 G_n\Pi_{j_n,n}>e^{n\rho(s_n)}y_ne^{x/s_n}
 \right)
 =\frac{g_n}{s_n\sigma(s_n)\sqrt{2\pi n}}
 e^{-nh(s_n)}y_n^{-s_n}e^{-x}\{1+\varepsilon_n(x)\},
 \label{eq:zero-saddle-boundary-petrov}
\end{equation}
where $\sup_{|x|\leq M}|\varepsilon_n(x)|\to0$ for every $M<\infty$.
\end{lemma}

\begin{proof}
For all sufficiently large $n$, define the $s_n$-size-biased boundary law by
\begin{equation}
 \frac{d\bm{Q}_n^G}{d\bm{P}}
 =\frac{G_n^{s_n}}{\bm{E} G_n^{s_n}}.
 \label{eq:zero-saddle-boundary-size-bias}
\end{equation}
The density is zero on $\{G_n=0\}$.  On the middle environmental block use
the $s_n$-tilted law, independently of $\bm{Q}_n^G$, and write
$\bm{E}_n^\dagger$ for expectation under the resulting product law.  Put
\begin{align}
 U_n^{\circ}&=\sum_{k=j_n}^{n-1}\{\log m_k-\rho(s_n)\},\notag\\
 B_n&=\log G_n-j_n\rho(s_n)-\log y_n,
 \qquad V_n=U_n^{\circ}+B_n.
 \label{eq:zero-saddle-V-decomposition}
\end{align}
A direct change of measure gives
\begin{align}
 &\bm{P}\left(
 G_n\Pi_{j_n,n}>e^{n\rho(s_n)}y_ne^{x/s_n}
 \right)\notag\\
 &\qquad=g_ne^{-nh(s_n)}y_n^{-s_n}
 \bm{E}_n^\dagger\left[e^{-s_nV_n};\ V_n>x/s_n\right].
 \label{eq:zero-saddle-change-measure}
\end{align}
It remains to evaluate the final expectation.

Let $N_n=n-j_n$ and $\omega_n=s_n\sqrt n$.  Then
$N_n/n\to1$ and $s_n\sqrt{N_n}\to\infty$.  Choose
\[
 R=\sup_{0\leq s\leq s_0}\rho(s),
 \qquad
 D=\sup_{0\leq s\leq s_0}
 \{\Lambda(s+\eta)-\Lambda(s)-\eta\rho(s)\},
\]
and fix $A>\max\{R,D/\eta\}+1$.  Set
\begin{equation}
 \gamma_{n,G}=Aj_n+\frac{3}{\eta}\log\omega_n+|\log b|+1
 \label{eq:zero-saddle-boundary-truncation}
\end{equation}
for all sufficiently large $n$, when $\omega_n>1$, and define
\begin{equation}
 \mathcal H_n=
 \{G_n>0:\ |\log G_n-j_n\rho(s_n)|\leq\gamma_{n,G}\}.
 \label{eq:zero-saddle-boundary-good-event}
\end{equation}
On $\{G_n>0\}$, the bounds $G_n\geq b$ and $A>R$ exclude the lower tail of $\log G_n$.  For the upper tail,
\begin{align}
 \bm{Q}_n^G(\mathcal H_n^c)
 &\leq
 \frac{e^{-\eta\{j_n\rho(s_n)+\gamma_{n,G}\}}
       \bm{E} G_n^{s_n+\eta}}
      {\bm{E} G_n^{s_n}}\notag\\
 &\leq C
 \exp\left\{
 j_n[\Lambda(s_n+\eta)-\Lambda(s_n)-\eta\rho(s_n)]
 -\eta\gamma_{n,G}
 \right\}
 \leq C\omega_n^{-3}.
 \label{eq:zero-saddle-boundary-biased-tail}
\end{align}
Here and below the lower bound in
\eqref{eq:zero-saddle-boundary-profile} is used to absorb $g_n^{-1}$.
Since $j_n/\sqrt n\to0$ and $\log\omega_n/\sqrt n\to0$,
\begin{equation}
 \frac{\gamma_{n,G}+|\log y_n|}{\sqrt{N_n}}\longrightarrow0,
 \qquad
 \omega_n\bm{Q}_n^G(\mathcal H_n^c)\longrightarrow0.
 \label{eq:zero-saddle-boundary-truncation-properties}
\end{equation}

Fix $M<\infty$.  Conditional on the boundary value $G_n=z$ in
$\mathcal H_n$, put
\[
 B_n(z)=\log z-j_n\rho(s_n)-\log y_n,
 \qquad
 a_{n,x}(z)=\frac{x}{s_n}-B_n(z),
\]
and define the deterministic threshold envelope
\begin{equation}
 w_{n,M}=\frac{M}{s_n}+\gamma_{n,G}+|\log y_n|.
 \label{eq:zero-saddle-boundary-threshold-envelope}
\end{equation}
Then, uniformly for $|x|\leq M$ and all boundary values $z$ in
$\mathcal H_n$,
\begin{equation}
 |a_{n,x}(z)|\leq w_{n,M},
 \qquad
 \frac{w_{n,M}}{\sqrt{N_n}}
 \leq
 \frac{M}{s_n\sqrt{N_n}}
 +\frac{\gamma_{n,G}+|\log y_n|}{\sqrt{N_n}}
 \longrightarrow0.
 \label{eq:zero-saddle-random-threshold-small}
\end{equation}
Conditional on $G_n=z$, the threshold $a_{n,x}(z)$ is deterministic, and the
middle environmental sum is independent of the boundary variable under the
product law.  Lemma~\ref{lem:zero-saddle-smoothing} therefore applies
uniformly with $w_n=w_{n,M}$.  Returning to the random notation
$B_n=B_n(G_n)$ and $a_{n,x}=a_{n,x}(G_n)$, it gives
\begin{align}
 &s_n\sigma(s_n)\sqrt{2\pi N_n}\,
 e^{-s_nB_n}
 \bm{E}_{s_n}\left[e^{-s_nU_n^{\circ}};\ U_n^{\circ}>a_{n,x}\right]
 \longrightarrow e^{-x}
 \label{eq:zero-saddle-conditional-smoothed-limit}
\end{align}
uniformly over the same values, because
$e^{-s_nB_n}e^{-s_na_{n,x}}=e^{-x}$.
Integrating \eqref{eq:zero-saddle-conditional-smoothed-limit} over
$\mathcal H_n$ yields
\begin{align}
 &s_n\sigma(s_n)\sqrt{2\pi N_n}\,
 \bm{E}_n^\dagger\left[
 e^{-s_nV_n};\ V_n>x/s_n,\ \mathcal H_n
 \right]\longrightarrow e^{-x}
 \label{eq:zero-saddle-good-boundary-limit}
\end{align}
locally uniformly in $x$; here
$\bm{Q}_n^G(\mathcal H_n)\to1$ follows from
\eqref{eq:zero-saddle-boundary-biased-tail}.

On $\{V_n>x/s_n\}$ one has $e^{-s_nV_n}\leq e^{-x}$.  Hence, uniformly for
$|x|\leq M$,
\begin{align*}
 &s_n\sigma(s_n)\sqrt{2\pi N_n}\,
 \bm{E}_n^\dagger\left[
 e^{-s_nV_n};\ V_n>x/s_n,\ \mathcal H_n^c
 \right]\\
 &\qquad\leq C_M\omega_n\bm{Q}_n^G(\mathcal H_n^c)
 \longrightarrow0
\end{align*}
by \eqref{eq:zero-saddle-boundary-truncation-properties}.  Combining this
with \eqref{eq:zero-saddle-good-boundary-limit} and $N_n/n\to1$ gives
\begin{equation}
 s_n\sigma(s_n)\sqrt{2\pi n}\,
 \bm{E}_n^\dagger\left[e^{-s_nV_n};\ V_n>x/s_n\right]
 \longrightarrow e^{-x}
 \label{eq:zero-saddle-weighted-local-limit}
\end{equation}
locally uniformly in $x$.  Substitution into
\eqref{eq:zero-saddle-change-measure} proves
\eqref{eq:zero-saddle-boundary-petrov}.
\end{proof}

We now verify the zero-saddle tail for the ancestral window.  The essential
change from the interior-saddle proof is the block length.  Put
\begin{equation}
 u_n=s_n\sqrt n,
 \qquad
 K_n=K_0\log u_n,
 \qquad
 k_n=\left\lfloor\frac{K_n}{s_n}\right\rfloor,
 \qquad
 L_n=\min\left\{d_n,
 \left\lfloor\frac{K_n}{s_n}\right\rfloor\right\},
 \label{eq:zero-saddle-blocks}
\end{equation}
where $K_0$ is sufficiently large.  Then
$k_n+L_n$ divided by $\sqrt n$ converges to zero.

\begin{theorem}[Sharp tail at the zero saddle]
\label{thm:zero-saddle-sharp-tail}
Suppose Assumption~\ref{ass:standing} holds,
$s_n\to0$, $s_n\sqrt n\to\infty$, and
$d_n\to d\in\mathbb{N}_0\cup\{\infty\}$.  If $y_n>0$ satisfies
$|\log y_n|/\sqrt n\to0$, then, locally uniformly for $x\in\mathbb{R}$,
\begin{equation}
 \bm{P}\left(
 X_{n,1}>e^{n\psi'(s_n)}y_ne^{x/s_n}
 \right)
 =\frac{\mathcal{C}_d(s_n)}
 {s_n\sigma(s_n)\sqrt{2\pi n}}
 e^{-nh(s_n)}y_n^{-s_n}e^{-x}\{1+\varepsilon_n(x)\},
 \label{eq:zero-saddle-petrov}
\end{equation}
where $\sup_{|x|\leq M}|\varepsilon_n(x)|\to0$ for every $M<\infty$.
\end{theorem}

\begin{proof}
Use the blocks in \eqref{eq:zero-saddle-blocks} and define
$R_{n,L_n}$ and $\widetilde T_n$ as in
\eqref{eq:terminal-block}--\eqref{eq:window-product-approximation}.  Lemma
\ref{lem:zero-saddle-martingale} gives
\begin{equation}
 \frac{\bm{E}(Z_{k_n}R_{n,L_n})^{s_n}}
 {\lambda(s_n)^{k_n+L_n}\mathcal{C}_d(s_n)}
 \longrightarrow1.
 \label{eq:zero-saddle-boundary-profile-limit}
\end{equation}
Indeed, the branching factor differs from $c_Z(s_n)$ by at most a constant
times $\vartheta^{s_nk_n}$.  If $L_n<d_n$, the terminal factor differs from
the infinite perpetuity factor by at most a constant times
$\kappa_B^{s_nL_n/\delta}$.  The floor definitions give
\[
 K_n-s_n<s_nk_n\leq K_n,
 \qquad
 K_n-s_n<s_nL_n\leq K_n\quad\text{when }L_n<d_n.
\]
Since $K_n\to\infty$ and $s_n\to0$, it follows that
$\vartheta^{s_nk_n}\to0$ and, when $L_n<d_n$,
$\kappa_B^{s_nL_n/\delta}\to0$.
If $L_n=d_n$ and
$d_n\to\infty$, both the finite- and infinite-window $s_n$th moments converge
to one by \eqref{eq:zero-saddle-perpetuity-at-zero}.  This also gives
\eqref{eq:zero-saddle-boundary-profile-limit} in that case.
The same uniform $p$th-moment and perpetuity bounds give
\eqref{eq:zero-saddle-boundary-moment} for the boundary variable
$G_n=Z_{k_n}R_{n,L_n}$. Since $G_n=0$ or $G_n\geq c_\infty$, and the
independent middle product has length $n-k_n-L_n$,
Lemma~\ref{lem:zero-saddle-petrov} applies after relabeling that block.

It remains to replace $\widetilde T_n$ by $T_n$.  Dividing the two variables
by $\Pi_n$, let $H_n$ and $\widetilde H_n$ be the corresponding multipliers.
They satisfy
\[
 H_n-\widetilde H_n
 =c_{d_n}\sum_{r=0}^{L_n}
 \frac{W_{n-r}-W_{k_n}}{\Pi_{n-r,n}}
 +c_{d_n}\sum_{r=L_n+1}^{d_n}
 \frac{W_{n-r}}{\Pi_{n-r,n}}.
\]
Put $\delta=p-1$. Since
$\delta\leq1$, subadditivity, independence of the early martingale and the
terminal environmental products, and \eqref{eq:zero-saddle-Lp-rate} give
\begin{align*}
 &\bm{E}_{s_n}
 \left|\sum_{r=0}^{L_n}
 \frac{W_{n-r}-W_{k_n}}{\Pi_{n-r,n}}\right|^\delta\\
 &\qquad\leq
 C\vartheta^{\delta k_n}
 \sum_{r=0}^{L_n}
 \left(\bm{E}_{s_n}m_0^{-\delta}\right)^r
 \leq C\vartheta^{\delta k_n}.
\end{align*}
The uniform $p$th-moment bound for $W_k$ similarly yields
\[
 \bm{E}_{s_n}
 \left|\sum_{r=L_n+1}^{d_n}
 \frac{W_{n-r}}{\Pi_{n-r,n}}\right|^\delta
 \leq C\kappa_p^{L_n+1}.
\]
Consequently, after changing the geometric constants if necessary,
\begin{equation}
 \bm{E}_{s_n}|H_n-\widetilde H_n|^\delta
 \leq C\{\vartheta^{\delta k_n}+\kappa_B^{L_n}\},
 \label{eq:zero-saddle-window-Ldelta}
\end{equation}
where the second term is absent when $L_n=d_n$.  Since $s_n<\delta$,
Markov's inequality at power $s_n$, the change of measure, and
Lyapunov's inequality give, for every fixed $0<\varepsilon<1$,
\begin{align*}
 &\bm{P}\left(
 |T_n-\widetilde T_n|>
 \varepsilon e^{n\rho(s_n)}y_ne^{x/s_n}
 \right)\\
 &\qquad\leq
 C\varepsilon^{-s_n}e^{-nh(s_n)}y_n^{-s_n}e^{-x}
 \left\{
 \vartheta^{s_nk_n}+\kappa_B^{s_nL_n/\delta}
 \right\}.
\end{align*}
The second term is again absent when $L_n=d_n$.
The same floor inequalities imply
\[
 \vartheta^{s_nk_n}\leq\vartheta^{-s_n}\vartheta^{K_n},
 \qquad
 \kappa_B^{s_nL_n/\delta}
 \leq\kappa_B^{-s_n/\delta}\kappa_B^{K_n/\delta}
 \quad\text{when }L_n<d_n.
\]
Since $\varepsilon^{-s_n}\to1$ and the two floor corrections are bounded,
division by the Petrov scale in \eqref{eq:zero-saddle-petrov} cancels
$e^{-x}$ and bounds the ratio by a constant times
\[
 u_n\left\{
 \vartheta^{K_n}+\kappa_B^{K_n/\delta}
 \right\},
\]
which converges to zero when $K_0$ is sufficiently large, uniformly for
$|x|\leq M$. Multiplying the threshold by
$1\pm\varepsilon$ replaces $x$ by $x+s_n\log(1\pm\varepsilon)$ in
\eqref{eq:zero-saddle-boundary-petrov}. The corresponding factors
$(1\pm\varepsilon)^{-s_n}$ tend to one. The two bounds thus transfer the
tail estimate to $T_n=(m^*)^nX_{n,1}$.
\end{proof}

For the replication saddle, assume
\begin{equation}
 J_n\longrightarrow\infty,
 \qquad
 \frac{\log J_n}{n}\longrightarrow0,
 \label{eq:zero-saddle-replication}
\end{equation}
and let $\alpha_n>0$ solve
\begin{equation}
 h(\alpha_n)=\frac{\log J_n}{n}.
 \label{eq:zero-saddle-equation}
\end{equation}
Since $h(0)=h'(0)=0$ and $h''(0)=\sigma^2(0)$, one has
\begin{equation}
 \alpha_n\longrightarrow0,
 \qquad
 \alpha_n\sqrt n\longrightarrow\infty.
 \label{eq:zero-saddle-rate}
\end{equation}
Define
\begin{equation}
 a_n^{(0)}
 =e^{n\psi'(\alpha_n)}
 \left\{
 \frac{\mathcal{C}_d(\alpha_n)}
 {\alpha_n\sigma(\alpha_n)\sqrt{2\pi n}}
 \right\}^{1/\alpha_n}.
 \label{eq:zero-saddle-normalization}
\end{equation}

\begin{proposition}[Zero-saddle logarithmic envelope]
\label{prop:zero-saddle-envelope}
Under Assumption~\ref{ass:standing}, suppose $d_n\to d\in\mathbb{N}_0\cup\{\infty\}$
and \eqref{eq:zero-saddle-replication} holds. Let $s=\alpha_n$ solve
\eqref{eq:zero-saddle-equation}. There is $C<\infty$ such that, for all
sufficiently large $n$,
\begin{equation}
 J_n\bm{P}\left(s\log\frac{X_{n,1}}{a_n^{(0)}}>x\right)
 \le C e^{-x},\qquad x\in\mathbb{R}.
 \label{eq:zero-saddle-envelope}
\end{equation}
\end{proposition}

\begin{proof}
With the blocks \eqref{eq:zero-saddle-blocks}, put $N=n-k_n-L_n\sim n$.
Put $G=Z_{k_n}R_{n,L_n}$. Equations
\eqref{eq:zero-saddle-boundary-profile-limit} and \eqref{eq:zero-saddle-profile-bounds}
give $\bm{E} G^s\le C\lambda(s)^{n-N}$. For every $t>0$, Lemma~\ref{lem:tilted-product-upper} then gives
\[
 \bm{P}(\widetilde T_n>t/2)\le C\lambda(s)^n t^{-s}/(s\sqrt n).
\] Markov's inequality and \eqref{eq:zero-saddle-window-Ldelta}
give
\[
 \bm{P}(|T_n-\widetilde T_n|>t/2)
 \le C\lambda(s)^n t^{-s}
 (\vartheta^{sk_n}+\mathbf{1}_{\{L_n<d_n\}}\kappa_B^{sL_n/\delta}).
\]
The parenthesis is $o((s\sqrt n)^{-1})$ by the block choice in
Theorem~\ref{thm:zero-saddle-sharp-tail}. Adding the bounds and taking
$t=(m^*)^n a_n^{(0)}e^{x/s}$ proves \eqref{eq:zero-saddle-envelope}
by \eqref{eq:zero-saddle-normalization} and $J_n=e^{nh(s)}$.
\end{proof}

\begin{proposition}[Continuity and endpoint values of the window profile]
\label{prop:profile-continuity}
\label{rem:profile-at-zero}
Under Assumption~\ref{ass:standing}, for each $d\in\mathbb{N}_0\cup\{\infty\}$ the
profile $\mathcal{C}_d$ in \eqref{eq:master-constant} extends continuously to
$[0,2]$, with
\[
 \mathcal{C}_d(0)=\bm{P}(\mathcal S),\qquad
 \mathcal{C}_d(1)=m_A,\qquad
 \mathcal{C}_d(2)=c_Z(2)\bm{E}_2 B_{2,d}^2 .
\]
Convergence at zero is uniform in $d$. The value at two is the variance
constant in \eqref{eq:window-variance-profile}.
\end{proposition}

\begin{proof}
Lemma~\ref{lem:perpetuity-profile} and Proposition~\ref{prop:uniform-interior-bpre}
give continuity of both factors on $(0,2)$.
Equation~\eqref{eq:profile-at-one} gives the value at one.
For the zero endpoint, conditional Jensen gives
$c_Z(s)\leq\bm{E}_s W_k^s=\lambda(s)^{-k}\bm{E} Z_k^s\to\bm{P}(Z_k>0)$
for fixed $k$. Letting $k\to\infty$ gives the upper bound.
For the lower bound, fix $\varepsilon>0$. By
\eqref{eq:zero-saddle-Lp-rate},
\[
 c_Z(s)\geq\varepsilon^s
 \{\bm{P}_s(W_k>2\varepsilon)-C\varepsilon^{-p}\vartheta^{kp}\}.
\]
On $\mathcal F_k$ the tilt density converges to one in $L^1$ as
$s\downarrow0$. Taking $s\downarrow0$, then $k\to\infty$ and
$\varepsilon\downarrow0$, gives $\liminf_{s\downarrow0}c_Z(s)\geq
\bm{P}(W_\infty>0)=\bm{P}(\mathcal S)$. Now use
\eqref{eq:zero-saddle-perpetuity-at-zero}.

For the right endpoint, fix $1<a<2$. For $a\leq s\leq2$, taking $p=s$ in
\eqref{eq:increment-vbe} and integrating gives
\[
 \bm{E}_s|W_{k+1}-W_k|^s
 \leq 2m_A\frac{\bm{E}|\xi_0-m_0|^s}{\lambda(s)}
       \left(\frac{m^*}{\lambda(s)}\right)^k
 \leq C\left(\frac{m^*}{\lambda(a)}\right)^k .
\]
Here $m^*/\lambda(a)<1$. Summing the $L^s$ norms gives uniform
convergence of $\|W_k\|_{s,\bm{P}_s}$ to $\|W_\infty\|_{s,\bm{P}_s}$ on
$[a,2]$. Thus $c_Z(s)$ is the uniform limit of the continuous functions
$\lambda(s)^{-k}\bm{E} Z_k^s$. For finite $d$, the tilt density cancels the
denominators in $\bm{E}_s B_{s,d}^s$, so continuity up to two follows by
dominated convergence using $\bm{E} m_0^2<\infty$. For $d=\infty$, the
$L^s$ norm of the perpetuity series after term $j$ is bounded by
$\sum_{r>j}\lambda(a)^{-r/2}$, uniformly in $s$. This proves continuity
at two in \eqref{eq:master-constant}.
Proposition~\ref{prop:profile-at-two} identifies the endpoint variance.
\end{proof}

Replacing $\mathcal{C}_d(\alpha_n)$ by $\bm{P}(\mathcal S)$ in
\eqref{eq:zero-saddle-normalization} shifts the logarithmic marks by
$\log(\mathcal{C}_d(\alpha_n)/\bm{P}(\mathcal S))=o(1)$.

For $X_{n,j}=0$, use the convention
$\alpha_n\log(X_{n,j}/a_n^{(0)})=-\infty$.  In the logarithmic
statements below, $\log 0=-\infty$; on the event that all replicate
variables vanish, the difference in \eqref{eq:zero-saddle-sum-max} is
defined to be zero.  This convention is asymptotically immaterial, since
$\bm{P}(X_{n,1}>0)\geq\bm{P}(\mathcal S)>0$ and hence
$\bm{P}(\max_{1\leq j\leq J_n}X_{n,j}=0)\to0$.

\begin{theorem}[Zero-saddle Poisson and Gumbel limits]
\label{thm:zero-saddle}
Suppose \eqref{eq:zero-saddle-replication} holds,
$d_n\to d\in\mathbb{N}_0\cup\{\infty\}$, and
Assumption~\ref{ass:standing} is satisfied.  Set
\begin{equation}
 \mathcal M_n
 =\sum_{\substack{1\leq j\leq J_n\\X_{n,j}>0}}
 \delta_{\alpha_n\log(X_{n,j}/a_n^{(0)})}.
 \label{eq:zero-saddle-point-process}
\end{equation}
Then
\begin{equation}
 \mathcal M_n
 \Longrightarrow
 \operatorname{PRM}(e^{-x}\,dx)
 \label{eq:zero-saddle-prm}
\end{equation}
in the space of locally finite point measures on $\mathbb{R}$, where
$\operatorname{PRM}(\nu)$ denotes a Poisson random measure with intensity
measure $\nu$.  Moreover,
\begin{equation}
 \alpha_n\log\left(
 \frac{\max_{1\leq j\leq J_n}X_{n,j}}{a_n^{(0)}}
 \right)
 \Longrightarrow G,
 \qquad
 \bm{P}(G\leq x)=\exp\{-e^{-x}\}.
 \label{eq:zero-saddle-gumbel-max}
\end{equation}
The replicated sum is asymptotically equal to its maximum on the
logarithmic scale:
\begin{equation}
 \alpha_n\left|
 \log\frac{\sum_{j=1}^{J_n}X_{n,j}}{a_n^{(0)}}
 -\log\frac{\max_{1\leq j\leq J_n}X_{n,j}}{a_n^{(0)}}
 \right|\longrightarrow0
 \qquad\text{in probability}.
 \label{eq:zero-saddle-sum-max}
\end{equation}
Hence
\begin{equation}
 \alpha_n\log\left(
 \frac{J_nA_n}{a_n^{(0)}}
 \right)
 \Longrightarrow G
 \label{eq:zero-saddle-gumbel-sum}
\end{equation}
and
\begin{equation}
 \frac1n\log A_n
 \longrightarrow
 \psi'(0)=\bm{E}\log m_0-\log m^*<0
 \qquad\text{in probability}.
 \label{eq:zero-saddle-log-collapse}
\end{equation}
\end{theorem}

\begin{proof}
Put
\[
 D_n=\frac{\mathcal{C}_d(\alpha_n)}
 {\alpha_n\sigma(\alpha_n)\sqrt{2\pi n}},
 \qquad y_n=D_n^{1/\alpha_n},
 \qquad u_n=\alpha_n\sqrt n .
\]
By \eqref{eq:zero-saddle-profile-bounds} and \eqref{eq:zero-saddle-rate},
$D_n\asymp u_n^{-1}$ and $u_n\to\infty$. Hence
$|\log y_n|/\sqrt n=|\log D_n|/u_n\to0$.
Apply \eqref{eq:zero-saddle-petrov} at $s_n=\alpha_n$ and displacement
$x$. Since $a_n^{(0)}=e^{n\psi'(\alpha_n)}y_n$,
$D_ny_n^{-\alpha_n}=1$, and $J_ne^{-nh(\alpha_n)}=1$, we obtain
\begin{equation}
 J_n\bm{P}\left(
 \alpha_n\log\frac{X_{n,1}}{a_n^{(0)}}>x
 \right)\longrightarrow e^{-x}.
 \label{eq:zero-saddle-log-tail}
\end{equation}
The replicate variables are independent and the probability in
\eqref{eq:zero-saddle-log-tail} tends to zero.  The usual multinomial
Poisson limit, applied first to finitely many disjoint bounded intervals and
then to compactly supported test functions, proves
\eqref{eq:zero-saddle-prm}; see, for example, \citet[proof of Proposition~3.21, pp.~154--155]{Resnick1987}.  Independence
and \eqref{eq:zero-saddle-log-tail} also give
\[
 \bm{P}\left(\alpha_n\log
 \frac{\max_{1\leq j\leq J_n}X_{n,j}}{a_n^{(0)}}\leq x\right)
 =\left\{1-\bm{P}\left(\alpha_n\log
 \frac{X_{n,1}}{a_n^{(0)}}>x\right)\right\}^{J_n}
 \longrightarrow\exp\{-e^{-x}\},
\]
which proves \eqref{eq:zero-saddle-gumbel-max}.

It remains to compare the sum and the maximum.  Put
\[
 Y_{n,j}=\alpha_n\log(X_{n,j}/a_n^{(0)}),
 \qquad
 Y_n^{\max}=\max_{1\leq j\leq J_n}Y_{n,j}.
\]
Fix $K>0$ and split the sum at the level $-2K$.  Applying \eqref{eq:zero-saddle-envelope} at $x=\alpha_n\log t$ and
integrating the bound $Ct^{-\alpha_n}$ from $0$ to $e^{-2K/\alpha_n}$ gives,
for all sufficiently large $n$,
\begin{align*}
 &\bm{E}\left[
 \frac1{a_n^{(0)}}
 \sum_{j=1}^{J_n}X_{n,j}\mathbf 1_{\{Y_{n,j}\leq-2K\}}
 \right]\\
 &\qquad\leq
 C\,\frac{\exp\{-2K(1-\alpha_n)/\alpha_n\}}{1-\alpha_n}.
\end{align*}
After multiplication by $e^{K/\alpha_n}$, the right-hand side converges to
zero.  Hence, on the event $Y_n^{\max}>-K$, the contribution below $-2K$ is
negligible relative to the maximum.

The number of points above $-2K$ is tight by
\eqref{eq:zero-saddle-envelope}.  If this number is $N_{n,K}$, then on
$\{Y_n^{\max}>-K\}$,
\[
 1\leq
 \frac{\sum_{j:Y_{n,j}>-2K}X_{n,j}}
 {\max_jX_{n,j}}
 \leq N_{n,K}.
\]
Since $\alpha_n\to0$, the logarithm of the right-hand side multiplied by
$\alpha_n$ converges to zero in probability.  Finally,
\[
 \bm{P}(Y_n^{\max}\leq-K)\longrightarrow\exp\{-e^K\},
\]
and this limit decreases to zero as $K\to\infty$.  These observations prove
\eqref{eq:zero-saddle-sum-max} and
\eqref{eq:zero-saddle-gumbel-sum}.

By \eqref{eq:zero-saddle-gumbel-sum},
\[
 \frac1n\log\frac{J_nA_n}{a_n^{(0)}}\longrightarrow0
 \qquad\text{in probability},
\]
because $n\alpha_n\to\infty$.  Also,
\[
 \frac1n\log a_n^{(0)}\longrightarrow\psi'(0),
 \qquad
 \frac1n\log J_n\longrightarrow0.
\]
This proves \eqref{eq:zero-saddle-log-collapse}.
\end{proof}

Theorem~\ref{thm:zero-saddle} strengthens
Proposition~\ref{prop:subexponential-replication} by identifying the common
Gumbel limit of the sum and the largest observed replicate on the logarithmic
scale.

To locate the variance balance within the interior range, observe that
\begin{equation}
 q_n=\frac{r^{*2n}}{J_n}
 =\exp\{n[\psi(2)-h(\alpha_n)]\}
 \label{eq:qn-alpha}
\end{equation}
whenever \eqref{eq:moving-saddle-feller} holds.

\begin{lemma}[The variance-boundary saddle]
\label{lem:alpha-star}
Under Assumption~\ref{ass:standing}, the one-sided limits
\begin{equation}
 \psi'(2-):=\lim_{s\uparrow2}\psi'(s)\in\mathbb{R}\cup\{+\infty\},
 \qquad
 h(2-):=\lim_{s\uparrow2}h(s)
 \label{eq:left-endpoint-derivatives}
\end{equation}
exist and satisfy
\begin{equation}
 h(2-)=2\psi'(2-)-\psi(2).
 \label{eq:left-endpoint-h}
\end{equation}
Moreover,
\begin{equation}
 h(1)<\psi(2)<h(2-).
 \label{eq:variance-boundary-separation}
\end{equation}
Consequently, there is a unique $\alpha_*\in(1,2)$ satisfying
\begin{equation}
 h(\alpha_*)=\psi(2).
 \label{eq:alpha-star}
\end{equation}
If $q_n\to\infty$ and $\alpha_n\to\alpha\in(0,2)$, then
$\alpha\leq\alpha_*$.  If
\[
 \frac{\log q_n}{n}\longrightarrow\delta>0,
\]
then $\alpha<\alpha_*$ and
\[
 h(\alpha)=\psi(2)-\delta.
\]
\end{lemma}

\begin{proof}
Lemma~\ref{lem:standing-consequences} gives finiteness and strict convexity of
$\psi$ on $(-2,2)$, while $\psi(2)<\infty$ follows from the standing second
moment.  For $1\leq s\leq2$,
\[
 m_0^s\leq1+m_0^2,
\]
so dominated convergence gives $\psi(s)\to\psi(2)$ as $s\uparrow2$.
Since $\psi'$ is strictly increasing on $(1,2)$, the limit $\psi'(2-)$
exists in $\mathbb{R}\cup\{+\infty\}$.  It follows that $h(2-)$ exists and that
\eqref{eq:left-endpoint-h} holds, with the usual extended-real convention.

Because $\psi(1)=0$, strict convexity gives
\[
 h(1)=\psi'(1)
 <\frac{\psi(2)-\psi(1)}{2-1}
 =\psi(2).
\]
For the other inequality, fix $t\in(1,2)$.  Writing
$t=(2-t)\,1+(t-1)\,2$, strict convexity yields
\[
 \psi(t)<(2-t)\psi(1)+(t-1)\psi(2)=(t-1)\psi(2).
\]
Hence
\[
 \frac{\psi(2)-\psi(t)}{2-t}>\psi(2).
\]
For a convex function, the left derivative at the right endpoint dominates
every left secant slope.  Therefore
\[
 \psi'(2-)\geq\frac{\psi(2)-\psi(t)}{2-t}>\psi(2),
\]
and \eqref{eq:left-endpoint-h} gives $h(2-)>\psi(2)$.

Finally,
\[
 h'(s)=s\psi''(s)>0,
 \qquad 1<s<2.
\]
Thus $h$ is continuous and strictly increasing on $(1,2)$, and
\eqref{eq:variance-boundary-separation} gives the unique solution in
\eqref{eq:alpha-star}.  The remaining assertions follow from
\eqref{eq:qn-alpha}: if $q_n\to\infty$, then eventually
$h(\alpha_n)\leq\psi(2)$, while if $n^{-1}\log q_n\to\delta>0$, then
$h(\alpha_n)\to\psi(2)-\delta<\psi(2)$.
\end{proof}

\begin{remark}[No moment beyond two at the variance boundary]
\label{rem:variance-boundary-moments}
The construction of $\alpha_*$ uses only $m_2^*<\infty$.  It does not require
$\bm{E} m_0^{2+\varepsilon}<\infty$ or
$\bm{E}[m_0^2\log^+m_0]<\infty$.  The negative part of
$m_0^2\log m_0$ is bounded, whereas its positive part may have infinite
expectation.  Monotone convergence on $\{m_0\geq1\}$ and dominated
convergence on $\{m_0<1\}$ in
$\Lambda'(s)=\bm{E}[m_0^s\log m_0]/\bm{E} m_0^s$ give
$\psi'(2-)=\bm{E}_2\log(m_0/m^*)$ in both the finite and infinite cases.
In the latter case, $\psi'(2-)=h(2-)=+\infty$, and the separation in
\eqref{eq:variance-boundary-separation} is even more immediate.  Since
$\alpha_*<2$, every precise-deviation argument at the balanced phase is
carried out on a compact interval $K\Subset(1,2)$ containing $\alpha_*$.
The required right-neighborhood moments therefore remain strictly below
order two and are consequences of Assumption~\ref{ass:standing}.
\end{remark}

\begin{theorem}[Ancestral limits at interior replication rates]
\label{thm:qn-infinity}
Under Assumption~\ref{ass:standing}, suppose
$d_n\to d\in\mathbb{N}_0\cup\{\infty\}$ and
$\ell_n=n^{-1}\log J_n\to\ell\in(0,h(2-))$.
Write $\alpha_n=h^{-1}(\ell_n)$ for all sufficiently large $n$
and $\alpha=h^{-1}(\ell)$. If $\alpha\ne1$, then
\begin{equation}
 A_n\longrightarrow
 \begin{cases}
  0,&0<\alpha<1,\\
  m_A,&1<\alpha<2,
 \end{cases}
 \qquad\text{in probability}.
 \label{eq:first-order-transition}
\end{equation}
If $\alpha=1$ and $\sigma(1)\sqrt n\,(\alpha_n-1)\to\theta\in[-\infty,\infty]$,
then $A_n\to m_A\Phi(\theta)$ in probability.

Under the additional nonlattice Assumption~\ref{ass:interior-petrov}, let
$a_n$ and $b_n$ be as in \eqref{eq:tail-normalization} and
\eqref{eq:feller-centering}. Then $(J_nA_n-b_n)/a_n$ converges in
distribution to $\mathsf S_\alpha^{\mathrm{can}}$. On the same scale,
centering $J_nA_n$ at zero for $\alpha<1$ gives $\mathsf S_\alpha^+$,
and centering at $J_nm_A$ for $\alpha>1$ gives $\mathsf S_\alpha^0$.
\end{theorem}

\begin{proof}
Strict increase of $h$ gives $\alpha_n\to\alpha$ and
$\operatorname{sign}(\ell-h(1))=\operatorname{sign}(\alpha-1)$.
Proposition~\ref{prop:subexponential-replication} proves
\eqref{eq:first-order-transition}, and at index one
Theorem~\ref{thm:critical-centering-window} gives the stated limit.
The fluctuation laws follow from Theorem~\ref{thm:feller-ancestral-limit}
and Corollary~\ref{cor:centering-transition}.
\end{proof}

\begin{remark}[Subsequential interior limits]
Along a subsequence with $d_n\to d$ and $\alpha_n\to\alpha\in(0,2)$,
$\ell_n=h(\alpha_n)\to h(\alpha)$, so Theorem~\ref{thm:qn-infinity} applies
under its stated hypotheses. At $\alpha=1$ the first-order conclusion requires
the critical displacement in \eqref{eq:critical-centering-parameter} to converge
along that subsequence. At $\alpha_n\to0$ with $J_n\to\infty$ and $d_n\to d$,
Theorem~\ref{thm:zero-saddle} gives the endpoint law under Assumption~\ref{ass:standing}.
\end{remark}

\section{The balanced second-moment phase}
\label{sec:balanced}

The finite-positive regime can be obtained from the same moving-saddle
calculation.  The next result records the required first-order expansion
without introducing asymptotic remainder notation.

\begin{lemma}[Saddle displacement at finite balance]
\label{lem:balanced-saddle}
Under Assumption~\ref{ass:standing}, suppose
\begin{equation}
 q_n\longrightarrow q\in(0,\infty).
 \label{eq:balanced-q}
\end{equation}
Then, for all sufficiently large $n$, equation
\eqref{eq:moving-saddle-feller} has a unique solution
$\alpha_n\in(1,2)$.  Moreover,
\begin{equation}
 \alpha_n\longrightarrow\alpha_*,
 \qquad
 n(\alpha_n-\alpha_*)
 \longrightarrow
 -\frac{\log q}{\alpha_*\psi''(\alpha_*)},
 \label{eq:balanced-alpha-expansion}
\end{equation}
and
\begin{equation}
 \exp\{n[\psi'(\alpha_n)-\psi'(\alpha_*)]\}
 \longrightarrow q^{-1/\alpha_*}.
 \label{eq:balanced-rho-expansion}
\end{equation}
\end{lemma}

\begin{proof}
Since
\[
 \frac{\log J_n}{n}=\psi(2)-\frac{\log q_n}{n}
 \longrightarrow\psi(2),
\]
Lemma~\ref{lem:alpha-star} and the strict monotonicity of $h$ show that the
solution $\alpha_n\in(1,2)$ exists uniquely for all sufficiently large $n$
and that $\alpha_n\to\alpha_*$.  Equation \eqref{eq:balanced-q} is then
equivalent to
\[
 n\{h(\alpha_n)-h(\alpha_*)\}\longrightarrow-\log q.
\]
The mean value theorem and
$h'(\alpha_*)=\alpha_*\psi''(\alpha_*)$ give
\eqref{eq:balanced-alpha-expansion}.  A second application of the mean value
theorem to $\psi'$ gives \eqref{eq:balanced-rho-expansion}.
\end{proof}

Define
\begin{equation}
 a_n^{(q)}
 =e^{n\psi'(\alpha_*)}n^{-1/(2\alpha_*)}
 \left
 \{
 \frac{\mathcal{C}_d(\alpha_*)}
 {q\alpha_*\sigma(\alpha_*)\sqrt{2\pi}}
 \right
 \}^{1/\alpha_*}.
 \label{eq:balanced-normalization}
\end{equation}

\begin{theorem}[Ancestral limit at finite balance]
\label{thm:balanced-limit}
Under Assumptions~\ref{ass:standing} and \ref{ass:interior-petrov}, suppose
$q_n\to q\in(0,\infty)$ and
$d_n\to d\in\mathbb{N}_0\cup\{\infty\}$.  Then
\begin{equation}
 \frac{\sum_{j=1}^{J_n}X_{n,j}-J_nm_A}{a_n^{(q)}}
 \Longrightarrow \mathsf S_{\alpha_*}^0.
 \label{eq:balanced-stable-limit}
\end{equation}
Moreover,
\begin{equation}
 A_n\longrightarrow m_A
 \qquad\text{in probability}.
 \label{eq:balanced-consistency}
\end{equation}
\end{theorem}

\begin{proof}
By Lemma~\ref{lem:balanced-saddle}, $\alpha_n\to\alpha_*\in(1,2)$.  Choose a
compact interval $K\Subset(1,2)$ whose interior contains $\alpha_*$.  For all
sufficiently large $n$, $\alpha_n\in K$, and Assumptions
\ref{ass:standing} and \ref{ass:interior-petrov} give the sharp-tail, global
envelope, and truncated-moment conclusions used in
Theorem~\ref{thm:feller-ancestral-limit}.  Hence
\eqref{eq:centered-stable-limit} applies with limiting index $\alpha_*$.  To compare normalizations, put
\[
 K_d(s)=
 \left\{\frac{\mathcal{C}_d(s)}{s\sigma(s)\sqrt{2\pi}}\right\}^{1/s}.
\]
Then
\[
 \begin{aligned}
 \frac{a_n}{a_n^{(q)}}
 &=\exp\{n[\psi'(\alpha_n)-\psi'(\alpha_*)]\}\,
 q^{1/\alpha_*}\\
 &\quad\times
 n^{\frac12(1/\alpha_*-1/\alpha_n)}
 \frac{K_d(\alpha_n)}{K_d(\alpha_*)}.
 \end{aligned}
\]
The product of the first two factors converges to one by
\eqref{eq:balanced-rho-expansion}; the power of $n$ converges to one because
$(\alpha_n-\alpha_*)\log n\to0$; and the last factor converges to one by
continuity.  Thus $a_n/a_n^{(q)}\to1$, which proves
\eqref{eq:balanced-stable-limit}.

Since $n^{-1}\log J_n\to\psi(2)>h(1)$, Proposition~\ref{prop:subexponential-replication}
gives \eqref{eq:balanced-consistency}.
\end{proof}

At finite balance, Proposition~\ref{prop:profile-at-two} gives
$\operatorname{Var}(A_n)\to q\mathcal{C}_d(2)>0$, even though
$A_n\to m_A$ in probability.

\section{The Gaussian endpoint}
\label{sec:gaussian-endpoint}

The condition $q_n\to0$ makes the ordinary variance of the replicated
average vanish.  Gaussianity at the full variance scale requires one further
second-order fact: no nonnegligible portion of the row variance may escape
beyond the replicate threshold $r^{*n}\sqrt{J_n}$.  We first identify the
endpoint variance and then formulate this no-escape condition through the
second-size-biased law of one ancestral window.  No power moment above order
two is used in the resulting criterion.

Let
\[
 \gamma^{2*}=\bm{E}\sigma_0^2,
 \qquad v_A=\bm{E} Z_{0,1}^2=m_A^2+\sigma_A^2.
\]
The conditional second-moment recursion is
\begin{equation}
 \bm{E} Z_{n+1}^2=m_2^*\bm{E} Z_n^2+\gamma^{2*}m_A(m^*)^n.
 \label{eq:second-moment-recursion}
\end{equation}
Consequently,
\begin{equation}
 c_Z(2)=\lim_{n\to\infty}
 \frac{\bm{E} Z_n^2}{(m_2^*)^n}
 =v_A+\frac{m_A\gamma^{2*}}{m_2^*-m^*}.
 \label{eq:cz-two-explicit}
\end{equation}

\begin{proposition}[The endpoint window constant]
\label{prop:profile-at-two}
Under Assumption~\ref{ass:standing}, put
\[
 a_1=\frac{m^*}{m_2^*},
 \qquad a_2=\frac1{m_2^*}.
\]
For $d\in\mathbb{N}_0$,
\begin{equation}
 \mathcal{C}_d(2)=c_Z(2)c_d^2
 \sum_{r=0}^{d}a_2^r
 \left(1+2\sum_{k=1}^{d-r}a_1^k\right).
 \label{eq:Cd-two-finite}
\end{equation}
For a diverging window,
\begin{equation}
 \mathcal{C}_\infty(2)=c_Z(2)c_\infty^2
 \frac{1+a_1}{(1-a_1)(1-a_2)}.
 \label{eq:Cd-two-infinite}
\end{equation}
Moreover,
\begin{equation}
 r^{*-2n}\operatorname{Var}(X_{n,1})
 \longrightarrow\mathcal{C}_d(2)
 \label{eq:window-variance-profile}
\end{equation}
whenever $d_n\to d\in\mathbb{N}_0\cup\{\infty\}$.
\end{proposition}

\begin{proof}
Under the second environmental tilt,
\[
 \bm{E}_2M_{2,1}^{-1}=a_1,
 \qquad \bm{E}_2M_{2,1}^{-2}=a_2.
\]
If $P_r=\prod_{i=1}^rM_{2,i}^{-1}$, then for $r\leq s$,
\[
 \bm{E}_2(P_rP_s)=a_2^ra_1^{s-r}.
\]
Therefore
\begin{align*}
 \bm{E}_2 B_{2,d}^2
 &=c_d^2\left\{
 \sum_{r=0}^d a_2^r
 +2\sum_{0\leq r<s\leq d}a_2^ra_1^{s-r}
 \right\}\\
 &=c_d^2\sum_{r=0}^d a_2^r
 \left(1+2\sum_{k=1}^{d-r}a_1^k\right),
\end{align*}
which proves \eqref{eq:Cd-two-finite}.  Since $a_1,a_2\in(0,1)$,
monotone convergence and two geometric summations give
\[
 \bm{E}_2 B_{2,\infty}^2
 =c_\infty^2
 \frac{1+a_1}{(1-a_1)(1-a_2)},
\]
and hence \eqref{eq:Cd-two-infinite}.

We next prove \eqref{eq:window-variance-profile}.  From
\eqref{eq:row-variable} and \eqref{eq:normalization},
\begin{equation}
 r^{*-2n}\bm{E} X_{n,1}^2
 =\frac{c_{d_n}^2}{(m_2^*)^n}
 \sum_{r=0}^{d_n}\sum_{s=0}^{d_n}
 \bm{E}[Z_{n-r}Z_{n-s}].
 \label{eq:second-window-double-sum}
\end{equation}
If $r\leq s$, the branching property and independence of future environments
give
\begin{equation}
 \bm{E}[Z_{n-r}Z_{n-s}]
 =(m^*)^{s-r}\bm{E} Z_{n-s}^2.
 \label{eq:cross-generation-second-moment}
\end{equation}
Consequently, the $(r,s)$ term in
\eqref{eq:second-window-double-sum}, for $r\leq s$, equals
\[
 (m^*)^{s-r}(m_2^*)^{-s}
 \frac{\bm{E} Z_{n-s}^2}{(m_2^*)^{n-s}}.
\]
The recursion \eqref{eq:second-moment-recursion} shows that
\[
 \sup_{k\geq0}\frac{\bm{E} Z_k^2}{(m_2^*)^k}<\infty
 \quad\text{and}\quad
 \frac{\bm{E} Z_k^2}{(m_2^*)^k}\longrightarrow c_Z(2).
\]
If $d<\infty$, termwise convergence in the finite double sum gives
\eqref{eq:Cd-two-finite}.  If $d=\infty$, the terms are dominated by a
constant multiple of
\[
 (m^*)^{|r-s|}(m_2^*)^{-\max\{r,s\}}.
\]
The double series of these bounds converges because
$m_2^*>(m^*)^2>m^*>1$.  Dominated convergence therefore gives
\eqref{eq:Cd-two-infinite}.  Finally,
\[
 r^{*-2n}\operatorname{Var}(X_{n,1})
 =r^{*-2n}\bm{E} X_{n,1}^2-r^{*-2n}m_A^2,
\]
and the last term converges to zero because $r^*>1$.
\end{proof}

\subsection{The endpoint mark under the second tilt}

Since $m_2^*<\infty$, \eqref{eq:alpha-tilt} at the endpoint gives
\begin{equation}
 \frac{d\bm{P}_2}{d\bm{P}}\bigg|_{\mathcal{F}_n}
 =\frac{\Pi_n^2}{(m_2^*)^n}
 =\exp\{2S_n-n\psi(2)\}.
 \label{eq:endpoint-two-tilt}
\end{equation}

\begin{lemma}[Endpoint $L^2$ factorization]
\label{lem:endpoint-L2-factorization}
Under Assumption~\ref{ass:standing}, the branching martingale converges in
$L^2(\bm{P}_2)$ and
\begin{equation}
 \bm{E}_2|W_\infty-W_n|^2
 =\frac{m_A\gamma^{2*}}{m_2^*-m^*}
 \left(\frac{m^*}{m_2^*}\right)^n.
 \label{eq:endpoint-W-L2-rate}
\end{equation}
If $d_n\to d\in\mathbb{N}_0\cup\{\infty\}$, then, under $\bm{P}_2$,
\begin{equation}
 H_n\Longrightarrow H_d^{(2)}:=W_\infty^{(2)}B_{2,d},
 \label{eq:endpoint-mark-weak-limit}
\end{equation}
where the two factors on the right are independent,
$W_\infty^{(2)}$ has the $\bm{P}_2$ martingale-limit law, and
$B_{2,d}$ has the backward-perpetuity law in
\eqref{eq:finite-perpetuity}--\eqref{eq:infinite-perpetuity}.  Moreover,
\begin{equation}
 \bm{E}_2H_n^2\longrightarrow
 \bm{E}[(H_d^{(2)})^2]=\mathcal{C}_d(2),
 \label{eq:endpoint-mark-second-moment}
\end{equation}
and the family $\{H_n^2:n\geq1\}$ is uniformly integrable under $\bm{P}_2$.
\end{lemma}

\begin{proof}
Put $D_{k+1}=W_{k+1}-W_k$.  Conditional on the past and on the current
environment,
\[
 \bm{E}_2(D_{k+1}^2\mid\mathcal{F}_k\vee\sigma(\zeta_k))
 =\frac{Z_k\sigma_k^2}{\Pi_k^2m_k^2}.
\]
Under $\bm{P}_2$, the current environment is independent of the past, and
\[
 \bm{E}_2\frac{Z_k}{\Pi_k^2}
 =m_A\left(\bm{E}_2m_0^{-1}\right)^k
 =m_A\left(\frac{m^*}{m_2^*}\right)^k,
 \qquad
 \bm{E}_2\frac{\sigma_0^2}{m_0^2}
 =\frac{\gamma^{2*}}{m_2^*}.
\]
Thus
\begin{equation}
 \bm{E}_2D_{k+1}^2
 =\frac{m_A\gamma^{2*}}{m_2^*}
 \left(\frac{m^*}{m_2^*}\right)^k.
 \label{eq:endpoint-increment-second-moment}
\end{equation}
The martingale increments are orthogonal.  Summing
\eqref{eq:endpoint-increment-second-moment} proves $L^2$ convergence and
\eqref{eq:endpoint-W-L2-rate}.  It also gives
$\bm{E}_2W_\infty^2=c_Z(2)$.

We next isolate independent early and terminal blocks.  Let
\[
 k_n=\lfloor n^{1/3}\rfloor,
 \qquad
 L_n=\min\{d_n,k_n\},
\]
and define
\begin{equation}
 \overline B_{n,L_n}
 =c_{d_n}\sum_{r=0}^{L_n}
 \prod_{i=n-r}^{n-1}m_i^{-1},
 \qquad
 \widetilde H_n=W_{k_n}\overline B_{n,L_n}.
 \label{eq:endpoint-independent-mark}
\end{equation}
The two factors in $\widetilde H_n$ are independent under $\bm{P}_2$.
For $0\leq k<j$, orthogonality of the reproduction innovations gives
\begin{align}
 \bm{E}|Z_j-Z_k\Pi_{k,j}|^2
 &=m_A\gamma^{2*}
 \sum_{\ell=k}^{j-1}(m^*)^\ell(m_2^*)^{j-\ell-1}\notag\\
 &\leq C(m_2^*)^j
 \left(\frac{m^*}{m_2^*}\right)^k.
 \label{eq:endpoint-product-L2}
\end{align}
Also, \eqref{eq:second-moment-recursion} gives
$\bm{E} Z_j^2\leq C(m_2^*)^j$.  Since
$T_n-\widetilde T_n=\Pi_n(H_n-\widetilde H_n)$, where
$\widetilde T_n=\Pi_n\widetilde H_n$, Minkowski's inequality and
\eqref{eq:endpoint-product-L2} yield
\begin{equation}
 \|H_n-\widetilde H_n\|_{2,\bm{P}_2}
 \leq C\left\{
 \left(\frac{m^*}{m_2^*}\right)^{k_n/2}
 +\mathbf{1}_{\{L_n<d_n\}}(m_2^*)^{-L_n/2}
 \right\}\longrightarrow0.
 \label{eq:endpoint-mark-L2-replacement}
\end{equation}
Indeed, the first term follows by summing
$(m_2^*)^{-r/2}$ over $0\leq r\leq L_n$, and the second by summing the same
geometric sequence over $r>L_n$.

Under $\bm{P}_2$,
\[
 \overline B_{n,L_n}\overset d=
 \left(\frac{c_{d_n}}{c_{L_n}}\right)B_{2,L_n}.
\]
If $d<\infty$, then $L_n=d_n=d$ eventually.  If $d=\infty$, then
$L_n\to\infty$, $c_{d_n}/c_{L_n}\to1$, and
$B_{2,L_n}\to B_{2,\infty}$ in $L^2(\bm{P}_2)$ because
$\bm{E}_2m_0^{-2}=1/m_2^*<1$.  Together with
\eqref{eq:endpoint-W-L2-rate} and the independence in
\eqref{eq:endpoint-independent-mark}, this proves
\eqref{eq:endpoint-mark-weak-limit}.  The limit has second moment
\[
 \bm{E}_2W_\infty^2\,\bm{E}_2B_{2,d}^2=\mathcal{C}_d(2).
\]
On the other hand, the change of measure gives the exact identity
\begin{equation}
 \bm{E}_2H_n^2=e^{-n\psi(2)}\bm{E} X_{n,1}^2.
 \label{eq:endpoint-mark-change-measure}
\end{equation}
Proposition~\ref{prop:profile-at-two} shows that the right-hand side converges
to $\mathcal{C}_d(2)$.  Convergence in distribution together with convergence of
the second moments proves uniform integrability of $H_n^2$ and completes the
proof.
\end{proof}

Define the second-size-biased row law by
\begin{equation}
 \frac{d\bm{Q}_n^{(2)}}{d\bm{P}}
 =\frac{X_{n,1}^2}{\bm{E} X_{n,1}^2}.
 \label{eq:row-second-size-bias}
\end{equation}
The density vanishes on $\{X_{n,1}=0\}$.  By
\eqref{eq:factorization} and \eqref{eq:endpoint-two-tilt},
\begin{equation}
 \bm{Q}_n^{(2)}(C)
 =\frac{\bm{E}_2[H_n^2\mathbf{1}_C]}{\bm{E}_2H_n^2}
 \label{eq:row-second-size-bias-P2}
\end{equation}
for every $C\in\mathcal{F}_n$.  Lemma~\ref{lem:endpoint-L2-factorization} also implies
that the law of $H_n$ under $\bm{Q}_n^{(2)}$ converges to the square-size-biased
law of $H_d^{(2)}$.  Indeed, for every bounded continuous $f$,
\[
 \bm{E}_{\bm{Q}_n^{(2)}}f(H_n)
 =\frac{\bm{E}_2[H_n^2f(H_n)]}{\bm{E}_2H_n^2}
 \longrightarrow
 \frac{\bm{E}[(H_d^{(2)})^2f(H_d^{(2)})]}
 {\bm{E}(H_d^{(2)})^2},
\]
where uniform integrability of $H_n^2$ justifies the numerator limit.  The square-size-biased limit is supported on $(0,\infty)$, so $\log H_n$
is tight under $\bm{Q}_n^{(2)}$. In particular,
\begin{equation}
 \frac{|\log H_n|}{n}\longrightarrow0
 \qquad\text{in $\bm{Q}_n^{(2)}$-probability}.
 \label{eq:endpoint-mark-log-tight}
\end{equation}

\subsection{The optimal second-order criterion}

Put
\[
 \beta_n=r^{*n}\sqrt{J_n}.
\]
\begin{lemma}[Gaussian limit for a fraction of the row variance]
\label{lem:gaussian-variance-fraction}
Suppose Assumption~\ref{ass:standing} holds and
$d_n\to d\in\mathbb{N}_0\cup\{\infty\}$. If, for some $p\in[0,1]$,
\[
 \bm{Q}_n^{(2)}(X_{n,1}\leq t\beta_n)\longrightarrow p
 \qquad\text{for every }t>0,
\]
then $J_n(A_n-m_A)/\beta_n\Longrightarrow N(0,p\mathcal{C}_d(2))$.
Here $N(0,0)$ is the point mass at zero.
\end{lemma}

\begin{proof}
Under $Q_n=\bm{Q}_n^{(2)}$, the law of $Y_n=X_{n,1}/\beta_n$ on
$[0,\infty]$ converges to $p\delta_0+(1-p)\delta_\infty$.
For $u\in\mathbb{R}$, the function $f_u(y)=(e^{iuy}-1-iuy)/y^2$ extends
continuously to these endpoints, with values $-u^2/2$ and $0$. Hence
\[
 J_n\bm{E}(e^{iuY_n}-1-iuY_n)
 =r^{*-2n}\bm{E} X_{n,1}^2\,\bm{E}_{Q_n}f_u(Y_n)
 \longrightarrow-\tfrac12u^2p\mathcal{C}_d(2)
\]
by Proposition~\ref{prop:profile-at-two}. Since
$J_n|\bm{E}(e^{iuY_n}-1)|^2\leq u^2m_A^2/r^{*2n}\to0$,
expanding the logarithm of the characteristic function of the centered
sum gives the claim.
\end{proof}

\begin{theorem}[Gaussian criterion for the oracle array]
\label{thm:gaussian-endpoint}
Under Assumption~\ref{ass:standing}, suppose
$d_n\to d\in\mathbb{N}_0\cup\{\infty\}$ and
\begin{equation}
 q_n=\frac{r^{*2n}}{J_n}\longrightarrow0.
 \label{eq:qn-zero}
\end{equation}
Then
\begin{equation}
 A_n\longrightarrow m_A\quad\text{in }L^2.
 \label{eq:gaussian-consistency}
\end{equation}
Moreover, the following statements are equivalent:
\begin{longlist}[(iii)]
\item[(i)] for every $\varepsilon>0$,
\begin{equation}
 \frac1{r^{*2n}}\bm{E}\left[
 (X_{n,1}-m_A)^2
 \mathbf{1}_{\{|X_{n,1}-m_A|>\varepsilon \beta_n\}}
 \right]\longrightarrow0;
 \label{eq:oracle-lindeberg}
\end{equation}
\item[(ii)] for every $\varepsilon>0$,
\begin{equation}
 \bm{Q}_n^{(2)}(X_{n,1}>\varepsilon \beta_n)\longrightarrow0;
 \label{eq:second-size-biased-no-escape}
\end{equation}
\item[(iii)]
\begin{equation}
 \frac{\sqrt{J_n}}{r^{*n}}(A_n-m_A)
 \Longrightarrow N(0,\mathcal{C}_d(2)).
 \label{eq:gaussian-ancestral-limit}
\end{equation}
\end{longlist}
Thus \eqref{eq:second-size-biased-no-escape} is the exact no-escape-of-variance
condition for the Gaussian endpoint.
\end{theorem}

\begin{proof}
By independence across replicates and
\eqref{eq:window-variance-profile},
\[
 \operatorname{Var}(A_n)
 =q_n\{r^{*-2n}\operatorname{Var}(X_{n,1})\}\longrightarrow0,
\]
which proves \eqref{eq:gaussian-consistency}.

Since $\beta_n\to\infty$ and $X_{n,1}\geq0$, centering by $m_A$ does not alter
the truncated second-moment condition.  More precisely, for all sufficiently
large $n$,
\[
 \{X_{n,1}>2\varepsilon \beta_n\}
 \subset
 \{|X_{n,1}-m_A|>\varepsilon \beta_n\}
 \subset
 \{X_{n,1}>\varepsilon \beta_n\},
\]
and on the left event $X_{n,1}^2\leq4(X_{n,1}-m_A)^2$, whereas on the right
event $(X_{n,1}-m_A)^2\leq X_{n,1}^2$.  Hence
\eqref{eq:oracle-lindeberg} is equivalent to
\[
 r^{*-2n}\bm{E}[X_{n,1}^2;
 X_{n,1}>\varepsilon \beta_n]\longrightarrow0
 \qquad(\varepsilon>0).
\]
By \eqref{eq:row-second-size-bias} and
$r^{*-2n}\bm{E} X_{n,1}^2\to\mathcal{C}_d(2)>0$, this is equivalent to
\eqref{eq:second-size-biased-no-escape}.

Lemma~\ref{lem:gaussian-variance-fraction} with $p=1$ gives
(ii)$\Rightarrow$(iii). For the converse, the independent centered
summands $Y_{n,j}=(X_{n,j}-m_A)/\beta_n$ satisfy
\[
 \sum_{j=1}^{J_n}\bm{E} Y_{n,j}^2
 =r^{*-2n}\operatorname{Var}(X_{n,1})\to\mathcal{C}_d(2),
 \qquad
 \max_j\bm{E} Y_{n,j}^2
 =\frac{r^{*-2n}\operatorname{Var}(X_{n,1})}{J_n}\to0.
\]
Since the total variance converges to $\mathcal{C}_d(2)>0$, Feller's converse
in its triangular-array form
\citep[Ch.~IV, \S21, Theorem~3, pp.~101--103]{GnedenkoKolmogorov1954}
gives (iii)$\Rightarrow$(i).
\end{proof}

\subsection{Replication rates and the critical variance window}

\begin{proposition}[Logarithmic law under second-size bias]
\label{prop:endpoint-second-biased-log-law}
Suppose Assumption~\ref{ass:standing} holds and $d_n\to d\in\mathbb{N}_0\cup\{\infty\}$.
Then, allowing $\psi'(2-)=+\infty$,
\begin{equation}
 \frac1n\log X_{n,1}\longrightarrow\psi'(2-)
 \qquad\text{in $\bm{Q}_n^{(2)}$-probability}.
 \label{eq:endpoint-second-biased-log-law}
\end{equation}
Here $\bm{Q}_n^{(2)}(X_{n,1}=0)=0$, so the logarithm is well defined under the
size-biased law.
\end{proposition}

\begin{proof}
Under $\bm{P}_2$, $U=\log(m_0/m^*)$ has integrable negative part since
$x^2|\log x|$ is bounded on $(0,1]$, and $\bm{E}_2 U=\psi'(2-)$
by Remark~\ref{rem:variance-boundary-moments}. The strong law yields
\begin{equation}
 \frac{S_n}{n}\longrightarrow\psi'(2-)
 \qquad\text{almost surely under }\bm{P}_2.
 \label{eq:endpoint-P2-SLLN}
\end{equation}
For infinite mean, apply the strong law first to $U\wedge K$ and then
let $K\uparrow\infty$. By \eqref{eq:row-second-size-bias-P2},
uniform integrability of $H_n^2$ and $\bm{E}_2H_n^2\to\mathcal{C}_d(2)>0$ give
$Q_n(C_n)\to0$ whenever $\bm{P}_2(C_n)\to0$, where $Q_n=\bm{Q}_n^{(2)}$.
Thus \eqref{eq:endpoint-P2-SLLN} holds in $Q_n$-probability.
Combining this with \eqref{eq:endpoint-mark-log-tight} and
$\log X_{n,1}=S_n+\log H_n$ proves
\eqref{eq:endpoint-second-biased-log-law}.
\end{proof}

\begin{corollary}[Gaussian separation from the variance boundary]
\label{cor:gaussian-rate-separation}
Suppose Assumption~\ref{ass:standing} holds and
$d_n\to d\in\mathbb{N}_0\cup\{\infty\}$. If
\begin{equation}
 \liminf_{n\to\infty}\frac{\log J_n}{n}>h(2-),
 \label{eq:gaussian-rate-above-boundary}
\end{equation}
then $q_n\to0$ and
\eqref{eq:gaussian-ancestral-limit} holds.  Conversely, if
\begin{equation}
 \limsup_{n\to\infty}\frac{\log J_n}{n}<h(2-),
 \label{eq:gaussian-rate-below-boundary}
\end{equation}
then $J_n(A_n-m_A)/\beta_n\to0$ in probability.
\end{corollary}

\begin{proof}
For every fixed $\varepsilon>0$,
\begin{equation}
 \frac1n\log(\varepsilon \beta_n)
 =\frac12\left\{\psi(2)+\frac{\log J_n}{n}\right\}
 +\frac{\log\varepsilon}{n}.
 \label{eq:gaussian-threshold-log-rate}
\end{equation}
Since $h(2-)=2\psi'(2-)-\psi(2)$, the threshold rate in
\eqref{eq:gaussian-threshold-log-rate} lies eventually above
$\psi'(2-)$ by a fixed amount under \eqref{eq:gaussian-rate-above-boundary},
and $q_n\to0$ by $h(2-)>\psi(2)$. Under
\eqref{eq:gaussian-rate-below-boundary} its limsup is strictly below
$\psi'(2-)$, including when $\psi'(2-)=+\infty$.
Proposition~\ref{prop:endpoint-second-biased-log-law} therefore gives
$\bm{Q}_n^{(2)}(X_{n,1}\leq\varepsilon\beta_n)\to1$ above the boundary
and $\to0$ below it. Apply Lemma~\ref{lem:gaussian-variance-fraction}
with $p=1$ and $p=0$, respectively.
\end{proof}

In particular, if $n^{-1}\log J_n\to\ell\in(\psi(2),h(2-))$, the
centered sum on the $\beta_n$ scale tends to zero in probability even
though its variance tends to $\mathcal{C}_d(2)>0$. In this strip, writing
$h(\alpha)=\ell$, \eqref{eq:tail-normalization} and strict convexity give
\[
 \lim_n\frac1n\log\frac{a_n}{\beta_n}
 =-\tfrac12\{\psi(2)-\psi(\alpha)-(2-\alpha)\psi'(\alpha)\}<0.
\]
The stable fluctuation law on the smaller scale $a_n$ holds under
Assumption~\ref{ass:interior-petrov} by Corollary~\ref{cor:centering-transition}.

\begin{theorem}[Gaussian limit in the critical variance window]
\label{thm:critical-variance-window}
Under Assumption~\ref{ass:standing}, suppose $d_n\to d\in\mathbb{N}_0\cup\{\infty\}$,
$\bm{E}[m_0^2(\log^+m_0)^2]<\infty$, and $n^{-1}\log J_n\to h(2-)$.
Write $\sigma_2^2=\operatorname{Var}_2(\log m_0)$. If
\begin{equation}
 \frac{\log J_n-nh(2-)}{2\sigma_2\sqrt n}\longrightarrow\theta_2
 \in[-\infty,\infty],
 \label{eq:critical-variance-parameter}
\end{equation}
then
\begin{equation}
 \frac{J_n(A_n-m_A)}{\beta_n}
 \Longrightarrow N\!\left(0,\mathcal{C}_d(2)\Phi(\theta_2)\right).
 \label{eq:critical-variance-limit}
\end{equation}
In particular,
$\log J_n=nh(2-)+o(\sqrt n)$ gives limiting variance $\mathcal{C}_d(2)/2$.
\end{theorem}

\begin{proof}
Write $Q_n=\bm{Q}_n^{(2)}$ and $\mu_2=\psi'(2-)$.
Under $\bm{P}_2$ the increments of $S_n$ are i.i.d.\ with mean $\mu_2$
and variance $0<\sigma_2^2<\infty$. The sum over the middle block
of $n-k_n-L_n$ increments is independent of $\widetilde H_n$ in
\eqref{eq:endpoint-independent-mark}. Since $k_n+L_n=o(n)$, that sum,
centered at its mean and divided by $\sigma_2\sqrt n$, converges to
$N(0,1)$ under $\bm{P}_2$ and has exactly the same law under the density
$\widetilde H_n^2/\bm{E}_2\widetilde H_n^2$ relative to $\bm{P}_2$.
By \eqref{eq:endpoint-mark-L2-replacement} and Cauchy--Schwarz,
$\bm{E}_2|H_n^2-\widetilde H_n^2|\to0$.
Both normalizing expectations tend to $\mathcal{C}_d(2)>0$, so the same
middle-block limit holds under $Q_n$ by \eqref{eq:row-second-size-bias-P2}.
The centered outer blocks divided by $\sqrt n$ have variance $o(1)$ under
$\bm{P}_2$. They therefore vanish in $Q_n$-probability by uniform
integrability of $H_n^2$. Since $\log H_n$ is tight under $Q_n$,
\[
 \frac{\log X_{n,1}-n\mu_2}{\sigma_2\sqrt n}
 =\frac{S_n-n\mu_2+\log H_n}{\sigma_2\sqrt n}
 \Longrightarrow N(0,1)\qquad\text{under }Q_n.
\]

Since $h(2-)=2\mu_2-\psi(2)$, \eqref{eq:critical-variance-parameter} gives
$(\log(t\beta_n)-n\mu_2)/(\sigma_2\sqrt n)\to\theta_2$ for every $t>0$.
The preceding convergence yields $Q_n(X_{n,1}\leq t\beta_n)\to\Phi(\theta_2)$,
also for $\theta_2=\pm\infty$ by tightness. The conclusion follows from
Lemma~\ref{lem:gaussian-variance-fraction}.
\end{proof}

The factor $\Phi(\theta_2)$ is the limiting fraction of the row second
moment below any fixed positive multiple of $\beta_n$. Kabluchko
\citeyearpar[Theorem~1.3]{Kabluchko2011} obtained the same fraction for sums of
independent geometric L\'evy processes. Here the branching martingale
and the terminal window determine the variance factor $\mathcal{C}_d(2)$.

The companion inferential paper \citep{JiangVidyashankar2025} treats estimated
environmental normalization and studentization of the ancestral statistic.

\bibliographystyle{apalike}
\bibliography{references}

@article{AlsmeyerIksanovRoesler2009,
  author  = {Alsmeyer, Gerold and Iksanov, Alexander and R{\"o}sler, Uwe},
  title   = {On Distributional Properties of Perpetuities},
  journal = {Journal of Theoretical Probability},
  volume  = {22},
  number  = {3},
  pages   = {666--682},
  year    = {2009},
  doi     = {10.1007/s10959-008-0156-8}
}

@article{AthreyaKarlin1971a,
  author  = {Athreya, Krishna B. and Karlin, Samuel},
  title   = {On Branching Processes with Random Environments: {I}. Extinction Probabilities},
  journal = {The Annals of Mathematical Statistics},
  volume  = {42},
  number  = {5},
  pages   = {1499--1520},
  year    = {1971},
  doi     = {10.1214/aoms/1177693150}
}

@article{AthreyaKarlin1971b,
  author  = {Athreya, Krishna B. and Karlin, Samuel},
  title   = {Branching Processes with Random Environments, {II}: Limit Theorems},
  journal = {The Annals of Mathematical Statistics},
  volume  = {42},
  number  = {6},
  pages   = {1843--1858},
  year    = {1971},
  doi     = {10.1214/aoms/1177693051}
}

@book{AthreyaNey1972,
  author    = {Athreya, Krishna B. and Ney, Peter E.},
  title     = {Branching Processes},
  series    = {Die Grundlehren der mathematischen Wissenschaften},
  volume    = {196},
  publisher = {Springer-Verlag},
  address   = {New York-Heidelberg},
  year      = {1972}
}

@article{BansayeBerestycki2009,
  author  = {Bansaye, Vincent and Berestycki, Julien},
  title   = {Large Deviations for Branching Processes in Random Environment},
  journal = {Markov Processes and Related Fields},
  volume  = {15},
  number  = {4},
  pages   = {493--524},
  year    = {2009}
}

@article{BenArousBogachevMolchanov2005,
  author  = {Ben Arous, G{\'e}rard and Bogachev, Leonid V. and Molchanov, Stanislav A.},
  title   = {Limit Theorems for Sums of Random Exponentials},
  journal = {Probability Theory and Related Fields},
  volume  = {132},
  number  = {4},
  pages   = {579--612},
  year    = {2005},
  doi     = {10.1007/s00440-004-0406-3}
}

@incollection{Bogachev2007,
  author    = {Bogachev, Leonid V.},
  title     = {Extreme Value Theory for Random Exponentials},
  booktitle = {Probability and Mathematical Physics: A Volume in Honor of {Stanislav Molchanov}},
  editor    = {Dawson, Donald A. and Jak{\v s}i{\'c}, Vojkan and Vainberg, Boris},
  series    = {CRM Proceedings and Lecture Notes},
  volume    = {42},
  pages     = {41--64},
  publisher = {American Mathematical Society},
  year      = {2007},
  doi       = {10.1090/crmp/042/02}
}

@article{BovierKurkovaLowe2002,
  author  = {Bovier, Anton and Kurkova, Irina and L{\"o}we, Matthias},
  title   = {Fluctuations of the Free Energy in the {REM} and the {$p$}-Spin {SK} Models},
  journal = {The Annals of Probability},
  volume  = {30},
  number  = {2},
  pages   = {605--651},
  year    = {2002},
  doi     = {10.1214/aop/1023481004}
}

@article{BuraczewskiCollamoreDamekZienkiewicz2016,
  author  = {Buraczewski, Dariusz and Collamore, Jeffrey F. and Damek, Ewa and Zienkiewicz, Jacek},
  title   = {Large Deviation Estimates for Exceedance Times of Perpetuity Sequences and Their Dual Processes},
  journal = {The Annals of Probability},
  volume  = {44},
  number  = {6},
  pages   = {3688--3739},
  year    = {2016},
  doi     = {10.1214/15-AOP1059}
}

@article{BuraczewskiDamek2022,
  author  = {Buraczewski, Dariusz and Damek, Ewa},
  title   = {Limit Theorems for Supercritical Branching Processes in Random Environment},
  journal = {Bernoulli},
  volume  = {28},
  number  = {3},
  pages   = {1602--1624},
  year    = {2022},
  doi     = {10.3150/21-BEJ1349}
}

@article{BuraczewskiDyszewski2022,
  author  = {Buraczewski, Dariusz and Dyszewski, Piotr},
  title   = {Precise Large Deviation Estimates for Branching Process in Random Environment},
  journal = {Annales de l'Institut Henri Poincar{\'e}, Probabilit{\'e}s et Statistiques},
  volume  = {58},
  number  = {3},
  pages   = {1669--1700},
  year    = {2022},
  doi     = {10.1214/21-AIHP1223}
}

@article{CollamoreVidyashankar2013,
  author  = {Collamore, Jeffrey F. and Vidyashankar, Anand N.},
  title   = {Tail Estimates for Stochastic Fixed Point Equations via Nonlinear Renewal Theory},
  journal = {Stochastic Processes and their Applications},
  volume  = {123},
  number  = {9},
  pages   = {3378--3429},
  year    = {2013},
  doi     = {10.1016/j.spa.2013.04.015}
}

@book{Feller1971,
  author    = {Feller, William},
  title     = {An Introduction to Probability Theory and Its Applications, Vol. {II}},
  edition   = {2},
  publisher = {Wiley},
  address   = {New York},
  year      = {1971}
}

@book{GnedenkoKolmogorov1954,
  author     = {Gnedenko, B. V. and Kolmogorov, A. N.},
  title      = {Limit Distributions for Sums of Independent Random Variables},
  note       = {Translated and annotated by K. L. Chung},
  publisher  = {Addison-Wesley},
  address    = {Cambridge, MA},
  year       = {1954}
}

@article{Goldie1991,
  author  = {Goldie, Charles M.},
  title   = {Implicit Renewal Theory and Tails of Solutions of Random Equations},
  journal = {The Annals of Applied Probability},
  volume  = {1},
  number  = {1},
  pages   = {126--166},
  year    = {1991},
  doi     = {10.1214/aoap/1177005985}
}

@article{GramaLiuMiqueu2017BE,
  author  = {Grama, Ion and Liu, Quansheng and Miqueu, Eric},
  title   = {{Berry--Esseen}'s Bound and {Cram{\'e}r}'s Large Deviation Expansion for a Supercritical Branching Process in a Random Environment},
  journal = {Stochastic Processes and their Applications},
  volume  = {127},
  number  = {4},
  pages   = {1255--1281},
  year    = {2017},
  doi     = {10.1016/j.spa.2016.07.014}
}

@article{GramaLiuMiqueu2017,
  author  = {Grama, Ion and Liu, Quansheng and Miqueu, Eric},
  title   = {Harmonic Moments and Large Deviations for a Supercritical Branching Process in a Random Environment},
  journal = {Electronic Journal of Probability},
  volume  = {22},
  number  = {99},
  pages   = {1--23},
  year    = {2017},
  doi     = {10.1214/17-EJP71}
}

@book{HallHeyde1980,
  author    = {Hall, Peter and Heyde, C. C.},
  title     = {Martingale Limit Theory and Its Application},
  series    = {Probability and Mathematical Statistics},
  publisher = {Academic Press},
  address   = {New York},
  year      = {1980}
}

@article{HanlonVidyashankar2011,
  author  = {Hanlon, Bret and Vidyashankar, Anand N.},
  title   = {Inference for Quantitation Parameters in Polymerase Chain Reactions via Branching Processes with Random Effects},
  journal = {Journal of the American Statistical Association},
  volume  = {106},
  number  = {494},
  pages   = {525--533},
  year    = {2011},
  doi     = {10.1198/jasa.2011.tm08601}
}

@article{HuangLiu2012,
  author  = {Huang, Chunmao and Liu, Quansheng},
  title   = {Moments, Moderate and Large Deviations for a Branching Process in a Random Environment},
  journal = {Stochastic Processes and their Applications},
  volume  = {122},
  number  = {2},
  pages   = {522--545},
  year    = {2012},
  doi     = {10.1016/j.spa.2011.09.001}
}

@article{HuangLiu2014,
  author  = {Huang, Chunmao and Liu, Quansheng},
  title   = {Convergence in {$L^p$} and Its Exponential Rate for a Branching Process in a Random Environment},
  journal = {Electronic Journal of Probability},
  volume  = {19},
  number  = {104},
  pages   = {1--22},
  year    = {2014},
  doi     = {10.1214/EJP.v19-3388}
}

@article{Janssen2010,
  author  = {Jan{\ss}en, Anja},
  title   = {Limit Laws for Power Sums and Norms of i.i.d. Samples},
  journal = {Probability Theory and Related Fields},
  volume  = {146},
  pages   = {515--533},
  year    = {2010},
  doi     = {10.1007/s00440-008-0198-y}
}

@misc{JiangVidyashankar2025,
  author       = {Jiang, Xiaoran and Vidyashankar, Anand N.},
  title        = {Ancestral Inference and Learning for Branching Processes in Random Environments},
  year         = {2025},
  eprint       = {2501.16526},
  archivePrefix= {arXiv},
  primaryClass = {math.ST},
  doi          = {10.48550/arXiv.2501.16526},
  note         = {arXiv:2501.16526}
}

@misc{Kabluchko2009,
  author       = {Kabluchko, Zakhar},
  title        = {Limiting Distributions for Sums of Independent Random Products},
  year         = {2009},
  eprint       = {0904.4127},
  archivePrefix= {arXiv},
  primaryClass = {math.PR},
  doi          = {10.48550/arXiv.0904.4127},
  note         = {arXiv:0904.4127}
}

@article{Kabluchko2011,
  author  = {Kabluchko, Zakhar},
  title   = {Functional Limit Theorems for Sums of Independent Geometric {L{\'e}vy} Processes},
  journal = {Bernoulli},
  volume  = {17},
  number  = {3},
  pages   = {942--968},
  year    = {2011},
  doi     = {10.3150/10-BEJ299}
}

@article{Kabluchko2012,
  author  = {Kabluchko, Zakhar},
  title   = {Limit Laws for Sums of Independent Random Products: The Lattice Case},
  journal = {Journal of Theoretical Probability},
  volume  = {25},
  number  = {2},
  pages   = {424--437},
  year    = {2012},
  doi     = {10.1007/s10959-010-0296-5}
}

@book{KerstingVatutin2017,
  author    = {Kersting, G{\"o}tz and Vatutin, Vladimir},
  title     = {Discrete Time Branching Processes in Random Environment},
  publisher = {ISTE and Wiley},
  address   = {London and Hoboken, NJ},
  year      = {2017},
  doi       = {10.1002/9781119452898}
}

@article{Kesten1973,
  author  = {Kesten, Harry},
  title   = {Random Difference Equations and Renewal Theory for Products of Random Matrices},
  journal = {Acta Mathematica},
  volume  = {131},
  pages   = {207--248},
  year    = {1973},
  doi     = {10.1007/BF02392040}
}

@incollection{KuelbsVidyashankar2009,
  author    = {Kuelbs, James and Vidyashankar, Anand N.},
  title     = {Functional Limit Laws of {Strassen} and {Wichura} Type for Multiple Generations of Branching Processes},
  booktitle = {High Dimensional Probability V: The Luminy Volume},
  series    = {IMS Collections},
  volume    = {5},
  pages     = {131--152},
  publisher = {Institute of Mathematical Statistics},
  year      = {2009},
  doi       = {10.1214/09-IMSCOLL510}
}

@article{KuelbsVidyashankar2011,
  author  = {Kuelbs, James and Vidyashankar, Anand N.},
  title   = {Weak Convergence Results for Multiple Generations of a Branching Process},
  journal = {Journal of Theoretical Probability},
  volume  = {24},
  number  = {2},
  pages   = {376--396},
  year    = {2011},
  doi     = {10.1007/s10959-009-0266-y}
}

@article{LiVidyashankar2019,
  author  = {Vidyashankar, Anand N. and Li, Lei},
  title   = {Ancestral Inference for Branching Processes in Random Environments and an Application to Polymerase Chain Reaction},
  journal = {Stochastic Models},
  volume  = {35},
  number  = {3},
  pages   = {318--337},
  year    = {2019},
  doi     = {10.1080/15326349.2019.1588133}
}

@article{Petrov1965,
  author  = {Petrov, V. V.},
  title   = {On the Probabilities of Large Deviations for Sums of Independent Random Variables},
  journal = {Theory of Probability and Its Applications},
  volume  = {10},
  number  = {2},
  pages   = {287--298},
  year    = {1965},
  doi     = {10.1137/1110033}
}

@book{Resnick1987,
  author    = {Resnick, Sidney I.},
  title     = {Extreme Values, Regular Variation, and Point Processes},
  series    = {Applied Probability},
  volume    = {4},
  publisher = {Springer-Verlag},
  address   = {New York},
  year      = {1987},
  doi       = {10.1007/978-0-387-75953-1}
}

@article{SmithWilkinson1969,
  author  = {Smith, Walter L. and Wilkinson, William E.},
  title   = {On Branching Processes in Random Environments},
  journal = {The Annals of Mathematical Statistics},
  volume  = {40},
  number  = {3},
  pages   = {814--827},
  year    = {1969},
  doi     = {10.1214/aoms/1177697589}
}

@article{Tanny1977,
  author  = {Tanny, David},
  title   = {Limit Theorems for Branching Processes in a Random Environment},
  journal = {The Annals of Probability},
  volume  = {5},
  number  = {1},
  pages   = {100--116},
  year    = {1977},
  doi     = {10.1214/aop/1176995894}
}

@article{Tanny1988,
  author  = {Tanny, David},
  title   = {A Necessary and Sufficient Condition for a Branching Process in a Random Environment to Grow Like the Product of Its Means},
  journal = {Stochastic Processes and their Applications},
  volume  = {28},
  number  = {1},
  pages   = {123--139},
  year    = {1988},
  doi     = {10.1016/0304-4149(88)90070-1}
}

@article{vonBahrEsseen1965,
  author  = {von Bahr, Bengt and Esseen, Carl-Gustav},
  title   = {Inequalities for the {$r$}th Absolute Moment of a Sum of Random Variables, {$1\leq r\leq2$}},
  journal = {The Annals of Mathematical Statistics},
  volume  = {36},
  number  = {1},
  pages   = {299--303},
  year    = {1965},
  doi     = {10.1214/aoms/1177700291}
}

@article{LyonsPemantlePeres1995,
  author = {Lyons, Russell and Pemantle, Robin and Peres, Yuval},
  title = {Conceptual Proofs of {$L\log L$} Criteria for Mean Behavior of Branching Processes},
  journal = {The Annals of Probability},
  year = {1995},
  volume = {23},
  number = {3},
  pages = {1125--1138},
  doi = {10.1214/aop/1176988176}
}

@article{CranstonMolchanov2005,
  author  = {Cranston, Michael and Molchanov, Stanislav},
  title   = {Limit laws for sums of products of exponentials of iid random variables},
  journal = {Israel Journal of Mathematics},
  volume  = {148},
  pages   = {115--136},
  year    = {2005},
  doi     = {10.1007/BF02775434}
}

@article{BuraczewskiDamekZienkiewicz2018,
  author  = {Buraczewski, Dariusz and Damek, Ewa and Zienkiewicz, Jacek},
  title   = {Pointwise estimates for first passage times of perpetuity sequences},
  journal = {Stochastic Processes and their Applications},
  volume  = {128},
  number  = {9},
  pages   = {2923--2951},
  year    = {2018},
  doi     = {10.1016/j.spa.2017.10.004}
}

\end{document}